%% file: GN2026.tex
\documentclass[11pt]{article}
\usepackage[top=1in, bottom=1.25in, left=1.4in, right=1.25in]{geometry}

\usepackage[utf8]{inputenc}
\usepackage[english]{babel}

\usepackage[breaklinks]{hyperref}
\hypersetup{%
  pdftitle={Minimax estimation of the order of separated Gaussian location mixtures},
  pdfauthor={Elisabeth Gassiat, Zacharie Naulet},
  unicode=true,           
  colorlinks=true,       
  linkcolor=blue,         
  citecolor=blue,      
  filecolor=green,        
  urlcolor=blue           
}

\usepackage[usenames,dvipsnames]{xcolor}
\usepackage{tikz}
\usetikzlibrary{calc}

\usepackage{amsmath,amsfonts,amssymb,amsthm}
\usepackage{bm}
\usepackage{mathrsfs}
\usepackage{stmaryrd}

\newtheorem{theorem}{Theorem}
\newtheorem{proposition}{Proposition}
\newtheorem{lemma}{Lemma}
\newtheorem{corollary}{Corollary}

\newtheorem{definition}{Definition}
\newtheorem{remark}{Remark}

\usepackage{soulutf8}
\usepackage{microtype}
\input{macros.tex}

\newcommand{\R}{\mathbb R}
\newcommand{\C}{\mathbb C}
\newcommand{\E}{\mathbb E}

\newcommand{\dd}{\,\mathrm d}
\newcommand{\pmin}{p_{\min}}
\newcommand{\lmin}{\lambda_{\min}}
\newcommand{\inner}[2]{\langle #1,#2\rangle}
\newcommand{\innerF}[2]{\langle #1,#2\rangle_{\mathrm F}}
\newcommand{\innerL}[2]{\langle #1,#2\rangle_{\LP(\nu)}}
\DeclareMathOperator{\aff}{aff}
\DeclareMathOperator{\diam}{diam}
\DeclareMathOperator{\sym}{sym}
\DeclareMathOperator{\rank}{rank}
\DeclareMathOperator{\diag}{diag}
\newcommand{\TOEPLITZ}{\mathbf{T}}
\newcommand{\LP}{\mathbb{L}_2}

\title{Minimax estimation of the order of separated Gaussian location mixtures}
\author{Elisabeth Gassiat\thanks{Université Paris-Saclay, CNRS, Laboratoire de mathématiques d'Orsay, 91405, Orsay, France.}
  \and Zacharie Naulet\thanks{Université Paris-Saclay, INRAE, MaIAGE, 78350, Jouy-en-Josas, France.}}

\usepackage{todonotes}

\usepackage{biblatex} 
\DeclareSourcemap{\maps[datatype=bibtex]{\map{\step[fieldset=urldate,null]}}}
\appto{\bibsetup}{\emergencystretch=2em}

\begin{document}

\maketitle

\begin{abstract}
We study the estimation of the number of components of a Gaussian location mixture with identity covariance in dimension $d$, uniformly over the mixing measures with at most $K$ atoms, weights at least $p_{\min}$ and separation at least $\Delta$. We consider the super-resolution regime $\sqrt K\Delta\le1$. We determine the optimal rates of the two possible errors: the probabilities of overestimating and of underestimating the order can both decay like $\exp(-n\,p_{\min}^2(c\sqrt K\Delta)^{4K-4})$, and neither can decay faster than $\exp(-n\,p_{\min}^2(C\sqrt K\Delta)^{4K-4})$ unless the other is large, for absolute constants $c<C$. The dimension only enters through the number of samples necessary for both errors to be small, of order $d/(p_{\min}^2\Delta^4)$, which is also sufficient for these rates to hold. The estimator counts the eigenvalues of an empirical Toeplitz operator, built from the empirical characteristic function of the observations, above a threshold that balances the two errors. With a threshold at the level of the noise it also yields, without the knowledge of $p_{\min}$ and $\Delta$, sample complexity bounds that recover and extend the recent results of~\cite{LZ24,LZ26}. The analysis rests on a lower bound for the smallest eigenvalue of the Gaussian kernel matrix of separated points and on the construction of multivariate interpolating polynomials of small norm. Both are free of the dimension, and may be of independent interest for super-resolution and interpolation.
\end{abstract}

\section{Introduction}
\label{sec:introduction}

Let $\mu=\sum_{j=1}^kp_j\delta_{\theta_j}$ be a probability measure on $\R^d$ with $k$ distinct atoms $\theta_1,\dots,\theta_k$ and weights $p_j>0$. We observe $Y_1,\dots,Y_n$, i.i.d.\ copies of $Y=\vartheta+Z$, where $\vartheta\sim\mu$ and $Z\sim N(0,I_d)$ are independent: a sample from the Gaussian location mixture with mixing measure $\mu$, whose covariance is known and taken to be the identity. The number of atoms $K(\mu)=k$ is called the \emph{order} of the mixture, and we are interested in estimating it from a finite sample $Y_1,\dots,Y_n$.

Many estimators of the order have been proposed: penalised likelihood~\cite{Keribin00,Gv13}, tests based on the likelihood ratio~\cite{CL09,CLF12}, Hankel matrices of moments~\cite{Lindsay89,FL94,DG97}, minimum distance~\cite{WS06}, and procedures that fuse or merge the components of an overfitted mixture~\cite{MK21,DDM+24}; see~\cite{BKK+22} for a review. With few exceptions~\cite{LMM16,LZ24,LZ26}, discussed in Section~\ref{sec:relat-works-comp}, their guarantees are consistency results, where $\mu$ is fixed and $n\to\infty$. These pointwise results do not translate into uniform (i.e.\ minimax) guarantees over all mixing measures with at most $K$ atoms: an atom with a small weight, or two atoms close to each other, cannot be detected from a sample of a given size, so that no sample size suffices for every $\mu$. A uniform guarantee thus requires a lower bound $\pmin$ on the weights and a lower bound $\Delta$ on the distances between the atoms. For $K\ge1$, $\pmin\in(0,1]$ and $\Delta>0$, we consider the class
\begin{equation}
  \label{eq:lb:1}
  \mathcal M(K,\pmin,\Delta)%
  \coloneqq%
  \Set*{\sum_{j=1}^kp_j\delta_{\theta_j} \given%
    1 \leq k \leq K,\,%
    \min_{j=1,\dots,k}p_j \geq \pmin,\,%
    \min_{i\ne j}\|\theta_j - \theta_i\| \geq \Delta },
\end{equation}
and study the maximum risks of overestimation and underestimation of an estimator $\hat k$ over $\mathcal M(K,\pmin,\Delta)$,
\[
o_n(\hat k)=\sup_{\mu\in\mathcal M(K,\pmin,\Delta)}\mathbb P_\mu\big(\hat k>K(\mu)\big),\qquad u_n(\hat k)=\sup_{\mu\in\mathcal M(K,\pmin,\Delta)}\mathbb P_\mu\big(\hat k<K(\mu)\big),
\]
as functions of $n$, $K$, $\pmin$, $\Delta$ and $d$.

The difficulty depends on how $\Delta$ compares with the scale of the noise $Z$. When $\Delta$ is of order $\sqrt{\log(1/\pmin)}$ or more, the components barely overlap: if $k$ and the weights are known and the means are bounded, they can be estimated from a number of samples polynomial in $K$, $d$ and this bound~\cite{RV17}, which suggests that the order is then easy to estimate as well. We study the opposite regime, where the atoms are close to each other at the scale of the noise $Z$. By analogy with the problem of resolving point sources below the resolution of the measuring device~\cite{Donoho92,CF14}, we call it the \emph{super-resolution} regime. The analogy goes further: our results have consequences for multivariate super-resolution, discussed in Section~\ref{sec:discussions}. Precisely, we assume throughout that
\begin{equation*}
  \sqrt K\Delta\le1 .
\end{equation*}

\subsection{Our results}
\label{sec:our-results}

Our main result gives the optimal rates of the two errors over $\mathcal M(K,\pmin,\Delta)$ in the super-resolution regime, in every dimension. For $K\ge2$ and $\sqrt K\Delta\le1$, we build an estimator $\hat k$ such that
\begin{equation}
  \label{eq:intro:main}
  o_n(\hat k)\le2\exp\Big(-n\,\pmin^2\big(c\sqrt K\Delta\big)^{4K-4}\Big),\qquad
  u_n(\hat k)\le14\exp\Big(-n\,\pmin^2\big(c\sqrt K\Delta\big)^{4K-4}\Big),
\end{equation}
where the second bound holds as soon as $n\ge C_0d/(\pmin^2\Delta^4)$. Conversely, if $\pmin\le1/K$, no estimator can make one of $o_n(\hat k)$ and $u_n(\hat k)$ smaller than $\frac14\exp(-n\,\pmin^2(C\sqrt K\Delta)^{4K-4})$ unless the other is larger than $\frac12$, and the two cannot both be small before $n$ is of order $d/(\pmin^2\Delta^4)$. Here $C_0$ and $c<C$ are positive absolute constants; they are given explicitly below, although we made no effort to optimise them. The upper bounds are Theorem~\ref{thm:rates}, the lower bounds Theorem~\ref{thm:lb}. So each of the two errors decays exponentially in $n$, with an exponent equal to $\pmin^2(\sqrt K\Delta)^{4K-4}$ up to a factor $e^{O(K)}$, and with no dependence on the diameter of the set of atoms. That the diameter plays no role may seem surprising, but a large diameter means that some atoms are far from the others, which only makes the problem easier.

The rate does not depend on the dimension: $d$ only enters through the sample size from which the underestimation bound holds, which is the cost of finding the subspace spanned by the atoms. So, apart from this cost, the problem is no harder in dimension $d$ than on a line, and, up to a factor $e^{O(K)}$ in the exponent, atoms on a line are the hardest configurations. The reason is that separating two mixing measures is governed by polynomial interpolation at their atoms~\cite{WY20}. Here, the order can be estimated as soon as the Lagrange basis at the atoms has a small norm (Section~\ref{sec:spectral-sketch}). On a line there is no choice for this basis; in higher dimension there are many, and we show that the best one is never worse than on a line by more than a factor $e^{O(k)}$ (Theorem~\ref{thm:A}).

The upper bounds in~\eqref{eq:intro:main} are constructive: they are achieved by an explicit and computable estimator. Our approach is inspired by~\cite{WY20}, where a method of moments is shown to be optimal for estimating the mixing measure, and by the work of Lindsay, in which the order is read from the Hankel matrices of the moments of $\mu$~\cite{Lindsay89}. The traditional approach, through the determinants of these Hankel matrices~\cite{DG97}, has however three defects, detailed in Section~\ref{sec:toeplitz}: the determinants carry a much weaker signal on the order than the smallest nonzero eigenvalue, the empirical moments are not sub-Gaussian, and the Hankel matrices depend on the distance of the atoms to the origin.

The issues with moment matrices disappear on the Fourier side. The characteristic function $\varphi_\mu$ of $\mu$ is bounded, it is estimated without bias by bounded statistics, and a translation of $\mu$ only multiplies it by a phase. Toeplitz matrices of trigonometric moments are already proposed in~\cite{DG97} as an alternative to Hankel matrices, again through their determinants, for atoms in a bounded interval, and with guarantees whose constants depend on $\mu$. We use instead the smallest nonzero eigenvalue of a Toeplitz operator built from $\varphi_\mu$, in any dimension: this operator has rank $k$, and our estimator counts the eigenvalues of its empirical version above a threshold (Section~\ref{sec:toeplitz}). Unlike likelihood ratio tests and minimum distance estimators, which require non-convex optimisation, the estimator only requires the spectrum of an explicit operator, which can be computed to any precision from explicit finite matrices (Section~\ref{sec:computation}).

The threshold of our estimator trades overestimation for underestimation: raising it lowers the first error and increases the second. The rates of~\eqref{eq:intro:main} require a threshold that depends on $K$, $\pmin$ and $\Delta$; this cannot be avoided if the overestimation error is to be exponentially small in $n$~\cite{Chambaz06}, see Section~\ref{sec:relat-works-comp}. We also determine the sample complexity of the problem, that is, the number of observations needed to recover the order of a given mixture with a prescribed probability (Section~\ref{sec:sample}); this is the form of the results of~\cite{LZ24,LZ26}.

Two intermediate results may be of interest beyond mixtures. The first is the lower bound on the spectrum of the Toeplitz operator (Theorem~\ref{thm:spectrum-toeplitz}), which amounts to a bound on the smallest eigenvalue of the Gaussian kernel matrix of separated points: if $\theta_1,\dots,\theta_k\in\R^d$ are at mutual distances at least $\Delta$ and $\sigma\Delta\sqrt k\le1$, then
\begin{equation*}
  \lmin\Big(\big[e^{-\sigma^2\|\theta_i-\theta_j\|^2/2}\big]_{i,j\le k}\Big)\ \ge\ \frac{e^{-26k}}{k^2}\,\big(\sigma\Delta\sqrt k\big)^{2(k-1)}.
\end{equation*}
The second is the construction behind it, mentioned above (Theorem~\ref{thm:A}): for separated points of a ball of $\R^d$, one of them at the origin, a polynomial of small norm that equals one at the origin and vanishes at the others, which bounds the smallest norm of interpolating polynomials. Both bounds are non-asymptotic, sharp up to a factor $e^{O(k)}$ (Lemma~\ref{lem:sharp} for the first, Appendix~\ref{app:sharpness} for the second), and free of the dimension; the first is also free of the diameter of the set of points. Matrices of this kind govern the stability of super-resolution and of interpolation by radial basis functions~\cite[Chapter~12]{Wendland05}. The closest results are the bounds of~\cite{KN20,Li25,DB24,DB26} for multivariate Vandermonde matrices, which have the same exponent in the separation; they are compared with ours, and the link with polynomial interpolation is discussed, in Section~\ref{sec:discussions}.

The lower bounds in Theorem~\ref{thm:lb} are proved by two-point arguments. For the rate, we use two mixing measures on a line, with $K$ and $K-1$ alternating atoms and the same moments up to order $2K-3$, built on the zeros of discrete Chebyshev polynomials. For the dimension, we test one atom against two atoms in an unknown direction, in the spirit of~\cite[Theorem~10]{WZ22}.

\subsection{Related works and comparison}
\label{sec:relat-works-comp}

\paragraph{Order estimation.} Given an upper bound on the order and atoms in a fixed ball, penalised likelihood estimators are consistent as soon as the penalty diverges and is $o(n)$~\cite{Keribin00}; the upper bound on the order is no longer needed in~\cite{Gv13}, where $\log(\log(n))$ is shown to be the smallest order of the penalty that gives strong consistency. The likelihood ratio statistic is badly behaved in normal mixtures, and the tests of~\cite{CL09,CLF12} modify it so as to have a simple limit distribution under the null. A minimum Hellinger distance estimator is shown to be strongly consistent in~\cite{WS06}. The estimators based on Hankel determinants~\cite{Lindsay89,DG97} were discussed above; for the Toeplitz version of~\cite{DG97}, the probability of error is at most $\exp(-a_\mu\,n\,l(n)^2)$, where $l(n)\to0$ is the penalty and $a_\mu>0$ depends on $\mu$. In all these results $\mu$ is fixed, and the constants, when there are any, depend on $\mu$ in an unspecified way.

In practice the maximum likelihood estimator is computed by the EM algorithm, and the known guarantees for EM do not cover this use. For more than two components they are local: started close to the true parameters, and under a separation of the means that grows with the number of components, EM converges to a neighbourhood of the true parameters at the statistical rate~\cite{KC20,BKL25}. Without separation, convergence to the maximum likelihood estimator from a random start is known for the symmetric mixture of two components only~\cite{WZ22}, and EM is slow when two components are fitted to a single Gaussian~\cite{DHK+20}. So little is known about penalised likelihood as it is computed in practice when the components are not well separated, or when too many are fitted.

Several methods read the order from a fit with too many components, whose superfluous atoms either carry a small weight or lie close to another atom. In Bayesian mixtures the posterior empties the superfluous components when the Dirichlet parameters are smaller than half the dimension of the component parameter, and merges them when they are larger~\cite{RM11}; by itself this is not an estimator of the order, as no rule decides which weights are small; the Merge-Truncate-Merge procedure of~\cite{GHN21} post-processes the posterior so that its number of atoms is consistent. The Group-Sort-Fuse procedure~\cite{MK21} penalises the likelihood by the distances between neighbouring atoms, and the dendrogram of~\cite{DDM+24} merges the atoms of the overfitted maximum likelihood estimator pair by pair and cuts where the cost of merging exceeds a threshold. Both select the order with probability tending to one, given an upper bound on the order and a compact parameter set, when the tuning parameter tends to zero slowly enough: more slowly than $(\log(n)/n)^{1/2}$ for the cut level of the dendrogram of~\cite{DDM+24}, whose heights are squared distances between atoms, and at a rate of order $n^{-1/4}$, up to logarithmic factors, for the SCAD and MCP penalties of~\cite{MK21}. These guarantees are pointwise: they are limits as $n\to\infty$ with the mixing measure fixed, and the case of a mixing measure that varies with $n$ is left open in~\cite{MK21}. Such procedures cannot be optimal over $\mathcal M(K,\pmin,\Delta)$. Their tuning parameters tend to zero at rates that do not depend on $\pmin$ and $\Delta$, so that they are consistent at every mixing measure; by~\cite[Theorem~6]{Chambaz06}, their probability of overestimating the order then cannot decay exponentially in $n$, whereas over $\mathcal M(K,\pmin,\Delta)$ it can decay like $\exp\big(-n\,\pmin^2(c\sqrt K\Delta)^{4K-4}\big)$ (Theorem~\ref{thm:rates}).

The two errors, underestimation and overestimation, are studied separately in~\cite{Chambaz06,CR08a}, and our results are closest in spirit to these works. It is shown in~\cite[Theorem~6]{Chambaz06} that an estimator whose probability of overestimating the order stays bounded away from one at every mixture has an underestimation probability that decays at best exponentially in $n$, with an exponent given by a relative entropy, and that an estimator whose probability of underestimating stays bounded away from one at every mixture has an overestimation probability that decays at best like $e^{-o(n)}$. This trade-off is illustrated in~\cite[Theorem~4]{CR08a} with a Bayesian estimator that achieves, for mixtures, an underestimation error $O(e^{-an})$ and an overestimation error $O((\log(n))^b/\sqrt n)$, with constants that depend on $\mu$. Our lower bound, Theorem~\ref{thm:lb}, is a quantitative and non-asymptotic version of~\cite[Theorem~6]{Chambaz06} over the class $\mathcal M(K,\pmin,\Delta)$: when the estimator is only required to work on $\mathcal M(K,\pmin,\Delta)$, both errors can be exponentially small, at a rate that we determine and that tends to zero with $\pmin$ and $\Delta$ (Remark~\ref{rem:lb:chambaz}). Accordingly, our estimator is tuned to $\mathcal M(K,\pmin,\Delta)$ and is not consistent outside it. If one is only looking for consistent estimation at every mixing measure, our estimator with a threshold that tends to zero achieves it, with an underestimation error that decays exponentially and an overestimation error of the form $e^{-o(n)}$ (Section~\ref{sec:empirical}).

Non-asymptotic results are few. Testing one component against two, with unknown means, is treated in~\cite{LMM16}: for a mixing proportion $\varepsilon$ and means at a bounded distance $\Delta$, the minimax separation is $\varepsilon(1-\varepsilon)\Delta^2\gtrsim n^{-1/2}$, which agrees with the rate of~\eqref{eq:intro:main} for $K=2$ and $d=1$; our results can be seen as an extension to any number of components. In a nonparametric model where several variables are independent given the component, the order is the rank of an integral operator under a linear independence assumption, and it is estimated in~\cite{KM21} by thresholding its singular values, with non-asymptotic guarantees; this is close in spirit to our estimator. For Gaussian location mixtures whose number of components may grow like $\log(n)/\log(\log(n))$, the posterior is shown in~\cite{OL23} to concentrate on the true number of components under a joint condition on the separation and the weights. The works closest to ours are~\cite{LZ24,LZ26}, which we discuss next.

\paragraph{The results of~\cite{LZ24,LZ26}.} After starting this work we became aware of~\cite{LZ24,LZ26}, which address the same question in terms of sample complexity, with related tools: the order is estimated by thresholding the singular values of matrices of values of the empirical characteristic function. For $d=1$, the exponent $4k-4$ of the separation is shown to be necessary and sufficient at fixed $k$, with a threshold that depends on the unknown order, weights and separation, and for means in a known interval~\cite{LZ24}. For $d>1$ the sufficient exponent is $8k-8$, and the gap is left open~\cite{LZ26}. Our results close this gap, make the dependence on the order and on the weights explicit, and remove the bound on the means; in terms of sample complexity, they also give the exponent $4k-4$ with a threshold that does not depend on the unknown parameters. The comparison is made in Section~\ref{sec:sample}.

\paragraph{Learning the components.} A large literature, mostly in computer science, studies the estimation of the means when the order is known, as a function of the separation. For identical spherical components with known weights, a separation of order $\sqrt{\log(1/\pmin)}$ suffices for a number of samples polynomial in $k$, $d$, $\log(1/\pmin)$ and a bound on the norms of the means~\cite[Theorem~5.1]{RV17}. Most results are stated for equal weights, $\pmin=1/k$, where this separation is of order $\sqrt{\log(k)}$; it is then also necessary when $d$ is at least of order $\log(k)$~\cite{RV17}, and polynomial-time algorithms now come close to it: $k^{\epsilon}$ for every fixed $\epsilon>0$ in~\cite{HL18}, $(\log(k))^{1/2+c}$ in~\cite{LiLiu21}, and $\sqrt{\log(k)}$ in~\cite{DK24} when the largest distance between the means is of the order of the smallest. The last two works rest on the identity that underlies our approach: the expectation of the Hermite tensor of degree $t$ of an observation is the moment tensor $\sum_jp_j\theta_j^{\otimes t}$ of the mixing measure. They use it at a degree of order $\log(k)$ to decide whether two observations come from the same component, which requires separation. The deconvolved characteristic function that we use is the generating function of these tensors, so we use all degrees at once, in a regime where no observation can be attributed to a component. In low dimension the threshold is smaller: it is of order $d/\sqrt{\log(k)}$ when $d\lesssim\log(k)/\log(\log(k))$~\cite{QGR+22}, hence $1/\sqrt{\log(k)}$ for $d=1$. Below these thresholds, learning remains possible without any separation, at a cost that is polynomial for a fixed number of components only~\cite{KMV10,MV10,BS10}; tight rates are known for two components~\cite{HP15}. Another way around these thresholds is to exclude degenerate configurations, such as atoms on a line, which are, up to constants, the hardest configurations of our class; we come back to this in Section~\ref{sec:discussions}.

The works on learning the components assume that the order is known, or bounded~\cite{MV10,LiLiu21}, and their thresholds concern the estimation of the means: they say nothing about the order, which could a priori be easier to estimate. Indeed, for $d=1$ and without separation, the number of components needed to fit the density within $\epsilon$ in total variation can be determined up to a logarithmic factor from a number of samples polynomial in $k/\epsilon$~\cite{LLM22}. For the exact order, in our regime $\sqrt K\Delta\le1$, which lies below all these thresholds, we show that the cost is exponential: the optimal rate $\pmin^2(\sqrt K\Delta)^{4K-4}$ is exponentially small in $K$. Our method is closest to the analysis of~\cite{BS10}, where the distance between two mixtures is bounded from below through their Fourier transforms near the origin and the Vandermonde matrix of the means.

\paragraph{Estimating the mixing measure.} In statistics the usual target is the mixing measure itself, in Wasserstein distance, with no separation between the atoms and no lower bound on the weights. For $d=1$, a rate $n^{-1/4}$ was claimed in~\cite{Chen95} when the order is only bounded, against $n^{-1/2}$ when it is known, and extended to multivariate parameters in~\cite{Nguyen13}, as a posterior contraction rate; the inequality on which these works rest was corrected in~\cite{HN16a,HK18}. Around a mixing measure with $k_0$ atoms, the local minimax rate over mixing measures with at most $k$ atoms is $n^{-1/(4(k-k_0)+2)}$, which is parametric when $k=k_0$ and degrades with each superfluous atom, and the minimax rate over all of them is $n^{-1/(4k-2)}$; both are due to~\cite{HK18}, for one-parameter families and with a minimum distance estimator. For Gaussian location mixtures this rate is achieved, with a non-asymptotic bound and in linear time, by the denoised method of moments of~\cite{WY20}. In dimension $d$ the minimax rate is $(d/n)^{1/4}+n^{-1/(4k-2)}$~\cite{DWY+23}, and a faster algorithm is given in~\cite{FL23}. Location-scale Gaussian mixtures, where the rates are slower, are treated in~\cite{HN16}.

The exponent $4k-2$ and our exponent $4K-4$ have the same origin. Two mixing measures with $k$ atoms can have the same moments up to order $2k-2$~\cite{WY20}, which limits the estimation of the mixing measure; a measure with $K$ atoms and one with $K-1$ atoms can only agree up to order $2K-3$, which limits the estimation of the order. Likewise, the term $(d/n)^{1/4}$ of~\cite{DWY+23} is the lower bound of~\cite[Theorem~10]{WZ22}, and our condition $n\gtrsim d/(\pmin^2\Delta^4)$ comes from the same construction: one atom against two atoms in an unknown direction. The difference is that the Wasserstein distance does not require telling apart atoms that are close to each other, or detecting those that are light, which is why no assumption on the smallest weight and the separation is needed there.

\paragraph{Mixtures and super-resolution.} The characteristic function of the mixture is that of $\mu$ times a known factor, so recovering $\mu$ is a deconvolution problem, and when the atoms are close to each other it is one of super-resolution. This connection has been used in both directions. In~\cite{HK15}, an algorithm for super-resolution from random frequencies is applied to Gaussian mixtures through the deconvolved empirical characteristic function, and in~\cite{QGR+22,LZ24,LZ26} the means or the order are estimated from values of this function. The estimator of~\cite{DGMM21} is a convex program over measures, borrowed from super-resolution, which has exactly as many atoms as the mixing measure when $n$ is large enough. Conversely, the resolution limit of an optical system is studied in~\cite{CM21} as the problem of locating a known number of sources in a mixture of Airy disks, which is the counterpart of learning the components, not of estimating the order. Toeplitz matrices of trigonometric moments appear in the estimator of~\cite{DG97} and in~\cite{MWY25}, where the smallest eigenvalue of such a matrix bounds from below the error of approximation of a Gaussian mixture by mixtures with fewer components. For mixtures, lower bounds on such eigenvalues for separated atoms are obtained from Vandermonde matrices in dimension one~\cite{LZ24}; Theorem~\ref{thm:spectrum-toeplitz} gives one in every dimension.

\paragraph{Organisation.} Section~\ref{sec:toeplitz} introduces the Toeplitz operator and its spectral bound (Theorem~\ref{thm:spectrum-toeplitz}), and sketches its proof. Section~\ref{sec:estimation} presents the estimator and the bounds on its two errors, in every dimension; it also determines the sample complexity, and explains how to compute the estimator. Section~\ref{sec:minimax-lower-bound} states the lower bounds and sketches their proof, and Section~\ref{sec:discussions} discusses the results. The proofs are in the appendices: after facts on tensors and polynomials in Appendix~\ref{app:tensors}, the spectral bound and its sharpness in Appendix~\ref{sec:proof-thm:sp-toepl}, the construction of the Lagrange polynomials (Theorem~\ref{thm:A}) in Appendix~\ref{app:lagrange}, the estimation of the subspace in Appendix~\ref{sec:proof-subspace}, the estimator in Appendix~\ref{sec:proof-estimator}, and the lower bounds in Appendix~\ref{sec:proof-lower-bound}.

\section{The Toeplitz operator and its spectrum}
\label{sec:toeplitz}

For $d=1$, the Hankel matrices of the moments of $\mu$ are nonsingular up to size $k$ and singular beyond~\cite[Theorem~2A]{Lindsay89}, and their determinants have an explicit expression~\cite{Lindsay89a}, which makes them natural statistics for the order. Building on this, the order is estimated in~\cite{DG97} by comparing the estimated determinants with a penalty larger than $n^{-1/2}$, the rate at which they are estimated; the resulting estimator is consistent, but it cannot be optimal with such a penalty. By the formula of~\cite{Lindsay89a}, the determinant of the largest nonsingular Hankel matrix is $\prod_jp_j\prod_{i<j}(\theta_i-\theta_j)^2$, which is of order $\Delta^{k(k-1)}$ for $k$ atoms at mutual distances of order $\Delta$. For it to exceed a penalty larger than $n^{-1/2}$, $n$ must be at least of order $\Delta^{-2k(k-1)}$, much more than the $\Delta^{-(4k-4)}$ that the rate of~\eqref{eq:intro:main} requires, as soon as $k\ge3$. The determinant is the product of all the eigenvalues, most of which are small, so the signal on the order is much weaker in it than in the smallest nonzero eigenvalue, which should be used instead. Other issues remain. The moments are estimated through Hermite polynomials, which are not sub-Gaussian; this can be fixed by trimmed means or medians of means, at the price of extra tuning parameters. More seriously, the moments of order $r$ grow like the $r$-th power of the distance of the atoms to the origin, so the spectrum of the Hankel matrix and the accuracy of its estimator depend on the radius of the smallest ball containing the atoms, and it is unclear whether this can be fixed.

To avoid these issues, we replace the moments of $\mu$ by its characteristic function $\varphi_\mu(t)=\sum_{j=1}^kp_je^{i\inner t{\theta_j}}$, and Hankel matrices by Toeplitz matrices. Given distinct points $t_1,\dots,t_L$, which we call the \emph{design} points, the matrix $[\varphi_\mu(t_a-t_b)]_{1\le a,b\le L}$ has rank $k$ as soon as the design is good enough, its entries are bounded and are estimated by bounded statistics, and its spectrum is invariant under translations of $\mu$. For $d=1$ and an equispaced design it is a Toeplitz matrix, as in~\cite{DG97} and in the matrix pencil method~\cite{HS90}. The drawback of this approach is the choice of the design: an equispaced grid generalises poorly to higher dimension, and the best choice would be a design adapted to the atoms. For recovering $k$, a Gaussian design, which does not depend on the atoms, suffices.

\subsection{Definition and spectral bound}
\label{sec:toeplitz-spectrum}

It is convenient to see the design as a measure $\nu=\sum_{a=1}^L\delta_{t_a}$, and the Toeplitz matrix above as an operator on $\LP(\nu)$. The spectrum is the same, and this formulation makes sense for any design measure. We keep the name Toeplitz, as $\varphi_\mu(x-y)$ depends on $x-y$ only.

\begin{definition}[Toeplitz operator]
  \label{def:toeplitz}
  Let $\mu$ be a probability measure on $\R^d$, with characteristic function $\varphi_\mu(t)=\int e^{i\inner\theta t}\dd\mu(\theta)$, and let $\nu$ be a finite measure on $\R^d$ (the \emph{design}). The Toeplitz operator of $\mu$ with design $\nu$ is the operator $\TOEPLITZ_{\mu}$ on $\LP(\nu)$ given by
  \begin{equation*}
    (\TOEPLITZ_{\mu}f)(x) = \int \varphi_{\mu}(x - y)f(y) \intd \nu(y).
  \end{equation*}
\end{definition}

Since $|\varphi_\mu|\le1$ and $\nu$ is finite, the function $(x,y)\mapsto\varphi_\mu(x-y)$ lies in $\LP(\nu\otimes\nu)$, so $\TOEPLITZ_\mu$ is Hilbert--Schmidt. It is self-adjoint because $\varphi_\mu(y-x)=\overline{\varphi_\mu(x-y)}$, and positive semidefinite because $\innerL{\TOEPLITZ_\mu f}{f}=\int\big|\int e^{-i\inner\theta y}f(y)\dd\nu(y)\big|^2\dd\mu(\theta)$.
For a compact self-adjoint operator $A$, we write $\lambda_1(A)\ge\lambda_2(A)\ge\dots$ for its eigenvalues, given by $\lambda_l(A)=\sup_{\dim(V)=l}\inf_{v\in V,\|v\|=1}\inner{Av}v$, and $\|A\|_{\mathrm{op}}$ and $\|A\|_{\mathrm{HS}}$ for its operator and Hilbert--Schmidt norms. Weyl's inequality reads $|\lambda_l(A)-\lambda_l(B)|\le\|A-B\|_{\mathrm{op}}\le\|A-B\|_{\mathrm{HS}}$.

In the sequel, the design is Gaussian, $\nu=N(0,\sigma^2I_d)$, with a free parameter $\sigma$, and we bound from below the nonzero eigenvalues of $\TOEPLITZ_{\mu}$.

\begin{theorem}
  \label{thm:spectrum-toeplitz}
  Let $\mu = \sum_{j=1}^kp_j\delta_{\theta_j}$ with distinct atoms, weights $p_j\ge\pmin>0$ and, if $k\ge2$, separation $\min_{i\ne j}\|\theta_i-\theta_j\|\ge\Delta>0$. Let $\nu = N(0,\sigma^2I_d)$ with $\sigma>0$ and $\sigma\Delta\sqrt k\le1$. Then $\TOEPLITZ_{\mu}$ has rank $k$, so $\lambda_k(\TOEPLITZ_\mu)$ is its smallest nonzero eigenvalue, and
  \begin{equation*}
    \lambda_k(\TOEPLITZ_{\mu})\ \geq\ \frac{\pmin}{k^2}\,e^{-26k}\,\big(\sigma\Delta\sqrt k\big)^{2(k-1)}.
  \end{equation*}
  For $k=1$, $\lambda_1(\TOEPLITZ_\mu)=1$.
\end{theorem}

The bound depends neither on the dimension nor on the diameter of the set of atoms. The condition $\sigma\Delta\sqrt k\le1$ is a normalisation: $\Delta$ is only a lower bound on the separation, so when the atoms are further apart the theorem applies with $\Delta=1/(\sigma\sqrt k)$, and gives $\lambda_k(\TOEPLITZ_\mu)\ge\pmin e^{-26k}/k^2$. The bound is sharp up to the factor $e^{O(k)}$, as the following lemma shows. It is proved in Appendix~\ref{sec:proof-sharp}.

\begin{lemma}[Sharpness]\label{lem:sharp}
Let $k\ge2$, $0<\pmin\le1/k$, $\Delta>0$, and let $u\in\R^d$ be a unit vector. Let $\mu=\sum_{j=1}^kp_j\delta_{\theta_j}$ with $\theta_j=(j-1)\Delta u$, where $p_{j_0}=\pmin$ for an index $j_0$ maximising $\binom{k-1}{j-1}$ over $1\le j\le k$, a middle atom, and $p_j=(1-\pmin)/(k-1)$ for $j\ne j_0$, and let $\nu=N(0,\sigma^2I_d)$ with $\sigma>0$. Then
\[
\lambda_k(\TOEPLITZ_\mu)\ \le\ \pmin\,k^2\Big(\frac{\sigma\Delta\sqrt k}2\Big)^{2(k-1)}.
\]
\end{lemma}

\subsection{Sketch of the proof of Theorem~\ref{thm:spectrum-toeplitz}}
\label{sec:spectral-sketch}

The rest of the paper only uses Theorem~\ref{thm:spectrum-toeplitz}; this section explains where the exponent $2(k-1)$ and the independence from the dimension and from the diameter of the set of atoms come from.

Let $D_p=\diag(p_1,\dots,p_k)$, and let $G_\sigma=\big[e^{-\sigma^2\|\theta_j-\theta_l\|^2/2}\big]_{j,l\le k}$ be the Gram matrix of the atoms for the Gaussian kernel. The first step is algebraic: we show in Proposition~\ref{prop:structure} that $\TOEPLITZ_\mu=F^*F$ for an explicit operator $F$ from $\LP(\nu)$ to $\C^k$, and that $FF^*=D_p^{1/2}G_\sigma D_p^{1/2}$. So the nonzero eigenvalues of $\TOEPLITZ_\mu$ are those of $D_p^{1/2}G_\sigma D_p^{1/2}$. Hence $\lambda_k(\TOEPLITZ_\mu)\ge\pmin\lmin(G_\sigma)$, and the theorem is a lower bound on the smallest eigenvalue of a Gaussian kernel matrix.

The second step bounds this eigenvalue from below through polynomials, whose size we measure through tensors. The tensors we use are elements of $(\C^d)^{\otimes r}$ for some $r\ge0$, their order, with the convention $(\C^d)^{\otimes0}=\C$ and $y^{\otimes0}=1$. We equip $(\C^d)^{\otimes r}$ with the inner product $\innerF\cdot\cdot$ defined on products of vectors by $\innerF{v_1\otimes\dots\otimes v_r}{w_1\otimes\dots\otimes w_r}=\prod_{i=1}^r\inner{v_i}{w_i}$ and extended by sesquilinearity, where $\inner vw=\sum_iv_i\overline{w_i}$, so that $\innerF{y^{\otimes r}}{z^{\otimes r}}=\inner yz^r$ for $y,z\in\R^d$, and with the Frobenius norm $\|A\|_{\mathrm F}=\innerF{A}{A}^{1/2}$. A tensor is symmetric if it is invariant under permutations of the factors; Appendix~\ref{app:tensors} makes this precise and collects the facts on tensors used in the proofs. A polynomial is written $P=\sum_rP_r$ with $P_r(y)=\innerF{A_r}{y^{\otimes r}}$ and $A_r$ a symmetric tensor of order $r$. Symmetry makes $A_r$ unique, since homogeneous polynomials of degree $r$ on $\R^d$ correspond one to one to symmetric tensors of order $r$~\cite[\S2.6.4]{Landsberg12}; without symmetry, $e_1\otimes e_2$, $e_2\otimes e_1$ and $\frac12(e_1\otimes e_2+e_2\otimes e_1)$ would all represent $y_1y_2$. So the norms below are well defined:
\[
\|P\|^2=\sum_r\|A_r\|_{\mathrm F}^2,\qquad \|P\|_\sigma^2=\sum_r\frac{r!}{\sigma^{2r}}\|A_r\|_{\mathrm F}^2 .
\]

\begin{proposition}[Lagrange polynomials]\label{prop:lagrange}
Suppose that for every $j$ there is a polynomial $P^{(j)}$ with $P^{(j)}(0)=1$ and $P^{(j)}(\theta_l-\theta_j)=0$ for $l\ne j$. Then
\[
\lambda_k(\TOEPLITZ_\mu)\ \ge\ \Big(\sum_j\frac{\|P^{(j)}\|_\sigma^2}{p_j}\Big)^{-1},\qquad \lmin(G_\sigma)\ \ge\ \Big(\sum_j\|P^{(j)}\|_\sigma^2\Big)^{-1}.
\]
\end{proposition}

The duality with interpolation is classical: see~\cite{Gautschi62} for Vandermonde matrices, and~\cite[Proposition~2.12]{LL21}, \cite[Lemma~2.2]{KN20}, \cite[Proposition~3.1]{Li25} in super-resolution. We say that a polynomial $P$ \emph{kills} a finite set $Y\subset\R^d$ if $P(0)=1$, $P=0$ on $Y$ and $\deg(P)\le|Y|$. By Proposition~\ref{prop:lagrange}, it is enough to build, for each $j$, a polynomial $P$ of small $\|\cdot\|_\sigma$-norm that kills $Y=\{\theta_l-\theta_j:l\ne j\}$, a set of $k-1$ points such that $\{0\}\cup Y$ is $\Delta$-separated.

The third step is the construction of such a polynomial. The points are killed in groups: if $P_1$ kills $G_1$ and $P_2$ kills $G_2$, and the two sets are disjoint, then $P_1P_2$ kills $G_1\cup G_2$. The points far from the origin are handled first. Each point $y$ of $Y$ with $\|y\|\ge\sqrt k/\sigma$ is killed by the affine factor $1-\inner{\cdot}{y}/\|y\|^2$, and the product $P_f$ of these factors satisfies $\|P_f\|_\sigma^2\le2^{k-1}$ (Lemma~\ref{lem:far}): in the $\|\cdot\|_\sigma$-norm, far points are cheap, which is why the diameter of the set of atoms does not enter the bound. Let $P_c$ be a polynomial that kills the other points. Then $P=P_cP_f$ has degree at most $k-1$, it kills $Y$, and we show in Lemma~\ref{lem:prodsigma} that $\|P_cP_f\|_\sigma^2\le2^{k-1}k\,\|P_c\|_\sigma^2\|P_f\|_\sigma^2$, so that $\|P\|_\sigma^2\le k\,4^{k-1}\|P_c\|_\sigma^2$. Hence it remains to kill the points of $Y\cap\bar B(0,\sqrt k/\sigma)$.

Let $X$ be the set of these points, divided by $2\sqrt k/\sigma$: it lies in the ball of radius $\frac12$, and $\{0\}\cup X$ is $\delta$-separated with $\delta=\sigma\Delta/(2\sqrt k)$. If $Q$ kills $X$, then $P_c=Q\big(\cdot\,\sigma/(2\sqrt k)\big)$ kills the points of $Y \cap \bar{B}(0,\sqrt{k}/\sigma)$; and since $Q$ has degree less than $k$, we establish in Lemma~\ref{lem:rescale} that $\|P_c\|_\sigma\le\|Q\|$. So the construction reduces to killing $X$ in the somewhat easier to handle $\|\cdot\|$-norm, which is the following theorem.

\begin{theorem}[Killing a set in a ball]\label{thm:A}
Let $X\subset\bar B(0,\frac12)\subset\R^d$ be nonempty and $\delta\in(0,1]$, with $|X|\,\delta\le1$ and $\{0\}\cup X$ $\delta$-separated. Then there is a polynomial $Q$ that kills $X$ with
\[
\|Q\|^2\ \le\ \frac{e^{20|X|}}{\big(|X|!\,\delta^{|X|}\big)^2}.
\]
\end{theorem}

Combining Theorem~\ref{thm:A} with the two reductions above, stated together in Lemma~\ref{lem:transfer}, gives Proposition~\ref{prop:lagrange-origin}: there is a polynomial $P$ that kills $Y$ with $\|P\|_\sigma^2\le k\,e^{26k}(\sigma\Delta\sqrt k)^{-2(k-1)}$. Proposition~\ref{prop:lagrange} then gives Theorem~\ref{thm:spectrum-toeplitz}.

It remains to explain how a polynomial of small $\|\cdot\|$-norm that kills $X$ is built, with $X$ and $\delta$ as in Theorem~\ref{thm:A}; this is the content of Appendix~\ref{app:lagrange}. On a line this is elementary (Appendix~\ref{app:sharpness}). The product of the affine factors $1-\inner{\cdot}{x}/\|x\|^2$, one per point of $X$, kills $X$, and since the $i$-th closest point to the origin is at distance at least $\lceil i/2\rceil\delta$, its norm is at most $e^{O(|X|)}/(|X|!\,\delta^{|X|})$. In higher dimension this product fails, because many points can be at the same distance from the origin. On a regular simplex of side $\delta$ with the origin as a vertex it costs $\delta^{-|X|}$, too much by a factor of order $|X|!$, whereas a single affine factor vanishing on the hyperplane through the other vertices kills them all at a cost of order $1/\delta$. So the polynomial must kill many points at the price of one factor.

The polynomial is a product of polynomials, each killing a group of points, and we measure its cost with $\|Q\|_{\ell_1}=\sum_r\|A_r\|_{\mathrm F}\ge\|Q\|$, where the $A_r$ are the tensors of $Q$. Since $\|Q_1Q_2\|_{\ell_1}\le\|Q_1\|_{\ell_1}\|Q_2\|_{\ell_1}$ (Lemma~\ref{lem:norms1}), the costs $\log(\|Q\|_{\ell_1}^2)$ of killing disjoint groups add up. Theorem~\ref{thm:A} then follows by induction (Proposition~\ref{prop:induction}) from the following statement.

\begin{proposition}[The best price]\label{prop:best-price}
Let $X$ and $\delta$ be as in Theorem~\ref{thm:A}. Every nonempty $X'\subset X$ contains a nonempty group $G$ that is killed by a polynomial $Q$ with
\begin{equation}
  \label{eq:sketch-target}
  \log(\|Q\|_{\ell_1}^2)\ \le\ |G|\Big(2\log\Big(\frac{1}{|X'|\delta}\Big)+20\Big).
\end{equation}
\end{proposition}

Indeed, we apply the proposition to $X'=X$, remove the group that has been killed, apply it again to the remaining points, and so on until no point is left. The product of the polynomials obtained kills $X$. At a stage where $m$ points remain, each point of the group that is killed costs at most $2\log(1/(m\delta))+20$, so the total cost is at most $\sum_{i\le|X|}\big(2\log(1/(i\delta))+20\big)$, which is the bound of Theorem~\ref{thm:A}. Up to the additive constant $20$ per point, the right-hand side of~\eqref{eq:sketch-target} is the price paid on a line, per point; the claim is that some group always does as well.

Whether a group of points is cheap to kill depends on its geometry, through the following quantities.

\begin{definition}[Geometry of a group]\label{def:geometry}
Let $G\subset\R^d$ be finite and nonempty. Its \emph{diameter} and its \emph{distance to the origin} are $D(G):=\diam(G)$ and $r(G):=\min_{x\in G}\|x\|$. Let $\aff(G)$ be the affine hull of $G$ and $p_G$ the point of $\aff(G)$ nearest to the origin; the \emph{affine depth} of $G$ is $\alpha(G):=\|p_G\|$, the distance from the origin to $\aff(G)$. If $G$ is $\delta$-separated, its \emph{line excess} is
\begin{equation*}
  \Phi(G):=\max_{x\in G,\ \rho\ge0}\ \frac{|G\cap\bar B(x,\rho)|}{1+2\rho/\delta}.
\end{equation*}
Finally, $G$ is a \emph{cluster} if $|G|\ge2$ and $D(G)<r(G)/8$.
\end{definition}

If $|G|\ge2$ and $G$ is $\delta$-separated, then $D(G)\ge\delta$. Moreover $\alpha(\{y\})=\|y\|$, and $\alpha(G)\le r(G)$ in general. A closed ball of radius $\rho$ meets a $\delta$-separated subset of a line in at most $1+2\rho/\delta$ points, so $\Phi(G)$ measures how much more crowded than a segment the group can be; in particular $\Phi(G)\ge1$, with equality on a line. The maximum is attained (Lemma~\ref{lem:line-excess}).

Two polynomials are used. The first is the affine factor $1-\inner{\cdot}{p_G}/\|p_G\|^2$. It kills $G$, whatever the number of its points, and its $\|\cdot\|_{\ell_1}$-norm is $1+1/\alpha(G)$ (Proposition~\ref{prop:affine-killer}). Hence~\eqref{eq:sketch-target} holds as soon as $\alpha(G)\ge\frac32e^{-10|G|}|X'|\delta$; we then say that the affine hull of $G$ is \emph{far from the origin} (Lemma~\ref{lem:far-hull-cheap}). The second polynomial handles clusters.

\begin{proposition}[Cluster killer]
\label{prop:cluster-killer}
Put $\Omega(G):=\big(9.36\log(\Phi(G))+45\big)\,D(G)/\delta$. Every cluster $G$ with $|G|\ge0.685\,\Omega(G)$ is killed by a polynomial $P^{\mathrm{cl}}_G$ with $\deg(P^{\mathrm{cl}}_G)\le|G|$, and
\begin{equation}\label{eq:cluster-bound}
  \log(\|P^{\mathrm{cl}}_G\|_{\ell_1}^2)\ \le\ \Omega(G)\log\Big(\frac{1}{r(G)}\Big)+2.77\,|G| .
\end{equation}
\end{proposition}

The polynomial is a high power of an affine factor, which is $1$ at the origin and tiny on the cluster (Lemma~\ref{lem:affine-power}), corrected by a Lagrange interpolant of its values on the cluster (Lemma~\ref{lem:refine}), built from powers of a Fej\'er kernel (Proposition~\ref{prop:lagrange-small}). Apart from the term $2.77|G|$, the cost involves the cluster only through its diameter, its distance to the origin and its line excess, and not through the number of its points. Since $D(G)/\delta$ is the number of points that a $\delta$-separated segment of the same diameter can hold, a cluster that is much denser than a segment is cheap per point. On a line no cluster satisfies the hypothesis, as it has at most $1+D(G)/\delta$ points: the proposition is a statement about points that are not on a line.

That the two polynomials suffice rests on a purely geometric statement.

\begin{proposition}[A small dense ball]\label{prop:dense-ball}
Let $X$ and $\delta$ be as in Theorem~\ref{thm:A}, and let $X'\subset X$ be nonempty. If no nonempty group of $X'$ has its affine hull far from the origin, then $X'$ contains a cluster $G$ with
\[
|G|\ \ge\ \frac{\psi(G)}2\,\Omega(G),\qquad\text{where}\quad \psi(G)=\max\Big(1.37,\ \frac2{17.23}\log^+\Big(\frac{|X'|\delta}{r(G)}\Big)\Big).
\]
\end{proposition}

The reason is that, when all affine hulls are close to the origin, the points of $X'$ at a suitable distance $s$ from the origin lie in a thin cone around a subspace of low dimension (Lemma~\ref{lem:thin-cone}). Whatever $d$ is, this cone is covered by few balls of radius $s/16$ (Lemma~\ref{lem:covering}), so one of them contains many points, and the densest ball inside it is the required cluster (Corollary~\ref{cor:small-ball}).

Propositions~\ref{prop:cluster-killer} and~\ref{prop:dense-ball} prove Proposition~\ref{prop:best-price}, by a dichotomy. Let $X'\subset X$ be nonempty. Either some group of $X'$ has its affine hull far from the origin, and the affine factor kills this group with~\eqref{eq:sketch-target}. Or no group of $X'$ has this property, and Proposition~\ref{prop:dense-ball} gives a cluster $G$ in $X'$. Since $\psi(G)\ge1.37$, Proposition~\ref{prop:cluster-killer} applies to this cluster, and the second term of $\psi(G)$ pays for its distance to the origin: it gives $\Omega(G)\log(1/r(G))\le|G|\big(2\log(1/(|X'|\delta))+17.23\big)$, so the polynomial of Proposition~\ref{prop:cluster-killer} satisfies~\eqref{eq:sketch-target} as well. In both cases some group of $X'$ is killed at the price of Proposition~\ref{prop:best-price}, which proves it.

\section{Estimating the order}
\label{sec:estimation}

Section~\ref{sec:empirical} defines the estimator and bounds its two errors over the class $\mathcal M(K,\pmin,\Delta)$; for $d\le K-1$ they decay at the optimal rate. Section~\ref{sec:high-dimension-dk} extends these bounds to every dimension, by projecting the data on an estimated subspace. Section~\ref{sec:sample} determines the sample complexity of order estimation: the number of observations needed to recover the order of a given mixture with probability at least $1-\alpha$. This question is of interest on its own, and it is the form in which the results of~\cite{LZ24,LZ26} are stated, so it allows a direct comparison with them. Section~\ref{sec:computation} explains how to compute the estimator.

\subsection{The estimator and its two errors}
\label{sec:empirical}

In practice we only have access to an estimate $\widehat\TOEPLITZ_\mu$ of $\TOEPLITZ_\mu$, and we count its eigenvalues above a threshold $\tau>0$. Since $\TOEPLITZ_\mu$ has rank $k$ (Theorem~\ref{thm:spectrum-toeplitz}), Weyl's inequality shows that this count is at most $k$ as soon as $\|\widehat\TOEPLITZ_\mu-\TOEPLITZ_\mu\|_{\mathrm{op}}<\tau$, and at least $k$ as soon as $\|\widehat\TOEPLITZ_\mu-\TOEPLITZ_\mu\|_{\mathrm{op}}<\lambda_k(\TOEPLITZ_\mu)-\tau$. In the mixture model of Section~\ref{sec:introduction}, since $\E e^{i\inner tY}=\varphi_\mu(t)e^{-\|t\|^2/2}$, the characteristic function of $\mu$ is estimated without bias by $\hat\varphi_n$ below, and $\widehat\TOEPLITZ_\mu$ is $\TOEPLITZ_\mu$ with $\hat\varphi_n$ in place of $\varphi_\mu$:
\begin{equation*}
  \hat\varphi_n(t)=e^{\|t\|^2/2}\frac1n\sum_{s=1}^ne^{i\inner t{Y_s}},\qquad(\widehat\TOEPLITZ_\mu f)(x)=\int\hat\varphi_n(x-y)f(y)\dd\nu(y).
\end{equation*}
The error $E=\widehat\TOEPLITZ_\mu-\TOEPLITZ_\mu$ is then an average of $n$ i.i.d.\ centred operators, bounded in Hilbert--Schmidt norm in terms of
\begin{equation*}
  A_\nu=\iint e^{\|x-y\|^2}\dd\nu(x)\dd\nu(y),
\end{equation*}
and it is controlled by a Hoeffding-type inequality in Hilbert spaces~\cite[Theorem~3.5]{Pinelis94}, see also~\cite[Example~6.3]{BLM13}.

\begin{proposition}[Empirical Toeplitz]
  \label{prop:empirical-toeplitz}
  Let $\nu$ be a design with $A_\nu<\infty$. Then $\E\widehat\TOEPLITZ_\mu=\TOEPLITZ_\mu$, and for every $\varepsilon>0$,
  \[
  \mathbb P\big(\|\widehat\TOEPLITZ_\mu-\TOEPLITZ_\mu\|_{\mathrm{HS}}\ge\varepsilon\big)\le2e^{-n\varepsilon^2/(8A_\nu)} .
  \]
  For the Gaussian design, $A_\nu=(1-4\sigma^2)^{-d/2}$ if $\sigma<\frac12$, and $A_\nu=\infty$ otherwise.
\end{proposition}


From now on the design is $\nu=N(0,\frac18I_d)$, that is $\sigma^2=\frac18$, for which $A_\nu=2^{d/2}$. For a threshold $\tau>0$, let
\[
\hat k_\tau=\bigl|\{l:\lambda_l(\widehat\TOEPLITZ_\mu)>\tau\}\bigr|.
\]
Computing the spectrum of $\widehat\TOEPLITZ_\mu$ is not trivial, but it can be done to any precision; see Section~\ref{sec:computation}. The estimator can err in two ways, and the threshold balances them. Since $\|\cdot\|_{\mathrm{op}}\le\|\cdot\|_{\mathrm{HS}}$, Proposition~\ref{prop:empirical-toeplitz} bounds the probability that each of the two conditions above fails.


\begin{proposition}[Order selection]\label{prop:order}
Let $\mu$ be a mixing measure of order $k=K(\mu)$. For every $\tau>0$,
\[
\mathbb P_\mu(\hat k_\tau>k)\le2e^{-n\tau^2/2^{d/2+3}},\qquad%
\mathbb P_\mu(\hat k_\tau<k)\le2e^{-n(\lambda_k(\TOEPLITZ_\mu)-\tau)_+^2/2^{d/2+3}} .
\]
If $\mu\in\mathcal M (K,\pmin,\Delta)$, then $\lambda_k(\TOEPLITZ_\mu)\ge\lambda_*:=\frac{\pmin}{K^2}e^{-26K}\big(\sqrt{K/8}\,\Delta\big)^{2(K-1)}$, and for $\hat k=\hat k_{\lambda_*/2}$ both probabilities are at most $2e^{-n\lambda_*^2/2^{d/2+5}}$.
\end{proposition}

Both errors decay exponentially. A larger threshold makes the overestimation less likely and the underestimation more likely, and $\tau=\lambda_*/2$ gives them the same rate. At this threshold, the underestimation error decays faster at the mixtures for which $\lambda_k(\TOEPLITZ_\mu)$ is larger than its uniform bound $\lambda_*$. The threshold depends on $K$, $\pmin$ and $\Delta$, which define the class $\mathcal M(K,\pmin,\Delta)$. This dependence cannot be avoided if the overestimation error is to be exponentially small in $n$~\cite[Theorem~6]{Chambaz06}. Since the two inequalities of Proposition~\ref{prop:order} hold at every mixing measure, a threshold $\tau_n\to0$ with $n\tau_n^2\to\infty$ gives an estimator that is consistent at every mixture. Its underestimation error decays exponentially, with an exponent that tends to $\lambda_k(\TOEPLITZ_\mu)^2/2^{d/2+3}$. Its overestimation error is $e^{-o(n)}$, which cannot be improved to exponential for such an estimator, by the same theorem of~\cite{Chambaz06}.

\subsection{Projection on an estimated subspace}
\label{sec:high-dimension-dk}

The constant $A_\nu=2^{d/2}$ of Proposition~\ref{prop:order} grows exponentially with $d$. But the atoms span an affine subspace of dimension at most $K-1$. We estimate, from half of the sample, a $(K-1)$-dimensional subspace that keeps them separated, and run the estimator of Section~\ref{sec:empirical} on the other half, projected on it. This two-step scheme is classical, see for instance~\cite{DWY+23}; our bounds do not depend on the location or on the radius of the atoms (Appendix~\ref{sec:proof-subspace}). We use a sample of size $n=2m$, split into two halves of size $m$, with $m$ even so that the first half can be grouped into pairs. This is no loss of generality: otherwise we drop at most three observations, and the bounds below hold with $4\lfloor n/4\rfloor\ge n-3$ in place of $n$.

From the first half put $U_s=(Y_{2s-1}-Y_{2s})/\sqrt2$, $s\le m/2$, and
\[
\hat C=\frac2m\sum_{s\le m/2}U_sU_s^\top-I_d .
\]
Then $\E_\mu(\hat C)=C_\mu$, the covariance matrix of $\vartheta\sim\mu$, and $\hat C$ is invariant under translations of $\mu$. Let $W$ be spanned by $K-1$ leading orthonormal eigenvectors of $\hat C$. If $d\le K-1$, the first half is not used (and may be dropped) and $W=\R^d$. Let $D=\min(d,K-1)$ be the dimension of $W$.

Let $B$ be a $d\times D$ matrix whose columns are an orthonormal basis of $W$, and put $V_s=B^\top Y_{m+s}\in\R^D$, $s\le m$. The $V_s$ follow the model of Section~\ref{sec:empirical} in dimension $D\le K-1$. For $\tau>0$, let $\hat k_\tau$ be the estimator of Section~\ref{sec:empirical} computed from $V_1,\dots,V_m$, with the design $N(0,\frac18I_D)$. Its constant is $A_\nu=2^{D/2}\le2^{(K-1)/2}$: it is exponential in $K$, the dimension of the projected problem, and not in $d$.

The projection may bring the atoms closer to each other. But when $n$ is of order $d/(\pmin^2\Delta^4)$, with high probability it multiplies their distances by at least $\sqrt{7/8}$ (Lemmas~\ref{lem:projsep} and~\ref{lem:subspace}). Accordingly, let $\lambda_*'$ be the value of $\lambda_*$ with $\sqrt{7/8}\,\Delta$ in place of $\Delta$.

\begin{theorem}[Optimal rates]\label{thm:rates}
Let $K\ge2$ and $\sqrt K\Delta\le1$, and let $\hat k=\hat k_{\lambda_*'/2}$, computed from $n$ observations, with $n$ divisible by $4$. Then, for every $n$,
\[
o_n(\hat k)\le2\exp\Big(-n\,\pmin^2\big(c\sqrt K\Delta\big)^{4K-4}\Big).
\]
Furthermore, for every $n\ge C_0\,d/(\pmin^2\Delta^4)$,
\[
u_n(\hat k)\le14\exp\Big(-n\,\pmin^2\big(c\sqrt K\Delta\big)^{4K-4}\Big).
\]
Here $c,C_0>0$ are absolute constants; one can take $c=e^{-31}$ and $C_0=16\cdot1792^2$. If $d\le K-1$, the second bound holds for every $n$, with $2$ in place of $14$.
\end{theorem}

The proof is in Appendix~\ref{sec:proof-highdim}, where bounds for every threshold are also given. The projected mixture is not $\mu$, but when the subspace keeps the atoms separated its operator satisfies the lower bound $\lambda_k\ge\lambda_*$ of Proposition~\ref{prop:order} with $\sqrt{7/8}\,\Delta$ in place of $\Delta$, hence a factor $\frac78$ in $c$. The subspace fails to keep them separated with probability at most $12e^{-n\pmin^2\Delta^4/(2C_0)}$, which is the origin of the condition on $n$ and of the factor $14$ (Lemmas~\ref{lem:projsep} and~\ref{lem:subspace}). The rate depends neither on the dimension nor on the diameter of the configuration.

The dimension does not affect the overestimation error: whatever the subspace, the projected mixture has at most $k$ atoms. It affects the underestimation error only through the sample size from which the bound holds; for $d\le K-1$ there is no projection and this condition is not needed. Otherwise it cannot be removed: by Theorem~\ref{thm:lb}-\eqref{item:lb:dim}, when $n\le c_0\,d/(\pmin^2\Delta^4)$ no estimator has both errors smaller than $\frac13$ over $\mathcal M(K,\pmin,\Delta)$.

\subsection{Sample complexity}
\label{sec:sample}

The sample complexity of order estimation at a mixing measure $\mu$ is the number of observations needed to recover its order with probability at least $1-\alpha$. Unlike the rates of Sections~\ref{sec:empirical} and~\ref{sec:high-dimension-dk}, which are uniform over a class, it only involves the order, the weights and the separation of $\mu$, and it is the form in which the results of~\cite{LZ24,LZ26} are stated. The estimator may then depend on $\alpha$. Its two tuning parameters can be set at the level of the noise, so that it uses neither the class $\mathcal M(K,\pmin,\Delta)$ nor a bound on the order.

We split the sample into two halves of size $m=n/2$ as in Section~\ref{sec:high-dimension-dk}, in every dimension. Let
\[
\rho_\alpha=\frac{\sqrt d+\sqrt{2\log(12/\alpha)}}{\sqrt{m/2}}
\]
be the noise level of $\hat C$. Let $W$ be spanned by the eigenvectors of $\hat C$ whose eigenvalue is larger than $3\rho_\alpha$, or by a leading eigenvector if there is none, and let $D$ be its dimension. The second half of the sample is projected on $W$, and $\hat k$ is the number of eigenvalues of the empirical operator of the projected observations, with the design $N(0,\frac18I_D)$, that are larger than
\[
\varepsilon_m(\alpha)=\sqrt{\frac{2^{D/2+3}\log(2/\alpha)}m} .
\]
So $\hat k$ only depends on the observations, on $\alpha$ and on $d$.

\begin{theorem}[Sample complexity]\label{thm:level}
Let $\alpha\in(0,1)$, and let $\mu$ be a mixing measure with $k$ atoms, weights at least $\pmin$ and separation at least $\Delta$, where $\Delta\sqrt k\le1$. Then:
\begin{enumerate}
\item\label{item:level:over} $\mathbb P_\mu(\hat k>k)\le\alpha$ for every $n$;
\item\label{item:level:under} $\mathbb P_\mu(\hat k<k)\le2\alpha$ as soon as
$n\ge \frac{2^{k/2+6}\,k^4e^{52k}\log(2/\alpha)}{\pmin^2}\Big(\frac{8}{\sqrt{7k}\Delta}\Big)^{4k-4}+\frac{C_0\,d}{2\pmin^2\Delta^4}$.
\end{enumerate}
\end{theorem}

The proof is in Appendix~\ref{sec:proof-highdim}. No class is involved: $\pmin$ and $\Delta$ are any lower bounds on the weights and on the separation of $\mu$, and no bound on its order is needed. The sample size only involves the order, the weights and the separation of $\mu$, and, through its second term, the dimension. The first term does not depend on the dimension, and its exponent $4k-4$ is that of the order of $\mu$. The second term is the cost of the subspace. Here the dimension of the subspace is chosen from the data: only the directions in which $\hat C$ is above its noise level are kept, and there are at most $k-1$ of them. This is why the constant of the design is $2^{k/2}$, and not $2^{(K-1)/2}$ as for the estimator of Section~\ref{sec:high-dimension-dk}.

The condition of Theorem~\ref{thm:level}-\eqref{item:level:under} uses a lower bound on the eigenvalue of the projected mixture, not the eigenvalue itself, but it cannot be improved in general. Let $k\ge2$ and $\pmin\le1/k$. By Theorem~\ref{thm:lb} applied to the class $\mathcal M(k,\pmin,\Delta)$, no estimator has a probability of error at most $\alpha<\frac13$ at every mixing measure with at most $k$ atoms, weights at least $\pmin$ and separation at least $\Delta$, unless
\[
n\ \ge\ \frac{\log(1/(4\alpha))}{\pmin^2}\big(C\sqrt k\,\Delta\big)^{-(4k-4)}\qquad\text{and}\qquad n\ >\ \frac{c_0\,d}{\pmin^2\Delta^4} .
\]
So both terms of Theorem~\ref{thm:level}-\eqref{item:level:under} are necessary, the first one up to a factor $e^{O(k)}$ and the second one up to an absolute constant.

In~\cite{LZ24} ($d=1$), the singular values of a Hankel matrix of values of the deconvolved empirical characteristic function on a regular grid are thresholded at a level that depends on $k$, $\pmin$ and $\Delta$. The order is then recovered with probability $1-\alpha$ when $n\gtrsim\pmin^{-2}\Delta^{-(4k-4)}\log(1/\alpha)$, with a constant that depends on $k$ and on the length of the interval containing the means. The matching lower bound holds for $\Delta$ small enough, with a constant that depends on $k$ and on the weights. In~\cite{LZ26} ($d>1$), random Fourier measurements require $n\gtrsim\pmin^{-4}\Delta^{-(8k-8)}\log(1/\alpha)$ with the same kind of threshold; a rule based on ratios of singular values avoids the threshold at the price of the exponent $16k-16$. Theorem~\ref{thm:level} gives the exponent $4k-4$ in every dimension, without knowledge of the weights and of the separation, with no bound on the means and none on the order. By Theorems~\ref{thm:spectrum-toeplitz} and~\ref{thm:lb}, the order enters through $\sqrt k\Delta$ up to $e^{O(k)}$, and the factor $\pmin^{-2}$ is necessary. On the other hand, the exponent improves to $4$ when only two atoms are close to each other~\cite{LZ24}, and the same argument gives $4(m-1)$ for $m$ close atoms; we do not study such configurations.

\subsection{Computing the estimator}
\label{sec:computation}

The estimator $\hat k_\tau$ is defined from the spectrum of $\widehat\TOEPLITZ_\mu$, and the bounds above are for this estimator. With the Gaussian design, $\widehat\TOEPLITZ_\mu$ acts on an infinite-dimensional space and almost surely has infinite rank: unlike $\TOEPLITZ_\mu$ (Proposition~\ref{prop:structure}), it does not reduce to a finite matrix. Its spectrum can nevertheless be computed to any precision, from its compressions on the polynomials of degree at most $m$, as we now show.

For a multi-index $a\in\mathbb N^d$, let $|a|=\sum_ia_i$, $a!=\prod_ia_i!$, $\mathrm{He}_a(x)=\prod_i\mathrm{He}_{a_i}(x_i)$, where $\mathrm{He}_r(x)=(-1)^re^{x^2/2}\frac{\mathrm d^r}{\mathrm dx^r}e^{-x^2/2}$ is the $r$-th Hermite polynomial in the probabilists' normalisation~\cite[Table~18.5.1]{DLMF}, and $h_a(x)=\mathrm{He}_a(x/\sigma)/\sqrt{a!}$. The $h_a$ form an orthonormal basis of $\LP(\nu)$. Let $P_m$ be the orthogonal projection on $\operatorname{span}\{h_a:|a|\le m\}$, which has dimension $\binom{m+d}d$. The positive eigenvalues of $P_m\widehat\TOEPLITZ_\mu P_m$ are those of the matrix $A_m=[\innerL{\widehat\TOEPLITZ_\mu h_b}{h_a}]_{|a|,|b|\le m}$, whose entries are explicit.

\begin{proposition}[Computing the spectrum]\label{prop:computation}
Let $\sigma<\frac12$, $\gamma=(1-2\sigma^2)^{-1/2}$ and $\rho=\sigma\gamma$. For all multi-indices $a,b$,
\[
\innerL{\widehat\TOEPLITZ_\mu h_b}{h_a}=\gamma^d\,i^{|a|-|b|}\rho^{|a|+|b|}\sqrt{\frac{(a+b)!}{a!\,b!}}\;\frac1n\sum_{s=1}^nh_{a+b}(\rho Y_s)\,e^{-\rho^2\|Y_s\|^2},
\]
and for every $m$,
\[
\sup_l\big|\lambda_l(P_m\widehat\TOEPLITZ_\mu P_m)-\lambda_l(\widehat\TOEPLITZ_\mu)\big|\ \le\ \eta_m:=\Big(\frac{\gamma}{\sqrt{1-\sqrt2\rho}}\Big)^dS_n\,(2\rho^2)^{(m+1)/4},
\]
where $S_n=\frac1n\sum_{s=1}^ne^{c_\sigma\|Y_s\|^2}$, $2\rho^2<1$, and $c_\sigma=\gamma^2(\frac14-\sigma^2)$.
\end{proposition}

The proposition is proved in Appendix~\ref{sec:proof-computation}. Since $2\rho^2<1$, $\eta_m$ tends to zero geometrically as $m\to\infty$, and it is computed from the data. Since the spectrum of the empirical operator is invariant under translation of the sample, the data can be centred first, which reduces $S_n$ and hence $\eta_m$. So the spectrum of $\widehat\TOEPLITZ_\mu$, hence $\hat k_\tau$, can be computed to any prescribed precision from the explicit matrices $A_m$, of size $\binom{m+d}d$, just as the eigenvalues of a matrix are computed by an iterative method to a prescribed precision: the truncation is a numerical device, not a different estimator. It is worth mentioning, though, that a coarse precision suffices to preserve optimal statistical guarantees: if $\eta_m\le\tau/2$, the number of eigenvalues of $A_m$ larger than $\tau$ has the guarantees of $\hat k_\tau$ up to the constants. At the threshold $\lambda_*/2$, the exponents of Proposition~\ref{prop:order} are divided by $4$, so Theorem~\ref{thm:rates} holds with $c/\sqrt2$ in place of $c$; and Theorem~\ref{thm:level} holds with the threshold $2\varepsilon_m(\alpha)$, at the price of a factor $4$ in the first term of the sample size.

\section{Lower bounds}
\label{sec:minimax-lower-bound}

\subsection{The trade-off between the two errors}
\label{sec:lb-statements}

An estimator of the order takes its values in $\{1,2,\dots\}$. We recall the largest probabilities $o_n(\hat k)$ and $u_n(\hat k)$ of overestimation and of underestimation over the class $\mathcal M(K,\pmin,\Delta)$, defined in Section~\ref{sec:introduction}.

\begin{theorem}
  \label{thm:lb}
  There are absolute constants $C,c_0>0$ such that the following holds. Suppose $K\geq2$, $\pmin \leq 1/K$ and $\sqrt{K}\Delta \leq 1$. For every estimator $\hat k$ and every $n$:
  \begin{enumerate}
  \item\label{item:lb:over} $o_n(\hat k)\geq\big(1-u_n(\hat k)\big)^2\exp\big(-n\,\pmin^2(C\sqrt K\Delta)^{4K-4}\big)$;
  \item\label{item:lb:under} $u_n(\hat k)\geq\big(1-o_n(\hat k)\big)^2\exp\big(-n\,\pmin^2(C\sqrt K\Delta)^{4K-4}\big)$;
  \item\label{item:lb:dim} if $n\leq c_0\,d/(\pmin^2\Delta^4)$, then $o_n(\hat k)+u_n(\hat k)\geq\frac23$.
  \end{enumerate}
  In particular, if one of the two errors is at most $\frac12$, the other is at least $\frac14\exp\big(-n\,\pmin^2(C\sqrt K\Delta)^{4K-4}\big)$. One can take $C=e^{33/32}\le2.81$ (Proposition~\ref{prop:lb:pair-chisq}) and $c_0=1/(2e)$ (Proposition~\ref{prop:lb:dim}).
\end{theorem}

The proof is in Appendix~\ref{sec:proof-lower-bound}, and it is sketched in Section~\ref{sec:lb-sketch}.

By Theorem~\ref{thm:rates}, the estimator of Section~\ref{sec:high-dimension-dk} achieves the rate $\pmin^2(C\sqrt K\Delta)^{4K-4}$ for both errors, up to the constant in the power, so it is optimal up to a factor $e^{O(K)}$. Since the probability of error $\sup_{\mu\in\mathcal M(K,\pmin,\Delta)}\mathbb P_\mu\big(\hat k\ne K(\mu)\big)$ is at least $\max\big(o_n(\hat k),u_n(\hat k)\big)$, for every estimator it is at least $\frac14\exp\big(-n\,\pmin^2(C\sqrt K\Delta)^{4K-4}\big)$, and at least $\frac13$ when $n\leq c_0\,d/(\pmin^2\Delta^4)$.

\begin{remark}[A quantitative version of~{\cite[Theorem~6]{Chambaz06}}]\label{rem:lb:chambaz}
Theorem~\ref{thm:lb}-\eqref{item:lb:over} is a non-asymptotic version of the second statement of~\cite[Theorem~6]{Chambaz06} recalled in Section~\ref{sec:relat-works-comp}: if the probability of underestimating is only required to stay bounded away from one over $\mathcal M(K,\pmin,\Delta)$, the overestimation exponent is at most $\pmin^2(C\sqrt K\Delta)^{4K-4}$, which tends to zero with $\pmin$ and $\Delta$. Theorem~\ref{thm:lb}-\eqref{item:lb:under} is the counterpart of the first statement: it bounds the relative-entropy exponent at the worst mixture of $\mathcal M(K,\pmin,\Delta)$ by the same quantity.
\end{remark}

\begin{remark}\label{rem:lb:condition}
The condition $\pmin\le1/K$ in Theorem~\ref{thm:lb} is not a restriction. If $\pmin>1/K$, the class $\mathcal M(K,\pmin,\Delta)$ contains no measure with $K$ atoms, which are the hardest ones: it coincides with $\mathcal M(K',\pmin,\Delta)$ for $K'=\lfloor1/\pmin\rfloor<K$, and the rate improves accordingly (Theorem~\ref{thm:rates} with $K'$ in place of $K$).
\end{remark}

\subsection{Sketch of the proof}
\label{sec:lb-sketch}

Theorem~\ref{thm:lb}-\eqref{item:lb:dim} is proved by testing one atom against two atoms in an unknown direction, in the spirit of~\cite[Theorem~10]{WZ22}. Theorem~\ref{thm:lb}-\eqref{item:lb:over} and~\eqref{item:lb:under} follow from Le Cam's two-point method. If $P$ and $Q$ belong to $\mathcal M(K,\pmin,\Delta)$ and have $K$ and $K-1$ atoms, a change of measure bounds each of the two errors from below in terms of the other one and of the $\chi^2$-divergence between the two mixtures (Appendix~\ref{sec:lb-two-errors}). So we need a pair in $\mathcal M(K,\pmin,\Delta)$ whose $\chi^2$-divergence is small.

As in~\cite{WY20}, the $\chi^2$-divergence between two Gaussian mixtures is controlled by the differences between the moments of their mixing measures. On a line, a measure with $K$ atoms and a measure with $K-1$ atoms can share their moments up to order $2K-3$, and no further. Such a pair is determined by its atoms, which alternate; we call it an \emph{interlacing pair} (Appendix~\ref{sec:lb-pmin:pairs}). If its atoms lie in an interval of length $(K-1)\Delta$ and its smallest weight is $\omega_{\min}$, then, writing $P*\mathcal N_1$ for the mixture with mixing measure $P$ and $\mathcal N_1=N(0,1)$,
\begin{equation*}
  \chi^2(Q*\mathcal N_1,P*\mathcal N_1)\ \le\ \omega_{\min}^2\big(C\sqrt K\Delta\big)^{4K-4}
\end{equation*}
(Proposition~\ref{prop:lb:pair-chisq}). Unlike in~\cite{WY20}, the pair must belong to $\mathcal M(K,\pmin,\Delta)$: the atoms of each measure must be $\Delta$-separated, and the smallest weight must equal $\pmin$, for an arbitrary $\pmin\le1/K$. Simple choices fail. For equally spaced atoms, the weights of the interlacing pair are proportional to binomial coefficients, hence exponentially small in $K$.

Our pair is the following. In the rest of this section, let $k=K-1$, let $\zeta=\sum_{j=0}^{k}\delta_j$, and let $\zeta'=\sum_{j=0}^{k-1}\eta_j\delta_{x_j}$ be the measure with $k$ atoms that has the same moments as $\zeta$ up to order $2k-1$. Its atoms $x_0<\dots<x_{k-1}$ are the zeros of the discrete Chebyshev polynomial of degree $k$ on the points $0,\dots,k$, and $j<x_j<j+1$ (Lemma~\ref{lem:lb:interlacing}). We take $P=\frac1K\sum_{j=0}^{k}\delta_{\Delta(j-k/2)}$ and $Q=\frac1K\sum_{j=0}^{k-1}\eta_j\,\delta_{\Delta(x_j-k/2)}$. Two properties make this pair suitable; they are proved in Appendix~\ref{sec:lb-nodes}.

\begin{proposition}[Separation of the nodes~\cite{Levit67}]
  \label{prop:lb:separation}
  Any two consecutive atoms of $\zeta'$ are more than one unit apart: $x_{j+1}-x_j>1$ for $0\leq j\leq k-2$.
\end{proposition}

\begin{proposition}[Weights]
  \label{prop:lb:weights}
  Let $e_i=(-1)^i\binom{k}{i}$ for $0\leq i\leq k$. For every $0\leq j\leq k-1$,
  \begin{equation*}
    \eta_j=\Big(\sum_{i=0}^{k}\frac{e_i}{x_j-i}\Big)^2\Big/\sum_{i=0}^{k}\frac{e_i^2}{(x_j-i)^2},
    \qquad\text{and}\qquad \eta_j>1.
  \end{equation*}
\end{proposition}

The expression of the weights and the bound $\eta_j>1$ seem to be new. The bound does not follow from the expression by an elementary inequality, since the terms $e_i/(x_j-i)$ do not have a constant sign; it uses the position of the atoms. Hence the atoms of $Q$ are $\Delta$-separated and its weights $\eta_j/K$ exceed $1/K$: the pair belongs to $\mathcal M(K,\pmin,\Delta)$ for every $\pmin\le1/K$. Finally, moving $x_0$ towards $0$ keeps the pair interlacing and separated, and brings its smallest weight continuously down to zero. So for every $\pmin\le1/K$ there is a pair in $\mathcal M(K,\pmin,\Delta)$ with $\omega_{\min}=\pmin$ (Proposition~\ref{prop:lb:pmin-pair}), which gives the factor $\pmin^2$ in the rate.

\section{Discussion}
\label{sec:discussions}

\paragraph{Atoms in general position.}
Over $\mathcal M(K,\pmin,\Delta)$ the dimension does not help: the lower bound of Theorem~\ref{thm:lb} is attained by atoms on a line, which exist in every dimension. Once such degenerate configurations are excluded, a higher dimension makes the problem easier. This blessing of dimensionality is known for learning the components: when the means are linearly independent, or satisfy a generic condition in high dimension, they are learned without separation~\cite{HK13,AGH+14,ABG+14}, with a number of samples that depends on the smallest singular value of a matrix built on the means~\cite{HK13,ABG+14}. The same holds for the order: when the atoms are affinely independent, the covariance of the mixing measure has rank $k-1$, and the order is read from the eigenvalues of the matrix $\hat C$ of Section~\ref{sec:high-dimension-dk}, as in~\cite{Qing26}, provided the smallest nonzero eigenvalue of this covariance is not too small. Between these two extremes, it would be interesting to quantify the difficulty of estimating the order through the geometry of the atoms. In super-resolution the effect of the geometry on the conditioning is quantified in~\cite{Li25,DB24,DB26}; see the next paragraph.

\paragraph{Super-resolution.}
In super-resolution, point sources $\theta_1,\dots,\theta_k\in\R^d$ are recovered from their Fourier transform at the frequencies of a ball or a grid of radius $N$, and the stability of the recovery is governed by the smallest singular value of the Vandermonde matrix $U=\big[e^{i\inner{\theta_j}{t}}\big]$, whose rows are indexed by these frequencies~\cite{BDGY20,LL21}. The matrix $G_\sigma$ is the counterpart of $U^*U$ for the Gaussian design: both are Gram matrices of the exponentials $e^{i\inner{\theta_j}{\cdot}}$, for the Gaussian measure and for the uniform measure on the frequencies. So Theorem~\ref{thm:spectrum-toeplitz} is a super-resolution result, and the closest known results are lower bounds on the smallest singular value of $U$, of order $(N\Delta)^{k-1}$ for sources at mutual distances at least $\Delta$. They are of two kinds. Non-asymptotic bounds are proved in~\cite{KN20,Li25}, through Lagrange interpolation as in Section~\ref{sec:spectral-sketch}; they do not depend on the diameter of the sources, but their constants depend on the dimension, and in dimension at least two they are worse than on a line by a factor of order $k^{ck}$. Asymptotically, as $N\Delta\to0$, the order of every singular value is known~\cite{DB24,DB26}: it depends on the geometry of the sources, and collinear sources are the worst case. Theorem~\ref{thm:spectrum-toeplitz} is non-asymptotic, free of the dimension and of the diameter, and sharp up to a factor $e^{O(k)}$: in every dimension it is as good as on a line. The gain comes from Theorem~\ref{thm:A}. The Lagrange polynomials of~\cite{KN20,Li25} are products of one-dimensional factors, which in higher dimension can lose a factor of order $k!$ (Section~\ref{sec:spectral-sketch}), whereas those of Theorem~\ref{thm:A} are not.

\paragraph{Interpolation with Gaussian kernels.}
The matrix $G_\sigma$ is also the interpolation matrix of the Gaussian radial basis function $e^{-\sigma^2\|\cdot\|^2/2}$ at the atoms, and its smallest eigenvalue governs the stability of the interpolation~\cite[Chapter~12]{Wendland05}. In that literature, lower bounds on $\lmin(G_\sigma)$ depend on the separation and the dimension, not on the number of points: for points at mutual distances at least $\Delta$, $\lmin(G_\sigma)\ge C(\sigma\Delta)^{-d}e^{-c_d/(\sigma\Delta)^2}$ with $c_d$ of order $d^2$~\cite[Theorem~2.3]{NW92}, \cite[Corollary~12.4]{Wendland05}, and one can take $c_d=(\pi d+\epsilon)^2/2$ for every $\epsilon>0$, with $C$ depending on $d$ and $\epsilon$~\cite[Example~2.6]{DI19}. In the regime $\sigma\Delta\sqrt k\le1$, the bound of the introduction gives instead $\lmin(G_\sigma)\ge k^{-2}e^{-27/(\sigma\Delta)^2}$, since $k\le1/(\sigma\Delta)^2$ and $(k-1)\log\frac1{k\sigma^2\Delta^2}\le\frac1{e\sigma^2\Delta^2}$: the dimension leaves the exponent, and when $k$ is small compared with $1/(\sigma\Delta)^2$ the bound is polynomial in $\sigma\Delta$. The limit $\sigma\to0$ for fixed points is the flat limit of radial basis functions. The interpolant converges to a polynomial interpolant~\cite{DF02,Schaback05}, and the eigenvalues of $G_\sigma$ split into groups of order $\sigma^{2j}$, one group for each degree $j$ at which the polynomials restricted to the points gain dimension~\cite[Theorem~6]{Schaback05}, \cite[Theorem~8]{WZ15}, \cite{BU21}. For collinear points the smallest eigenvalue is of order $\sigma^{2(k-1)}$. Theorem~\ref{thm:spectrum-toeplitz} is a non-asymptotic version of this worst case, uniform over separated points.

\paragraph{Polynomial interpolation.}
Our construction also bounds the smallest norm of an interpolating polynomial: for $k$ points of $\R^d$ at mutual distances at least $\Delta$, one of which is the origin, it gives a polynomial of degree less than $k$ that equals one at the origin, vanishes at the others, and has $\|\cdot\|_\sigma$-norm at most $\sqrt k\,e^{13k}(\sigma\Delta\sqrt k)^{-(k-1)}$ when $\sigma\Delta\sqrt k\le1$, whatever the dimension and the diameter of the points (Proposition~\ref{prop:lagrange-origin}). For $\sigma=1$, $\|\cdot\|_\sigma$ is the norm with which de Boor and Ron define the least interpolant~\cite{dBR92}, the interpolant of minimal degree, which is also the flat limit of Gaussian interpolants~\cite[Theorem~2]{Schaback05}. The least interpolant was a dead end for us, because minimal degree and small norm are incompatible when the points are nearly degenerate. For instance, the points $0$, $(\Delta,\varepsilon)$ and $(2\Delta,0)$ of $\R^2$ are interpolated by affine functions, whose coefficients are of order $1/\varepsilon$, whereas quadratic polynomials interpolate them with coefficients of order $1/\Delta^2$, whatever $\varepsilon$; relatedly, as the points become aligned, the space of the least interpolant cannot change continuously~\cite{dBR92b}.

\paragraph{Other regimes.}
The paper studies the super-resolution regime $\sqrt K\Delta\le1$, where the factor $(\sqrt K\Delta)^{4K-4}$ of the rate is at most one and drives its decay. At the other end, when $\Delta\gg\sqrt{\log(1/\pmin)}$, every component is visible on its own: at an atom $\theta$ of weight $\pmin$, the density of its component, $\pmin(2\pi)^{-d/2}$, is much larger than the contribution $(2\pi)^{-d/2}\sum_ip_ie^{-\|\theta-\theta_i\|^2/2}\le(2\pi)^{-d/2}e^{-\Delta^2/2}$ of the other components, so an observation close to $\theta$ most likely comes from this component. This is also, when the weights are known and the means are bounded, the separation from which the means can be learned from polynomially many samples~\cite[Theorem~5.1]{RV17}. This leaves open the optimality in two regimes: the intermediate regime $1/\sqrt K<\Delta\lesssim\sqrt{\log(1/\pmin)}$, and the separated regime $\Delta\gg\sqrt{\log(1/\pmin)}$. In both, our upper bound still applies, since $\mathcal M(K,\pmin,\Delta)\subset\mathcal M(K,\pmin,1/\sqrt K)$, but our results do not determine how the optimal rates depend on $K$ there.

\paragraph{Estimating the mixing measure.}
Once $n$ is of order $\pmin^{-2}(c\sqrt K\Delta)^{-(4K-4)}$, our estimator recovers the order with high probability, so the mixing measure can then be estimated as if its number of atoms were known. Each atom is then its own cluster, at distance at least $\Delta$ from the others, and on the line the denoised method of moments estimates the mixing measure at the parametric rate $n^{-1/2}$ in Wasserstein distance~\cite[Theorem~2]{WY20}. How the constant of this rate, and the sample size from which it holds, depend on $\Delta$, $\pmin$ and $K$ is however unclear, and so is the optimal rate of estimation of the mixing measure over $\mathcal M(K,\pmin,\Delta)$. Our analysis of the spectrum of $\TOEPLITZ_\mu$ could help to understand this dependence.

\paragraph{Optimal design.}
The estimator depends on the design $\nu$, which enters the analysis through two quantities that pull in opposite directions: the smallest nonzero eigenvalue of $\TOEPLITZ_\mu$, which measures the signal, and the constant $A_\nu$ of Proposition~\ref{prop:empirical-toeplitz}, which measures the noise. In the super-resolution regime, the choice of the design matters little: since the lower bound of Theorem~\ref{thm:lb} holds for every estimator, no design can improve the exponent $4K-4$ of the rate, only the constant of the upper bound. We chose a Gaussian design because the spectrum of $\TOEPLITZ_\mu$ then reduces to that of the Gaussian kernel matrix, which we could analyse, and we did not optimise its variance; uniform measures on a ball or a grid of frequencies, which lead to the Vandermonde matrices of super-resolution, are other candidates. In the intermediate and separated regimes, the design may matter more, and whether a Gaussian design attains the optimal rates there is open.

\section*{Use of AI tools}
This work started during a visit of Bryon Aragam to the Laboratoire de Mathématiques d'Orsay in 2024, and was mostly developed during the rest of that year. At that time we had treated the case $d=1$: the upper bound used Hankel matrices of moments estimated by trimmed means, and the lower bound used the zeros of discrete Chebyshev polynomials, but only for atoms in a bounded interval and a smallest weight at most $c/K$, with $c\approx0.4$. We had also seen that estimators based on one-dimensional projections could not give the optimal statement, and that Toeplitz matrices of the characteristic function were more convenient than Hankel matrices, although we were then trying to optimise the design rather than to use a Gaussian one. After Zacharie Naulet changed position and Élisabeth Gassiat retired, the project became a side project. We made progress on the Toeplitz approach, but were always stopped at the same point: although we were convinced that aligned atoms are the worst configuration, we were not able to construct interpolating polynomials good enough to prove it.

In 2026, Claude Opus (Anthropic) constructed such polynomials, though with our guidance, but the depressing and honest truth is that most of the ideas behind Theorem~\ref{thm:spectrum-toeplitz} and its proof are due to it, including the observation that Gaussian designs are enough to achieve the optimal rates. Its proof was long, hard to follow, and used many tools well beyond our expertise; we spent a substantial amount of time understanding it and rewriting it with tools we master. The case $d>K-1$, and the corresponding lower bound, which adapts~\cite[Theorem~10]{WZ22}, rely on classical arguments; there AI was used mainly to speed up the writing of the proofs, and we took the opportunity to remove the dependence on the diameter of the set of atoms. Finally, we reviewed all the proofs with Claude Opus and Claude Fable, which found several improvements, for instance the extension of the lower bound to every $\pmin\le1/K$. AI was also used to search the literature, to check that the claims we attribute to cited works appear in them, and to draft and revise parts of the text. We checked every statement, proof and sentence of the paper.

\section*{Acknowledgements}
We warmly thank Bryon Aragam for the many discussions we had on this project, and for leading us down the rabbit hole of order estimation. Our starting point was to quantify the risk of the procedure of~\cite{KRR+21}, which learns latent causal graphs from the numbers of components of mixtures, once these numbers are estimated from data. We are sorry that the project drifted so far from this question, and that it took us so long to bring this digression to an end. Now that this part is done, we hope that we will finally be able to come back to the initial problem.

\appendix

\input{appendix-tensors}

\input{appendix-spectral}

\input{appendix-lagrange}

\input{appendix-subspace}

\input{appendix-estimator}

\input{appendix-lb}

\printbibliography

\end{document}

%% file: macros.tex
\global\long\def\Reals{\mathbb{R}}

\global\long\def\intd{\mathrm{d}} 

\newcommand{\EE}{\mathbb{E}}

\usepackage{mathtools}

\providecommand\given{} 
\newcommand\SetSymbol[1][]{
  \nonscript\,#1:\nonscript\,\mathopen{}\allowbreak}
\DeclarePairedDelimiterX\Set[1]{\lbrace}{\rbrace}%
{ \renewcommand\given{\SetSymbol[]} #1 }



%% file: appendix-tensors.tex

\section{Tensors and polynomials}
\label{app:tensors}

This appendix collects the facts on tensors used in Appendices~\ref{sec:proof-thm:sp-toepl} and~\ref{app:lagrange}.

\subsection{Symmetric tensors}\label{app:tensors:sym}

Recall from Section~\ref{sec:spectral-sketch} the inner product on $(\C^d)^{\otimes r}$, defined on products of vectors by $\innerF{v_1\otimes\dots\otimes v_r}{w_1\otimes\dots\otimes w_r}=\prod_i\inner{v_i}{w_i}$ and extended by sesquilinearity, and the Frobenius norm $\|\cdot\|_{\mathrm F}$. By sesquilinearity, $\innerF{A\otimes B}{C\otimes D}=\innerF{A}{C}\innerF{B}{D}$ for tensors $A,C$ of order $a$ and $B,D$ of order $b$. If $(e_i)$ is an orthonormal basis of $\C^d$, the products $e_{i_1}\otimes\dots\otimes e_{i_r}$ form an orthonormal basis of $(\C^d)^{\otimes r}$.

For a permutation $\pi$ of $\{1,\dots,r\}$, let $T\mapsto\pi\cdot T$ be the linear map on $(\C^d)^{\otimes r}$ defined on products of vectors by $\pi\cdot(v_1\otimes\dots\otimes v_r)=v_{\pi(1)}\otimes\dots\otimes v_{\pi(r)}$ and extended by linearity; it is well defined because the right-hand side is multilinear in $(v_1,\dots,v_r)$. A tensor $T$ is symmetric if $\pi\cdot T=T$ for every $\pi$. Let
\[
  \sym(T):=\frac1{r!}\sum_\pi\pi\cdot T,
\]
the sum running over the permutations of $\{1,\dots,r\}$~\cite[\S2.6.3]{Landsberg12}.

\begin{lemma}[Symmetrisation]\label{lem:sym}
$\sym$ is the orthogonal projection onto the symmetric tensors.
\end{lemma}

\begin{proof}
Each map $T\mapsto\pi\cdot T$ sends the orthonormal basis $(e_{i_1}\otimes\dots\otimes e_{i_r})$ onto itself, so it is unitary, and its adjoint is its inverse $T\mapsto\pi^{-1}\cdot T$. As $\pi\mapsto\pi^{-1}$ is a bijection, $\sym$ is self-adjoint. Moreover $\tau\cdot(\pi\cdot T)=(\pi\tau)\cdot T$, so $\tau\cdot\sym(T)=\sym(T)$ for every $\tau$: $\sym(T)$ is symmetric, $\sym(T)=T$ if $T$ is symmetric, and $\sym\circ\sym=\sym$. A self-adjoint idempotent is the orthogonal projection onto its range.
\end{proof}

\subsection{Homogeneous polynomials and their tensors}\label{app:tensors:hom}

A homogeneous polynomial $P$ of degree $r$ on $\R^d$ is written $P(y)=\innerF{A}{y^{\otimes r}}$ for a unique symmetric tensor $A$~\cite[\S2.6.4]{Landsberg12}, the \emph{tensor} of $P$, and we put $\|P\|_{\mathrm F}:=\|A\|_{\mathrm F}$. For $r=0$, a homogeneous polynomial is a constant $c$, its tensor is $c$, and $\|c\|_{\mathrm F}=|c|$.

\begin{lemma}[Tensor of a polynomial]\label{lem:poly-tensor}
If $P(y)=\innerF{T}{y^{\otimes r}}$ for a tensor $T$ of order $r$, the tensor of $P$ is $\sym(T)$, and $\|P\|_{\mathrm F}\le\|T\|_{\mathrm F}$. In particular, for $a_1,\dots,a_r\in\R^d$, the tensor of $\inner{a_1}y\cdots\inner{a_r}y$ is $\sym(a_1\otimes\dots\otimes a_r)$.
\end{lemma}

\begin{proof}
As $y^{\otimes r}$ is symmetric, Lemma~\ref{lem:sym} gives $\innerF{T}{y^{\otimes r}}=\innerF{T}{\sym(y^{\otimes r})}=\innerF{\sym(T)}{y^{\otimes r}}$. Since $\sym(T)$ is symmetric, it is the tensor of $P$ by uniqueness, and $\|\sym(T)\|_{\mathrm F}\le\|T\|_{\mathrm F}$ by Lemma~\ref{lem:sym}. The example follows from $\innerF{a_1\otimes\dots\otimes a_r}{y^{\otimes r}}=\prod_i\inner{a_i}y$.
\end{proof}

\begin{lemma}[Products of homogeneous polynomials]\label{lem:poly-prod}
If $P_a$ and $Q_b$ are homogeneous polynomials of degrees $a$ and $b$, with tensors $A$ and $B$, the tensor of $P_aQ_b$ is $\sym(A\otimes B)$, and $\|P_aQ_b\|_{\mathrm F}\le\|P_a\|_{\mathrm F}\|Q_b\|_{\mathrm F}$.
\end{lemma}

\begin{proof}
$P_a(x)Q_b(x)=\innerF{A}{x^{\otimes a}}\innerF{B}{x^{\otimes b}}=\innerF{A\otimes B}{x^{\otimes(a+b)}}$. Note however that $A\otimes B$ might not be the tensor of $P_aQ_b$, since $A\otimes B$ is not necessarily symmetric. By Lemma~\ref{lem:poly-tensor}, the tensor of $P_aQ_b$ is $\sym(A\otimes B)$, and $\|P_aQ_b\|_{\mathrm F}\le\|A\otimes B\|_{\mathrm F}=\|A\|_{\mathrm F}\|B\|_{\mathrm F}=\|P_a\|_{\mathrm F}\|Q_b\|_{\mathrm F}$.
\end{proof}

\subsection{Norms of polynomials}\label{app:tensors:norms}

Every polynomial $P$ on $\R^d$ is written uniquely $P=\sum_rP_r$, where $P_r$ is homogeneous of degree $r$, the homogeneous part of $P$ of degree $r$. Recall from Section~\ref{sec:spectral-sketch} the norms $\|P\|=\big(\sum_r\|P_r\|_{\mathrm F}^2\big)^{1/2}$ and $\|P\|_{\ell_1}=\sum_r\|P_r\|_{\mathrm F}$.

\begin{lemma}[The norm $\|\cdot\|_{\ell_1}$]\label{lem:norms1}
For polynomials $P,Q$, $a\in\R$ and $w\in\R^d$:
\begin{enumerate}
\item\label{item:norms1:l2} $\|P\|\le\|P\|_{\ell_1}$;
\item\label{item:norms1:prod} $\|PQ\|_{\ell_1}\le\|P\|_{\ell_1}\|Q\|_{\ell_1}$;
\item\label{item:norms1:affine} $\|a+\inner\cdot w\|_{\ell_1}=|a|+\|w\|$.
\end{enumerate}
\end{lemma}

\begin{proof}
\eqref{item:norms1:l2} The $\ell^2$ norm of $(\|P_r\|_{\mathrm F})_r$ is at most its $\ell^1$ norm.
\eqref{item:norms1:prod} The degree-$r$ part of $PQ$ is $\sum_{a+b=r}P_aQ_b$, so by
Lemma~\ref{lem:poly-prod},
$\|PQ\|_{\ell_1}\le\sum_r\sum_{a+b=r}\|P_a\|_{\mathrm F}\|Q_b\|_{\mathrm F}=\|P\|_{\ell_1}\|Q\|_{\ell_1}$.
\eqref{item:norms1:affine} The tensors of the parts of degree $0$ and $1$ are $a$ and $w$.
\end{proof}

%% file: appendix-spectral.tex

\section{Proofs of the spectral bounds}
\label{sec:proof-thm:sp-toepl}

Throughout this section, $\mu=\sum_{j=1}^kp_j\delta_{\theta_j}$, $\nu=N(0,\sigma^2I_d)$, $\pmin$ and $\Delta$ are as in Theorem~\ref{thm:spectrum-toeplitz}: $p_j\ge\pmin$ and $\|\theta_i-\theta_j\|\ge\Delta$ for $i\ne j$, and $\TOEPLITZ_\mu$ is the operator of Definition~\ref{def:toeplitz}. We write $D_p=\diag(p_1,\dots,p_k)$ and $G_\sigma=\big[e^{-\sigma^2\|\theta_j-\theta_l\|^2/2}\big]_{j,l}$. Since $G_\sigma$ only involves the vectors $\sigma(\theta_j-\theta_l)$, the bounds below depend on $\sigma$ and $\Delta$ only through the product $\sigma\Delta$.

Both bounds rest on Proposition~\ref{prop:structure} (Section~\ref{sec:step-structure}), which identifies the nonzero eigenvalues of $\TOEPLITZ_\mu$ with those of $D_p^{1/2}G_\sigma D_p^{1/2}$. Theorem~\ref{thm:spectrum-toeplitz} is proved in Section~\ref{sec:proof-thm1}, and Lemma~\ref{lem:sharp} in Section~\ref{sec:proof-sharp}. The construction of the polynomials of Theorem~\ref{thm:A} is in Appendix~\ref{app:lagrange}.

\subsection{Reduction to a Gram matrix}\label{sec:step-structure}

\begin{proposition}[Structure]\label{prop:structure}
Let $F:\LP(\nu)\to\C^k$, $(Ff)_j=\sqrt{p_j}\int e^{-i\inner{\theta_j}y}f(y)\dd\nu(y)$.
\begin{enumerate}
\item\label{item:structure:factor} $\TOEPLITZ_\mu=F^*F$. Hence $\TOEPLITZ_\mu\succeq0$ and $\rank(\TOEPLITZ_\mu)\le k$.
\item\label{item:structure:spec} $FF^*=D_p^{1/2}G_\sigma D_p^{1/2}$. Hence $\TOEPLITZ_\mu$ and $D_p^{1/2}G_\sigma D_p^{1/2}$ have the same nonzero eigenvalues, with multiplicities; in particular $\lambda_{k+1}(\TOEPLITZ_\mu)=0$ and
\[
\lambda_k(\TOEPLITZ_\mu)=\lmin\big(D_p^{1/2}G_\sigma D_p^{1/2}\big)\ \ge\ \pmin\,\lmin(G_\sigma).
\]
\end{enumerate}
\end{proposition}

\begin{proof}
\eqref{item:structure:factor} $(F^*u)(x)=\sum_j\sqrt{p_j}u_je^{i\inner{\theta_j}x}$, so
\[
F^*Ff(x)=\sum_jp_je^{i\inner{\theta_j}x}\int e^{-i\inner{\theta_j}y}f(y)\dd\nu(y)=\TOEPLITZ_\mu f(x).
\]
\eqref{item:structure:spec} $(FF^*)_{jl}=\sqrt{p_jp_l}\int e^{-i\inner{\theta_j-\theta_l}y}\dd\nu(y)=\sqrt{p_jp_l}\,e^{-\sigma^2\|\theta_j-\theta_l\|^2/2}$, so $FF^*=D_p^{1/2}G_\sigma D_p^{1/2}$. The rest holds because $F^*F$ and $FF^*$ have the same nonzero eigenvalues, with multiplicities.
\end{proof}

By Proposition~\ref{prop:structure}-\eqref{item:structure:spec}, every lower bound on $\lmin(G_\sigma)$ gives $\lambda_k(\TOEPLITZ_\mu)\ge\pmin\lmin(G_\sigma)$. From now on we mostly bound $\lmin(G_\sigma)$.

\subsection{Proof of Theorem~\ref{thm:spectrum-toeplitz}}\label{sec:proof-thm1}

We follow the second and third steps of Section~\ref{sec:spectral-sketch}, one per subsection below, and combine them in Section~\ref{sec:step-conclusion}. Lemmas that are only tools are collected in Section~\ref{sec:aux-lemmas}.

\subsubsection{A dual bound through Lagrange polynomials}\label{sec:lagrange}

Recall the norms $\|\cdot\|$ and $\|\cdot\|_\sigma$ on polynomials, defined in Section~\ref{sec:spectral-sketch}, and the tensor of a homogeneous polynomial, of Appendix~\ref{app:tensors}. On vectors of $\R^d$, $\|\cdot\|$ is the Euclidean norm; the argument always tells which norm is meant. Recall also that a polynomial $Q$ \emph{kills} a finite set $G\subset\R^d$ if
\begin{equation}\label{eq:kill}
  Q(0)=1,\qquad Q=0\ \text{on}\ G,\qquad \deg(Q)\le|G| .
\end{equation}

\begin{proof}[Proof of Proposition~\ref{prop:lagrange}]
Let $b\in\C^k$ and $j\le k$. Put $y_l=\theta_l-\theta_j$ and $w_l=e^{-\sigma^2\|y_l\|^2/2}$, so that $y_j=0$ and $w_j=1$. Since $\|\theta_l-\theta_m\|^2=\|y_l-y_m\|^2=\|y_l\|^2+\|y_m\|^2-2\inner{y_l}{y_m}$ and $\inner{y_l}{y_m}^r=\innerF{y_l^{\otimes r}}{y_m^{\otimes r}}$,
\[
(G_\sigma)_{ml}=w_mw_le^{\sigma^2\inner{y_m}{y_l}}=w_mw_l\sum_{r\ge0}\frac{\sigma^{2r}}{r!}\innerF{y_l^{\otimes r}}{y_m^{\otimes r}} .
\]
Hence, with $T_r=\sum_lb_lw_l\,y_l^{\otimes r}$,
\[
b^*G_\sigma b=\sum_{l,m}\bar b_m(G_\sigma)_{ml}b_l=\sum_{r\ge0}\frac{\sigma^{2r}}{r!}\|T_r\|_{\mathrm F}^2 .
\]
On the other hand, if $A_r$ are the tensors of $P^{(j)}$, then $P^{(j)}(y_l)=\mathbf 1[l=j]$ gives
\[
b_j=\sum_lb_lw_lP^{(j)}(y_l)=\sum_{r\ge0}\innerF{T_r}{A_r} ,
\]
a finite sum. By Cauchy--Schwarz with the weights $r!\,\sigma^{-2r}$ and $\sigma^{2r}/r!$,
\[
|b_j|^2\ \le\ \Big(\sum_r\frac{r!}{\sigma^{2r}}\|A_r\|_{\mathrm F}^2\Big)\Big(\sum_r\frac{\sigma^{2r}}{r!}\|T_r\|_{\mathrm F}^2\Big)=\|P^{(j)}\|_\sigma^2\,b^*G_\sigma b\qquad(j\le k).
\]
Summing over $j$ gives the bound on $\lmin(G_\sigma)$. For the first bound, let $v\in\C^k$ and apply the display to $b=D_p^{1/2}v$: $|v_j|^2=|b_j|^2/p_j\le(\|P^{(j)}\|_\sigma^2/p_j)\,v^*D_p^{1/2}G_\sigma D_p^{1/2}v$. Summing over $j$ gives $\lmin(D_p^{1/2}G_\sigma D_p^{1/2})\ge(\sum_j\|P^{(j)}\|_\sigma^2/p_j)^{-1}$; conclude with Proposition~\ref{prop:structure}-\eqref{item:structure:spec}.
\end{proof}

\subsubsection{Killing the differences of the atoms}\label{sec:lagrange-origin}

By Proposition~\ref{prop:lagrange}, it remains to kill the differences $\theta_l-\theta_j$, $l\ne j$, by polynomials of small $\|\cdot\|_\sigma$-norm. This is the content of the following proposition.

\begin{proposition}[Killing in the $\|\cdot\|_\sigma$-norm]\label{prop:lagrange-origin}
Let $k\ge2$ with $\sigma\Delta\sqrt k\le1$, and let $Y\subset\R^d$ with $|Y|\le k-1$ such that $\{0\}\cup Y$ is $\Delta$-separated. There is a polynomial $P$ that kills $Y$ with
\[
\|P\|_\sigma^2\ \le\ k\,e^{26k}\,\big(\sigma\Delta\sqrt k\big)^{-2(k-1)}.
\]
\end{proposition}

\begin{proof}
Let $\rho$, $Y_c$, $m$ and $\delta$ be as in Lemma~\ref{lem:transfer}. If $Y_c=\emptyset$, take $Q=1$. Otherwise, by Lemma~\ref{lem:transfer}-\eqref{item:transfer:ball}, Theorem~\ref{thm:A} applies to $X$ and $\delta$, and gives $Q$ killing $X$ with $\|Q\|^2\le e^{20m}/(m!\,\delta^m)^2$. Lemma~\ref{lem:transfer}-\eqref{item:transfer:kill} gives $P$ killing $Y$ with $\|P\|_\sigma^2\le k\,4^{k-1}\|Q\|^2$. With $\delta=\sigma\Delta/(2\sqrt k)$ and $m!\ge(m/e)^m$,
\begin{align*}
\|P\|_\sigma^2\ &\le\ k\,4^{k-1}\,e^{20m}\Big(\frac{2\sqrt k}{m\,\sigma\Delta/e}\Big)^{2m}
= k\,4^{k-1}\,e^{(22+2\log(2))m}\Big(\frac km\Big)^{2m}\big(\sigma\Delta\sqrt k\big)^{-2m}\\
&\le\ k\,e^{26k}\big(\sigma\Delta\sqrt k\big)^{-2(k-1)} ,
\end{align*}
with $(k/m)^{2m}=1$ if $m=0$. The last step uses $m\le k-1$ and $\sigma\Delta\sqrt k\le1$, $(k/m)^{2m}\le e^{2k/e}$ (the maximum of $x\mapsto x\log(k/x)$ on $(0,k]$ is $k/e$), and $(22+2\log(2))(k-1)+2(k-1)\log(2)+2k/e\le(22+4\log(2)+2/e)k\le26k$.
\end{proof}

\begin{lemma}[From the whole space to a ball]\label{lem:transfer}
Let $k\ge2$ with $\sigma\Delta\sqrt k\le1$, and let $Y\subset\R^d$ with $|Y|\le k-1$ such that $\{0\}\cup Y$ is $\Delta$-separated. Put $\rho=\sqrt k/\sigma$, $Y_c=\{y\in Y:\|y\|<\rho\}$, $X=Y_c/(2\rho)$, $m=|X|$ and $\delta=\sigma\Delta/(2\sqrt k)$.
\begin{enumerate}
\item\label{item:transfer:ball} $X\subset\bar B(0,\frac12)$, the set $\{0\}\cup X$ is $\delta$-separated, $\delta\le1$ and $m\,\delta\le1$.
\item\label{item:transfer:kill} If $Q$ kills $X$, with $Q=1$ if $Y_c=\emptyset$, then some polynomial $P$ kills $Y$ with $\|P\|_\sigma^2\le k\,4^{k-1}\,\|Q\|^2$.
\end{enumerate}
\end{lemma}

\begin{proof}
\eqref{item:transfer:ball} The points of $X$ have norm less than $\frac12$, and dividing by $2\rho$ turns the separation $\Delta$ into $\Delta/(2\rho)=\delta$. Moreover $m\,\delta\le(k-1)\sigma\Delta/(2\sqrt k)\le\sigma\Delta\sqrt k/2\le1$, and $\delta\le1$ in the same way.
\eqref{item:transfer:kill} Let $Y_f=Y\setminus Y_c$. Since $|Y_f|\le k-1\le(\sigma\rho)^2$, Lemma~\ref{lem:far} gives $P_f$ killing $Y_f$ with $\|P_f\|_\sigma^2\le2^{|Y_f|}\le2^{k-1}$. The polynomial $P_c=Q(\cdot/(2\rho))$ kills $Y_c$, and as $\deg(Q)\le m<k\le(2\rho\sigma)^2=4k$, Lemma~\ref{lem:rescale} gives $\|P_c\|_\sigma\le\|Q\|$. The product $P=P_cP_f$ kills $Y$: it is $1$ at the origin, vanishes on $Y_c\cup Y_f=Y$ and has degree at most $m+|Y_f|=|Y|\le k-1$. Lemma~\ref{lem:prodsigma} with $D=k-1$ gives $\|P\|_\sigma^2\le2^{k-1}k\,\|P_c\|_\sigma^2\|P_f\|_\sigma^2\le k\,4^{k-1}\|Q\|^2$.
\end{proof}

\subsubsection{Conclusion of the proof}\label{sec:step-conclusion}

\begin{proof}[Proof of Theorem~\ref{thm:spectrum-toeplitz}]
For $k=1$, $G_\sigma=1$ and $\TOEPLITZ_\mu$ has rank one with $\lambda_1(\TOEPLITZ_\mu)=p_1=1$. Let $k\ge2$. For each $j$, the set $Y_j=\{\theta_l-\theta_j:l\ne j\}$ has $k-1$ points and $\{0\}\cup Y_j$ is $\Delta$-separated, so Proposition~\ref{prop:lagrange-origin} gives a polynomial $P_j$ that kills $Y_j$ with $\|P_j\|_\sigma^2\le k\,e^{26k}(\sigma\Delta\sqrt k)^{-2(k-1)}$. Proposition~\ref{prop:lagrange} with $P^{(j)}=P_j$ gives
\[
\lmin(G_\sigma)\ \ge\ \frac{e^{-26k}}{k^2}\,\big(\sigma\Delta\sqrt k\big)^{2(k-1)}\ >\ 0 .
\]
So $D_p^{1/2}G_\sigma D_p^{1/2}$ is positive definite and has $k$ positive eigenvalues. By Proposition~\ref{prop:structure}-\eqref{item:structure:spec} these are the nonzero eigenvalues of $\TOEPLITZ_\mu$, so $\TOEPLITZ_\mu$ has rank $k$, and $\lambda_k(\TOEPLITZ_\mu)\ge\pmin\lmin(G_\sigma)$, which is the bound of the theorem.
\end{proof}

\subsubsection{Auxiliary lemmas}\label{sec:aux-lemmas}

These lemmas are used in Section~\ref{sec:lagrange-origin}, in the proof of Lemma~\ref{lem:transfer}, and concern the $\|\cdot\|_\sigma$-norm.

\begin{lemma}[Far points]\label{lem:far}
Let $\rho>0$ and let $Y\subset\R^d$ be finite with $\|y\|\ge\rho$ on $Y$ and $|Y|\le(\sigma\rho)^2$. Then $P_f(z)=\prod_{y\in Y}\big(1-\inner zy/\|y\|^2\big)$ kills $Y$, and $\|P_f\|_\sigma^2\le2^{|Y|}$.
\end{lemma}

\begin{proof}
Let $m=|Y|$. The degree-$p$ part of $P_f$ is $(-1)^p\sum_{|S|=p}\prod_{y\in S}\inner z{y/\|y\|^2}$, so $\|(P_f)_p\|_{\mathrm F}\le\binom mp\rho^{-p}$ by Lemma~\ref{lem:poly-prod}, since the tensor of $\inner z{y/\|y\|^2}$ is $y/\|y\|^2$, of norm $1/\|y\|\le1/\rho$. Since $p!\binom mp\le m^p\le(\sigma\rho)^{2p}$,
\[
\|P_f\|_\sigma^2\le\sum_p\frac{p!}{\sigma^{2p}}\binom mp^2\rho^{-2p}\le\sum_p\binom mp=2^m .\qedhere
\]
\end{proof}

\begin{lemma}[Rescaling]\label{lem:rescale}
Let $s>0$ and let $Q$ be a polynomial of degree at most $(s\sigma)^2$. Then $\|Q(\cdot/s)\|_\sigma\le\|Q\|$.
\end{lemma}

\begin{proof}
The degree-$a$ part of $Q(\cdot/s)$ is $s^{-a}Q_a$, so $\|Q(\cdot/s)\|_\sigma^2=\sum_a\frac{a!}{(s\sigma)^{2a}}\|Q_a\|_{\mathrm F}^2$, and $a!\le a^a\le(s\sigma)^{2a}$ for $a\le(s\sigma)^2$.
\end{proof}

\begin{lemma}[Products in the $\|\cdot\|_\sigma$-norm]\label{lem:prodsigma}
For polynomials $Q,R$ with $\deg(QR)\le D$, $\|QR\|_\sigma^2\le2^D(D+1)\,\|Q\|_\sigma^2\|R\|_\sigma^2$.
\end{lemma}

\begin{proof}
Put $\alpha_a=\sqrt{a!}\,\sigma^{-a}\|Q_a\|_{\mathrm F}$ and $\beta_b=\sqrt{b!}\,\sigma^{-b}\|R_b\|_{\mathrm F}$. The degree-$c$ part of $QR$ is $\sum_{a+b=c}Q_aR_b$, and $\|Q_aR_b\|_{\mathrm F}\le\|Q_a\|_{\mathrm F}\|R_b\|_{\mathrm F}$ (Lemma~\ref{lem:poly-prod}). So
\[
\sqrt{c!}\,\sigma^{-c}\|(QR)_c\|_{\mathrm F}\le\sum_{a+b=c}\binom ca^{1/2}\alpha_a\beta_b\le2^{c/2}\sum_{a+b=c}\alpha_a\beta_b ,
\]
and by Cauchy--Schwarz over the at most $D+1$ pairs,
\[
\|QR\|_\sigma^2\le2^D(D+1)\sum_c\sum_{a+b=c}\alpha_a^2\beta_b^2\le2^D(D+1)\|Q\|_\sigma^2\|R\|_\sigma^2 .
\]
\end{proof}

\subsection{Proof of Lemma~\ref{lem:sharp}}\label{sec:proof-sharp}

\begin{proof}[Proof of Lemma~\ref{lem:sharp}]
The atoms are $\Delta$-separated and $p_j\ge(1-1/k)/(k-1)=1/k\ge\pmin$, so $\mu$ satisfies the assumptions made at the beginning of this appendix. Then $(G_\sigma)_{jm}=e^{-\sigma^2\Delta^2(j-m)^2/2}=\E e^{i(j-m)\Delta t}$ with $t\sim N(0,\sigma^2)$. Let $b_j=(-1)^{j-1}\binom{k-1}{j-1}$. Then
\begin{align*}
b^*G_\sigma b&=\E\Big|\sum_jb_je^{i(j-1)\Delta t}\Big|^2=\E|1-e^{i\Delta t}|^{2(k-1)}\\
&\le\Delta^{2(k-1)}\,\E t^{2(k-1)}=(\sigma\Delta)^{2(k-1)}\frac{(2k-2)!}{2^{k-1}(k-1)!} .
\end{align*}
By Proposition~\ref{prop:structure}-\eqref{item:structure:spec}, $\lambda_k(\TOEPLITZ_\mu)=\lmin(D_p^{1/2}G_\sigma D_p^{1/2})$. Testing this matrix on the vector $D_p^{-1/2}b$,
\[
\lambda_k(\TOEPLITZ_\mu)\ \le\ \frac{b^*G_\sigma b}{\sum_jb_j^2/p_j}\ \le\ \pmin\,\frac{b^*G_\sigma b}{b_{j_0}^2}\ \le\ \pmin\,k^2\Big(\frac{\sigma\Delta\sqrt k}2\Big)^{2(k-1)},
\]
since $|b_{j_0}|$ is the largest of the $k$ binomial coefficients $\binom{k-1}{j-1}$, whose sum is $2^{k-1}$, so that $|b_{j_0}|\ge2^{k-1}/k$, and since $(2k-2)!/(k-1)!=\prod_{i=k}^{2k-2}i\le(2k)^{k-1}$.
\end{proof}


%% file: appendix-lagrange.tex

\section{Proof of Theorem~\ref{thm:A}: killing a set in a ball}
\label{app:lagrange}

\subsection{Setting}
\label{app:setting}

Let $X$ and $\delta$ be as in Theorem~\ref{thm:A}, put $k:=|X|+1$ and
$x_1:=0$, and write $X=\{x_2,\dots,x_k\}$. So $\{0\}\cup X$ is $\delta$-separated, $\delta\le\|x\|\le1/2$ on $X$, and $(k-1)\delta\le1$. The last hypothesis
is a normalisation: if $|X|\delta>1$, the theorem applies with
$\delta'=1/|X|$ in place of $\delta$, and the bound is then $e^{O(|X|)}$,
which is the correct order in that case.

Recall the norm $\|P\|_{\ell_1}=\sum_r\|P_r\|_{\mathrm F}$ of Section~\ref{sec:spectral-sketch}; the $\|\cdot\|_\sigma$-norm plays no role in this appendix. We use the notion of killing~\eqref{eq:kill} of Appendix~\ref{sec:proof-thm:sp-toepl}, the tensors of polynomials and Lemmas~\ref{lem:poly-tensor} and~\ref{lem:norms1} of Appendix~\ref{app:tensors}, and the quantities $D(G)$, $r(G)$, $\alpha(G)$, $\Phi(G)$ and the notion of cluster of Definition~\ref{def:geometry}.

We prove that some polynomial $P$ kills $X$ with
\begin{equation}\label{eq:main-bound}
  \|P\|^2\ \le\ \|P\|_{\ell_1}^2\ \le\ e^{20(k-1)}\prod_{i=1}^{k-1}\frac1{(i\delta)^2}
  =\frac{e^{20(k-1)}}{\big((k-1)!\,\delta^{k-1}\big)^2}.
\end{equation}

On vectors, $\|\cdot\|$ and $\langle\cdot,\cdot\rangle$ are
Euclidean, $B(x,\rho)$ and $\bar B(x,\rho)$ are the open and closed balls,
$\hat y:=y/\|y\|$, $\Pi_V$ is the orthogonal projection onto a subspace $V$, and
$\log^+:=\max(0,\log)$. When Theorem~\ref{thm:A} is applied with $|X|=k-1$,
$k$ has the same meaning as in the main text. The
constants and letters of this appendix, such as $q$, $R$, $Z$ and $\tau$,
are local to it.

The plan of the proof is described in Section~\ref{sec:spectral-sketch}, and this appendix follows it. Section~\ref{app:induction} deduces Theorem~\ref{thm:A} from Proposition~\ref{prop:best-price}. Section~\ref{app:proof-best-price} proves Proposition~\ref{prop:best-price} from Propositions~\ref{prop:cluster-killer} and~\ref{prop:dense-ball}, which are proved in Sections~\ref{app:cluster-killer} and~\ref{app:dense-ball}. Section~\ref{app:sharpness} shows that the bound of the theorem is sharp.


\subsection{From Proposition~\ref{prop:best-price} to Theorem~\ref{thm:A}}
\label{app:induction}

Theorem~\ref{thm:A} follows from Proposition~\ref{prop:best-price} by induction: every $X'\subset X$ contains a group that can be killed at a low price per point, and such groups are removed one after the other. This section makes this precise; Proposition~\ref{prop:best-price} itself is proved in Section~\ref{app:proof-best-price}.

\begin{proposition}[The induction]\label{prop:induction}
Every $X'\subset X$ is killed by some $P_{X'}$ with
\begin{equation*}
  \log(\|P_{X'}\|_{\ell_1}^2)\ \le\ 2\sum_{i=1}^{|X'|}\log\Big(\frac{1}{i\delta}\Big)+20\,|X'| .
\end{equation*}
\end{proposition}

\begin{proof}
By induction on $|X'|$, with $P_\emptyset:=1$. For nonempty $X'$,
Proposition~\ref{prop:best-price} gives a nonempty $G\subset X'$ and a $P_G$ killing $G$
with $\log(\|P_G\|_{\ell_1}^2)\le|G|\big(2\log(1/(|X'|\delta))+20\big)$. Let
$P_{X'\setminus G}$ kill $X'\setminus G$ with the bound of the proposition (induction hypothesis), and put
$P_{X'}:=P_GP_{X'\setminus G}$. It kills $X'$: it is $1$ at the origin, it vanishes on $G\cup(X'\setminus G)=X'$, and its degree is at most $|G|+|X'\setminus G|=|X'|$. By Lemma~\ref{lem:norms1}-\eqref{item:norms1:prod}, $\log(\|P_{X'}\|_{\ell_1}^2)\le\log(\|P_G\|_{\ell_1}^2)+\log(\|P_{X'\setminus G}\|_{\ell_1}^2)$, so
\begin{align*}
  \log(\|P_{X'}\|_{\ell_1}^2)&\le2\sum_{i=1}^{|X'|-|G|}\log\Big(\frac{1}{i\delta}\Big)+20(|X'|-|G|)
  +2|G|\log\Big(\frac{1}{|X'|\delta}\Big)+20|G|\\
  &\le2\sum_{i=1}^{|X'|}\log\Big(\frac{1}{i\delta}\Big)+20|X'|,
\end{align*}
since $\log(1/(|X'|\delta))\le\log(1/(i\delta))$ for each of the $|G|$
indices $|X'|-|G|<i\le|X'|$.
\end{proof}

\begin{proof}[Proof of Theorem~\ref{thm:A}]
Take $P:=P_X$ from Proposition~\ref{prop:induction}: it has
degree at most $|X|=k-1$, and Lemma~\ref{lem:norms1}-\eqref{item:norms1:l2} gives
\eqref{eq:main-bound}.
\end{proof}

\subsection{Proof of Proposition~\ref{prop:best-price}}
\label{app:proof-best-price}

The proof is a dichotomy. Either some group has its affine hull far from the origin, and one affine factor kills it at the cost~\eqref{eq:sketch-target}; or some cluster is dense enough for Proposition~\ref{prop:cluster-killer} to give this price.

\begin{proposition}[Affine killer]
\label{prop:affine-killer}
Let $G\subset X$ be nonempty, let $p_G$ be the point of $\aff(G)$ nearest to the origin, so that $\alpha(G)=\|p_G\|$ (Definition~\ref{def:geometry}), and assume $\alpha(G)>0$. Put
$P^{\mathrm{aff}}_G(x):=1-\langle x,p_G\rangle/\|p_G\|^2$. Then
$P^{\mathrm{aff}}_G$ kills $G$, and
\[
  \|P^{\mathrm{aff}}_G\|_{\ell_1}=1+\frac1{\alpha(G)}\le\frac{3}{2\,\alpha(G)} .
\]
\end{proposition}

\begin{proof}
We have $\langle x-p_G,p_G\rangle=0$ for $x\in\aff(G)$, because
$p_G$ is the orthogonal projection of $0$ onto $\aff(G)$. So
$P^{\mathrm{aff}}_G$ vanishes on $\aff(G)\supset G$, it has degree
$1\le|G|$, and $P^{\mathrm{aff}}_G(0)=1$. The norm is
Lemma~\ref{lem:norms1}-\eqref{item:norms1:affine}, and $\alpha(G)\le r(G)\le1/2$ gives the inequality.
\end{proof}

\begin{lemma}[A far hull is cheap]
\label{lem:far-hull-cheap}
Let $X'\subset X$, and let $G\subset X'$ be nonempty with its affine hull far from the origin, that is $\alpha(G)\ge\frac32e^{-10|G|}|X'|\delta$. Then $P^{\mathrm{aff}}_G$ kills $G$ with \eqref{eq:sketch-target}.
\end{lemma}

\begin{proof}
By Proposition~\ref{prop:affine-killer} and this lower bound on $\alpha(G)$,
\[
  \log(\|P^{\mathrm{aff}}_G\|_{\ell_1}^2)\le2\log\Big(\frac{3}{2\,\alpha(G)}\Big)
  \le2\log\Big(\frac{1}{|X'|\delta}\Big)+20|G|
  \le|G|\Big(2\log\Big(\frac{1}{|X'|\delta}\Big)+20\Big),
\]
using $|G|\ge1$ and $\log(1/(|X'|\delta))\ge0$, which holds since $|X'|\delta\le(k-1)\delta\le1$.
\end{proof}

For $X'\subset X$ and a cluster $G\subset X'$, recall from Proposition~\ref{prop:dense-ball} that
\begin{equation}\label{eq:nu-G}
  \psi(G)=\max\Big(1.37,\ \frac2{17.23}\log^+\Big(\frac{|X'|\delta}{r(G)}\Big)\Big).
\end{equation}
The first term gives the hypothesis $|G|\ge0.685\,\Omega(G)$ of Proposition~\ref{prop:cluster-killer} (recall that $\Omega(G)=\big(9.36\log(\Phi(G))+45\big)\,D(G)/\delta$); the second pays, in the proof below, for the distance from $G$ to the origin.

Proposition~\ref{prop:dense-ball}, stated in Section~\ref{sec:spectral-sketch} and proved in Section~\ref{app:proof-dense-ball}, says the following: if $X'\subset X$ is nonempty and no nonempty
$G\subset X'$ has its affine hull far from the origin, then $X'$ contains a
cluster $G$ with
\begin{equation}\label{eq:dense}
  |G|\ \ge\ \frac{\psi(G)}2\,\Omega(G).
\end{equation}

\begin{proof}[Proof of Proposition~\ref{prop:best-price}]
Let $X'\subset X$ be nonempty. We have two cases.

\emph{Case 1: some group $G$ of $X'$ has its affine hull far from the origin.} By Lemma~\ref{lem:far-hull-cheap}, $P^{\mathrm{aff}}_G$ kills $G$ with $\log(\|P^{\mathrm{aff}}_G\|_{\ell_1}^2)\le|G|\big(2\log(1/(|X'|\delta))+20\big)$.

\emph{Case 2: no group of $X'$ has its affine hull far from the origin.} Proposition~\ref{prop:dense-ball} gives a cluster $G\subset X'$ with $|G|\ge\frac{\psi(G)}2\Omega(G)$. As $\psi(G)\ge1.37$, this gives $|G|\ge0.685\,\Omega(G)$, so by Proposition~\ref{prop:cluster-killer}, $P^{\mathrm{cl}}_G$ kills $G$ with
\[
  \log(\|P^{\mathrm{cl}}_G\|_{\ell_1}^2)\le\Omega(G)\log\Big(\frac1{r(G)}\Big)+2.77\,|G| .
\]
Write $\log(1/r(G))=\log(1/(|X'|\delta))+\log(|X'|\delta/r(G))$, and use $\Omega(G)\le2|G|/\psi(G)$ on each term. The first term is nonnegative, since $|X'|\delta\le1$, and $\psi(G)\ge1$, so it contributes at most $2|G|\log(1/(|X'|\delta))$. The second is at most $\log^+(|X'|\delta/r(G))\le\frac{17.23}2\psi(G)$, by definition of $\psi(G)$, so it contributes at most $17.23\,|G|$. Hence
\[
  \log(\|P^{\mathrm{cl}}_G\|_{\ell_1}^2)\le|G|\Big(2\log\Big(\frac1{|X'|\delta}\Big)+17.23+2.77\Big)=|G|\Big(2\log\Big(\frac1{|X'|\delta}\Big)+20\Big).
\]

In both cases, $X'$ contains a nonempty group $G$ killed by a polynomial $Q$ with $\log(\|Q\|_{\ell_1}^2)\le|G|\big(2\log(1/(|X'|\delta))+20\big)$.
\end{proof}

\subsection{The cluster killer: proof of Proposition~\ref{prop:cluster-killer}}
\label{app:cluster-killer}

The polynomial $P^{\mathrm{cl}}_G$ is built in two stages. A high power $h_J$ of
the affine factor $1-\langle\cdot,x_0\rangle/s_0^2$, with $x_0\in G$, equals $1$
at the origin and is small, but not zero, on $G$
(Section~\ref{app:affine-power}). We subtract from $h_J$ its interpolant on
$G$, built from Lagrange polynomials of $G$ multiplied by a linear factor that
vanishes at the origin. This kills $G$, keeps the value $1$ at the origin, and
costs no more than $h_J$ once $J$ is large compared with the norms of the
Lagrange polynomials (Section~\ref{app:refine}). The Lagrange polynomials of $G$
are built in two steps. First, bumps: powers of a Fej\'er kernel in
$\|\Pi_V(z-x)\|^2$, which equal $1$ at $x$ and whose values at the other points
of $G$ sum to at most $1/4$; this is where the line excess enters
(Section~\ref{app:bumps}). Second, a Neumann series turns the bumps into exact
Lagrange polynomials (Section~\ref{app:lagrange-basis}). Section~\ref{app:proof-cluster-killer}
chooses $J$ and bounds the degree and the norm of $P^{\mathrm{cl}}_G$ in terms
of $D(G)$, $r(G)$ and $\Phi(G)$.

Throughout, $G$ is a cluster, $x_0\in G$, $s_0:=\|x_0\|$ and
$\rho:=\max_{x\in G}\|x-x_0\|$. Its points satisfy $r(G)\le\|x\|\le1/2$, so
$r(G)\le1/2$, and $\delta\le\rho\le D(G)<r(G)/8\le1/16$.

\subsubsection{A power of an affine factor nearly kills a cluster}
\label{app:affine-power}

For $J\ge1$ put
\[
  a(z):=1-\frac{\langle z,x_0\rangle}{s_0^2},\qquad h_J:=a^J,\qquad
  \ell_{\mathrm{cost}}:=\log\Big(1+\frac1{s_0}\Big),\qquad
  \ell_{\mathrm{gain}}:=\log\Big(\frac{1+s_0}{\rho}\Big) .
\]
Thus $h_J$ has norm at most $e^{J\ell_{\mathrm{cost}}}$, and is smaller on $G$ by the
factor $e^{-J\ell_{\mathrm{gain}}}$:

\begin{lemma}\label{lem:affine-power}
\begin{enumerate}
\item\label{item:affine:norm} $h_J(0)=1$, $\deg(h_J)=J$ and $\|h_J\|_{\ell_1}\le e^{J\ell_{\mathrm{cost}}}$;
\item\label{item:affine:small} $|h_J(x)|\le(\rho/s_0)^J=e^{J(\ell_{\mathrm{cost}}-\ell_{\mathrm{gain}})}$ and
  $\langle x,x_0\rangle\ge\frac78s_0^2$ for every $x\in G$.
\end{enumerate}
\end{lemma}

\begin{proof}
\eqref{item:affine:norm} $a(0)=1$ and $a$ has degree $1$, as $x_0\ne0$. By
Lemma~\ref{lem:norms1}-\eqref{item:norms1:affine}, $\|a\|_{\ell_1}=1+\|x_0\|/s_0^2=1+1/s_0=e^{\ell_{\mathrm{cost}}}$, and by
Lemma~\ref{lem:norms1}-\eqref{item:norms1:prod}, $\|h_J\|_{\ell_1}\le\|a\|_{\ell_1}^J=e^{J\ell_{\mathrm{cost}}}$.
\eqref{item:affine:small} Let $x\in G$. Then $a(x)=\langle x_0-x,x_0\rangle/s_0^2$, so, by the
Cauchy--Schwarz inequality and $\|x-x_0\|\le\rho$, $|a(x)|\le\rho s_0/s_0^2=\rho/s_0$.
Hence $|h_J(x)|\le(\rho/s_0)^J$, and
$\rho/s_0=(1+\frac1{s_0})\frac\rho{1+s_0}=e^{\ell_{\mathrm{cost}}-\ell_{\mathrm{gain}}}$. Similarly,
$\langle x,x_0\rangle=s_0^2-\langle x_0-x,x_0\rangle\ge s_0^2-\rho s_0\ge\frac78s_0^2$,
since $\rho<r(G)/8\le s_0/8$.
\end{proof}

\subsubsection{Refining with Lagrange polynomials}
\label{app:refine}

\begin{lemma}\label{lem:refine}
Let $(L_x)_{x\in G}$ be polynomials with $L_x(y)=\mathbf 1[y=x]$ on $G$,
$\deg(L_x)\le Z$ and $\|L_x\|_{\ell_1}\le M$. Put
\begin{equation*}
  J:=\Big\lceil\frac1{\ell_{\mathrm{gain}}}\log\Big(\frac{8|G|M}{7r(G)}\Big)\Big\rceil,\qquad
  P(z):=h_J(z)-\sum_{x\in G}h_J(x)\,\frac{\langle z,x_0\rangle}{\langle x,x_0\rangle}\,L_x(z).
\end{equation*}
Then $P(0)=1$, $P=0$ on $G$, $\deg(P)\le\max(J,1+Z)$ and
$\|P\|_{\ell_1}\le2e^{J\ell_{\mathrm{cost}}}$.
\end{lemma}

\begin{proof}
At $z=0$ every term of the sum carries $\langle0,x_0\rangle=0$, so
$P(0)=h_J(0)=1$. At $z=y\in G$ the sum reduces to $h_J(y)$, so $P(y)=0$. The
degree bound is clear. By Lemma~\ref{lem:norms1}-\eqref{item:norms1:prod} and~\eqref{item:norms1:affine},
$\|\langle\cdot,x_0\rangle\|_{\ell_1}=s_0$, and by Lemma~\ref{lem:affine-power},
$s_0/\langle x,x_0\rangle\le8/(7s_0)\le8/(7r(G))$. So
\[
  \|P\|_{\ell_1}\le e^{J\ell_{\mathrm{cost}}}+|G|\,e^{J(\ell_{\mathrm{cost}}-\ell_{\mathrm{gain}})}\,\frac8{7r(G)}\,M
  =e^{J\ell_{\mathrm{cost}}}\Big(1+e^{-J\ell_{\mathrm{gain}}}\frac{8|G|M}{7r(G)}\Big)\le2e^{J\ell_{\mathrm{cost}}}
\]
by the choice of $J$: the correction is no larger than $h_J$.
\end{proof}

\subsubsection{Lagrange polynomials, first step: bumps}
\label{app:bumps}

For $N\ge1$, the Fej\'er kernel is
\[
  F_N(\vartheta)=\sum_{|k|\le N}\Big(1-\frac{|k|}{N+1}\Big)e^{ik\vartheta}
  =\frac1{N+1}\Big|\sum_{k=0}^Ne^{ik\vartheta}\Big|^2\ \ge\ 0,\qquad F_N(0)=N+1 .
\]
For $D_0>0$ put $\varphi(u):=1-2u/D_0^2$, which maps $[0,D_0^2]$ onto $[-1,1]$, and
\[
  K_N(u):=\frac{F_N(\arccos(\varphi(u)))}{N+1}\qquad(0\le u\le D_0^2).
\]
As $F_N(\vartheta)=1+2\sum_{k=1}^N\big(1-\frac k{N+1}\big)\cos(k\vartheta)$ and
$\cos(k\vartheta)=T_k(\cos(\vartheta))$, where $T_k$ is the Chebyshev polynomial of
degree $k$,
\[
  K_N(u)=\frac1{N+1}\Big(1+2\sum_{k=1}^N\Big(1-\frac k{N+1}\Big)T_k\big(\varphi(u)\big)\Big)
\]
is a polynomial of degree $N$ in $u$; we use this formula to define $K_N(u)$ for
every complex $u$.

\begin{lemma}[Fej\'er kernel]\label{lem:fejer}
Let $R:=3+\sqrt{10}$.
\begin{enumerate}
\item\label{item:fejer:unit} $K_N(0)=1$ and $0\le K_N\le1$ on $[0,D_0^2]$;
\item\label{item:fejer:decay} $K_N(t^2)\le\big(D_0/((N+1)t)\big)^2$ for $0<t\le D_0$;
\item\label{item:fejer:complex} $|K_N(u)|\le R^N$ for every complex $u$ with $|u|\le D_0^2$.
\end{enumerate}
\end{lemma}

\begin{proof}
\eqref{item:fejer:unit} For $u\in[0,D_0^2]$, $\varphi(u)\in[-1,1]$ and $\vartheta\in[0,\pi]$; then
$0\le F_N(\vartheta)\le N+1$, since a sum of $N+1$ unit vectors has modulus
at most $N+1$.
\eqref{item:fejer:decay} Let $\vartheta:=\arccos(\varphi(t^2))\in(0,\pi]$. Then
$\sin(\vartheta/2)^2=(1-\cos(\vartheta))/2=t^2/D_0^2$, so $\sin(\vartheta/2)=t/D_0$. Summing
the geometric series and using $|e^{i\alpha}-1|=2|\sin(\alpha/2)|$,
\[
  \Big|\sum_{k=0}^Ne^{ik\vartheta}\Big|=\frac{|e^{i(N+1)\vartheta}-1|}{|e^{i\vartheta}-1|}
  =\frac{|\sin((N+1)\vartheta/2)|}{\sin(\vartheta/2)}\le\frac{D_0}t ,
\]
and $K_N(t^2)=|\sum_ke^{ik\vartheta}|^2/(N+1)^2$ gives the bound.
\eqref{item:fejer:complex} Let $S(\zeta):=\sum_{k=0}^N\zeta^k$ and, for
$\zeta\in\mathbb C\setminus\{0\}$, let $u_\zeta:=\frac{D_0^2}2\big(1-\frac{\zeta+\zeta^{-1}}2\big)$,
so that $\varphi(u_\zeta)=\frac{\zeta+\zeta^{-1}}2$. As $K_N$ is a polynomial, both
$S(\zeta)S(1/\zeta)$ and $(N+1)^2K_N(u_\zeta)$ are Laurent polynomials in $\zeta$.
They agree on the unit circle: for $\zeta=e^{i\vartheta}$, $\varphi(u_\zeta)=\cos(\vartheta)$,
so $u_\zeta\in[0,D_0^2]$, and
$S(\zeta)S(1/\zeta)=|S(e^{i\vartheta})|^2=(N+1)F_N(\vartheta)=(N+1)^2K_N(u_\zeta)$
by the definition of $K_N$, $F_N$ being even. Two Laurent polynomials that agree
on the unit circle are equal, since after multiplication by a power of $\zeta$
their difference is a polynomial with infinitely many roots. Hence
$S(\zeta)S(1/\zeta)=(N+1)^2K_N(u)$ whenever $\frac{\zeta+\zeta^{-1}}2=\varphi(u)$.
Given $u$ with $|u|\le D_0^2$, $|\varphi(u)|\le3$; the two roots of
$\zeta^2-2\varphi(u)\zeta+1$ have product $1$, so one of them has $|\zeta|\ge1$, and
$|\zeta|\le|\varphi|+|\varphi^2-1|^{1/2}\le3+\sqrt{10}=R$. So
$|S(\zeta)|\le R^{N+1}/(R-1)$, $|S(1/\zeta)|\le N+1$, and
$|K_N(u)|\le R^N\cdot R/\big((R-1)(N+1)\big)\le R^N$, since $R/(R-1)\le2\le N+1$.
\end{proof}

Let $Y$ be finite and $\delta$-separated with $|Y|\ge2$, $\Phi:=\Phi(Y)$,
$D:=D(Y)\ge\delta$, and
\begin{equation}\label{eq:Z}
  Z(Y):=\frac{2D(Y)}\delta\,\log_2\big(80\,\Phi(Y)\big).
\end{equation}

\begin{lemma}[A bump]\label{lem:bump}
There is a polynomial $q_Y$ of one variable such that, for every $x\in Y$:
\begin{enumerate}
  \item\label{item:bump:unit} $q_Y(0)=1$ and $0\le q_Y\le1$ on $[0,D^2]$;
  \item\label{item:bump:sum} $\sum_{y\in Y\setminus\{x\}}q_Y(\|y-x\|^2)\le1/4$;
  \item\label{item:bump:deg} $1\le\deg(q_Y)\le Z(Y)/2$;
  \item\label{item:bump:complex} $|q_Y(u)|\le R^{\deg(q_Y)}$ for every complex $u$ with $|u|\le D^2$.
\end{enumerate}
\end{lemma}

\begin{proof}
Let $N+1:=\lceil2D/\delta\rceil$, so $N\ge1$, let $p$ be the least integer
with $4^p\ge20\Phi$, so $p\ge3$, and $q_Y:=K_N^p$, with $D_0:=D$ in the definition of $K_N$. Then~\eqref{item:bump:unit} and~\eqref{item:bump:complex} follow
from Lemma~\ref{lem:fejer}-\eqref{item:fejer:unit} and~\eqref{item:fejer:complex}, and Lemma~\ref{lem:fejer}-\eqref{item:fejer:decay} with
$N+1\ge2D/\delta$ gives
\[
  q_Y(t^2)\ \le\ \Big(\frac\delta{2t}\Big)^{2p}\qquad(0<t\le D).
\]
\emph{Shells.} Fix $x\in Y$. For $j\ge0$, the points $y$ with
$2^j\delta\le\|y-x\|<2^{j+1}\delta$ lie in $\bar B(x,2^{j+1}\delta)$ and differ
from $x$. By the definition of $\Phi$, $|Y\cap\bar B(x,\rho)|\le\Phi(1+2\rho/\delta)$
for every $\rho\ge0$; with $\rho=2^{j+1}\delta$, there are at most
$\Phi(1+2^{j+2})-1$ such points. This is where the
line excess enters. Each of them has $q_Y(\|y-x\|^2)\le4^{-p(j+1)}$, and every
$y\ne x$ lies in one shell, since $\|y-x\|\ge\delta$. Hence
\begin{align*}
  \sum_{y\ne x}q_Y(\|y-x\|^2)&\le\sum_{j\ge0}\big(\Phi-1+\Phi\,2^{j+2}\big)4^{-p(j+1)}
  =\frac{(\Phi-1)4^{-p}}{1-4^{-p}}+\frac{4\Phi\,4^{-p}}{1-2\cdot4^{-p}}\\
  &\le\frac{\Phi-1}{20\Phi-1}+\frac{2\Phi}{10\Phi-1}\le\frac14 .
\end{align*}
The inequality on the second line holds because both terms increase with
$4^{-p}$, which is at most $1/(20\Phi)$. The last one holds because the
middle expression is increasing in $\Phi$, so it is at most its limit
$\frac1{20}+\frac15=\frac14$ as $\Phi\to\infty$. This is~\eqref{item:bump:sum}.
\emph{Degree.} $N\le2D/\delta$ and
$p\le\log_4(20\Phi)+1=\log_2(80\Phi)/2$, so
$\deg(q_Y)=Np\le Z(Y)/2$, which is~\eqref{item:bump:deg}.
\end{proof}

\subsubsection{Lagrange polynomials, second step: Neumann correction}
\label{app:lagrange-basis}

\begin{lemma}[Neumann correction]\label{lem:neumann}
Let $Y$ be finite, $0\le\eta<1$, and $(F_x)_{x\in Y}$ functions with
$F_x(x)=1$ and $\sum_{y\in Y\setminus\{x\}}|F_x(y)|\le\eta$. Then
$A:=(F_y(x))_{x,y\in Y}$ is invertible,
$L_x:=\sum_y(A^{-1})_{yx}F_y$ satisfies $L_x(z)=\mathbf 1[z=x]$ on $Y$, and
$\|L_x\|_*\le\max_y\|F_y\|_*/(1-\eta)$ for every seminorm $\|\cdot\|_*$ on the
span of the $F_y$.
\end{lemma}

\begin{proof}
Write $A=I+E$, so that $E_{xx}=0$ and $E_{xy}=F_y(x)$ for $x\ne y$. For
$v\in\R^Y$, with $\|v\|_1:=\sum_y|v_y|$,
\[
  \|Ev\|_1=\sum_x\Big|\sum_{y\ne x}F_y(x)\,v_y\Big|
  \le\sum_y|v_y|\sum_{x\ne y}|F_y(x)|\le\eta\,\|v\|_1 .
\]
Hence $\|E^iv\|_1\le\eta^i\|v\|_1$, the series $\sum_{i\ge0}(-E)^i$ converges,
and its sum is the inverse of $I+E=A$. Applied to the basis vector $e_x$, this
gives $\sum_y|(A^{-1})_{yx}|=\|A^{-1}e_x\|_1\le\sum_{i\ge0}\eta^i=1/(1-\eta)$.
For $z\in Y$, $L_x(z)=\sum_yF_y(z)(A^{-1})_{yx}=(AA^{-1})_{zx}=\mathbf 1[z=x]$, and
$\|L_x\|_*\le\sum_y|(A^{-1})_{yx}|\,\|F_y\|_*\le\max_y\|F_y\|_*/(1-\eta)$.
\end{proof}

\begin{lemma}[Powers of a centred quadratic]\label{lem:quadratic}
Let $V$ be a subspace of dimension $w$, $x\in\mathbb R^d$ with $\|x\|\le1$, and
$g(z):=\|\Pi_V(z-x)\|^2$. Then $\|g^i\|_{\ell_1}\le2^{w/2}5^i$ for every integer
$i\ge0$.
\end{lemma}

\begin{proof}
Take orthonormal coordinates with $V=\operatorname{span}(e_1,\dots,e_w)$.
\emph{Pure powers.} Let $b\ge1$. As $\|\Pi_Vz\|^2=\sum_{i\le w}\langle e_i,z\rangle^2$,
the multinomial formula gives
\[
  \|\Pi_Vz\|^{2b}=\sum_{|\beta|=b}\frac{b!}{\beta!}\prod_{i\le w}\langle e_i,z\rangle^{2\beta_i},
\]
over $\beta\in\mathbb N^w$ with $|\beta|:=\beta_1+\dots+\beta_w=b$, where
$\beta!:=\prod_i\beta_i!$. By Lemma~\ref{lem:poly-tensor}, the tensor of $\prod_i\langle e_i,z\rangle^{2\beta_i}$
is $S_\beta:=\sym(T_\beta)$, where $T_\beta:=v_1\otimes\dots\otimes v_{2b}$,
the first $2\beta_1$ vectors $v_l$ being equal to $e_1$, the next $2\beta_2$ to
$e_2$, and so on. Let $\beta'$ be another multi-index with $|\beta'|=b$, and
$v'_1,\dots,v'_{2b}$ the corresponding vectors. As $\sym$ is an
orthogonal projection (Lemma~\ref{lem:sym}),
\[
  \langle S_\beta,S_{\beta'}\rangle_{\mathrm F}=\langle\sym(T_\beta),T_{\beta'}\rangle_{\mathrm F}
  =\frac1{(2b)!}\sum_\pi\prod_{l\le2b}\langle v_{\pi(l)},v'_l\rangle .
\]
As the $v_l$ and $v'_l$ are basis vectors, each term of the sum is $1$ if
$v_{\pi(l)}=v'_l$ for every $l$, and $0$ otherwise. If $\beta\ne\beta'$, some
$e_i$ appears a different number of times among the $v_l$ and among the
$v'_l$, so every term vanishes: $S_\beta\perp S_{\beta'}$. If $\beta=\beta'$,
the terms equal to $1$ are those of the permutations $\pi$ that map each block
of equal vectors onto itself, and there are $(2\beta)!:=\prod_i(2\beta_i)!$ of
them. Hence $\|S_\beta\|_{\mathrm F}^2=(2\beta)!/(2b)!$. Therefore
\begin{align*}
  \big\|\|\Pi_Vz\|^{2b}\big\|_{\mathrm F}^2&=\sum_{|\beta|=b}\Big(\frac{b!}{\beta!}\Big)^2\frac{(2\beta)!}{(2b)!}
  =\binom{2b}b^{-1}\sum_{|\beta|=b}\prod_{i\le w}\binom{2\beta_i}{\beta_i}\\
  &\le\frac{4^b}{\binom{2b}b}\binom{b+w-1}{w-1}\le2^b\cdot2^{b+w-1},
\end{align*}
using $\binom{2\beta_i}{\beta_i}\le4^{\beta_i}$, $\binom{2b}b=\prod_{i\le b}\frac{b+i}i\ge2^b$,
and the fact that a binomial coefficient $\binom nj$ is at most $2^n$. So
$\big\|\|\Pi_Vz\|^{2b}\big\|_{\mathrm F}\le2^{b+w/2}$, also for $b=0$.
\emph{Expansion.} $g(z)=\|\Pi_Vz\|^2-2\langle z,\Pi_Vx\rangle+\|\Pi_Vx\|^2$. By
the multinomial formula, $g^i$ is the sum over $i_1+i_2+i_3=i$ of
$\frac{i!}{i_1!\,i_2!\,i_3!}\|\Pi_Vz\|^{2i_1}(-2\langle z,\Pi_Vx\rangle)^{i_2}\|\Pi_Vx\|^{2i_3}$.
Each term has norm at most $2^{i_1+w/2}2^{i_2}$ by
Lemma~\ref{lem:norms1}-\eqref{item:norms1:prod} and~\eqref{item:norms1:affine} and $\|\Pi_Vx\|\le1$. Summing,
$\|g^i\|_{\ell_1}\le2^{w/2}\sum\frac{i!}{i_1!\,i_2!\,i_3!}2^{i_1}2^{i_2}=2^{w/2}5^i$.
\end{proof}

\begin{proposition}[Lagrange polynomials on a small set]
\label{prop:lagrange-small}
Let $Y$ be finite and $\delta$-separated with $|Y|\ge2$, $\|y\|\le1/2$ on $Y$
and $D(Y)\le1/8$. Let $V:=\operatorname{span}\{y-y':y,y'\in Y\}$,
$w:=\dim(V)\le|Y|-1$, and $b_x(z):=q_Y\big(\|\Pi_V(z-x)\|^2\big)$ for $x\in Y$.
Then Lemma~\ref{lem:neumann} applies with $F_x:=b_x$ and $\eta=1/4$, and the
polynomials $L^Y_x$ it gives satisfy $L^Y_x(z)=\mathbf 1[z=x]$ on $Y$, $\deg(L^Y_x)\le Z(Y)$, and, with
$D:=D(Y)$,
\begin{equation*}
  \log(\|L^Y_x\|_{\ell_1})\ \le\ \log\Big(\frac{4}{3}\Big)+\frac w2\log(2)+\frac{Z(Y)}2\log\Big(\frac{\gamma}{D^2}\Big)
  \qquad(x\in Y),\qquad \gamma:=\frac{400R}{79}.
\end{equation*}
\end{proposition}

\begin{proof}
For $y\in Y$, $y-x\in V$, so $b_x(y)=q_Y(\|y-x\|^2)$: by Lemma~\ref{lem:bump},
$b_x(x)=1$, $\sum_{y\ne x}|b_x(y)|\le1/4$ and $\deg(b_x)=2m\le Z(Y)$, with
$m:=\deg(q_Y)$. Write $q_Y(u)=\sum_{j\le m}q_ju^j$ and
$g_x(z):=\|\Pi_V(z-x)\|^2$, so that $b_x=\sum_{j\le m}q_j\,g_x^j$. The $j$-th
Fourier coefficient of $\vartheta\mapsto q_Y(D^2e^{i\vartheta})$ is $q_jD^{2j}$, so
$|q_j|D^{2j}\le\max_{|u|=D^2}|q_Y(u)|\le R^m$ by
Lemma~\ref{lem:bump}-\eqref{item:bump:complex}. By Lemma~\ref{lem:quadratic}, as
$\|x\|\le1/2$, $\|g_x^j\|_{\ell_1}\le2^{w/2}5^j$. Hence, by the triangle inequality,
\[
  \|b_x\|_{\ell_1}\ \le\ \sum_{j\le m}|q_j|\,\|g_x^j\|_{\ell_1}\ \le\ 2^{w/2}R^m\sum_{j\le m}\Big(\frac5{D^2}\Big)^j .
\]
As $D\le1/8$, $5/D^2\ge320$, and the geometric sum is at most
$\frac{320}{319}(5/D^2)^m\le\frac{80}{79}(5/D^2)^m$. With $\gamma=\frac{80}{79}\cdot5R$ and $m\ge1$, this gives
$\|b_x\|_{\ell_1}\le2^{w/2}(\gamma/D^2)^m\le2^{w/2}(\gamma/D^2)^{Z(Y)/2}$, since
$\gamma/D^2>1$ and $m\le Z(Y)/2$.
Lemma~\ref{lem:neumann} with $F_x:=b_x$, $\eta=1/4$ and the seminorm
$\|\cdot\|_{\ell_1}$ gives the rest.
\end{proof}

\subsubsection{Choice of $J$ and proof of Proposition~\ref{prop:cluster-killer}}
\label{app:proof-cluster-killer}

Throughout this section, $G$ is a cluster, $r:=r(G)$, $D:=D(G)$ and $Z:=Z(G)$.
Recall that $x_0\in G$, $s_0=\|x_0\|$, $\rho=\max_{x\in G}\|x-x_0\|$,
$\ell_{\mathrm{cost}}=\log(1+1/s_0)$ and $\ell_{\mathrm{gain}}=\log((1+s_0)/\rho)$, and that
$\rho\le D<r/8\le1/16$ and $r\le s_0\le1/2$. Since $D<1/16$,
Proposition~\ref{prop:lagrange-small} applies to $Y=G$; let
$M:=\max_x\|L^G_x\|_{\ell_1}$, and let $P^{\mathrm{cl}}_G$ be the polynomial $P$ of
Lemma~\ref{lem:refine} with $L_x:=L^G_x$. By that lemma, $P^{\mathrm{cl}}_G(0)=1$,
$P^{\mathrm{cl}}_G=0$ on $G$, and
\begin{gather*}
  \deg(P^{\mathrm{cl}}_G)\le\max(J,1+Z),\qquad
  \log(\|P^{\mathrm{cl}}_G\|_{\ell_1}^2)\le\log(4)+2J\ell_{\mathrm{cost}},\\
  J=\Big\lceil\frac\Xi{\ell_{\mathrm{gain}}}\Big\rceil,\qquad \Xi:=\log\Big(\frac{8|G|M}{7r}\Big).
\end{gather*}

\begin{lemma}\label{lem:Xi}
$\Xi\le0.738|G|+1.621\,Z\ell_{\mathrm{gain}}+\log(1/r)$.
\end{lemma}

\begin{proof}
By Proposition~\ref{prop:lagrange-small} with $w\le|G|-1$,
$\log(M)\le\log(4/3)+\frac{|G|-1}2\log(2)+\frac Z2\log(\gamma/D^2)$, so
\[
  \Xi\ \le\ |G|\,f(|G|)+\frac Z2\log\Big(\frac{\gamma}{D^2}\Big)+\log\Big(\frac{1}{r}\Big),\qquad
  f(j):=\frac1j\Big(\log\Big(\frac{32j}{21}\Big)+\frac{j-1}2\log(2)\Big).
\]
\emph{The first term.} We have $f(j)=\frac{\log(2)}2+\frac1j\big(\log(j)+\log(32/21)-\frac{\log(2)}2\big)$, whose
derivative in $j$ has the sign of $1-\log(j)-\log(32/21)+\frac{\log(2)}2$, which is
negative for $j\ge3$. So for $j\ge2$, $f(j)\le\max(f(2),f(3))=f(3)=\frac13\log(64/7)\le0.738$.
\emph{The second term.} As $\rho\le D$, $\log(\gamma/D^2)\le\log(\gamma)+2\log(1/\rho)$.
As $\rho<1/16$, $\log(1/\rho)>\log(16)$, so $\log(\gamma)\le\frac{\log(\gamma)}{\log(16)}\log(1/\rho)$.
Hence $\log(\gamma/D^2)\le\big(2+\frac{\log(\gamma)}{\log(16)}\big)\log(1/\rho)\le3.242\log(1/\rho)$,
using $\gamma=400R/79\le31.21$. Finally $\log(1/\rho)\le\ell_{\mathrm{gain}}$, since
$1+s_0\ge1$.
\end{proof}

\begin{lemma}\label{lem:cl-degree}
$\deg(P^{\mathrm{cl}}_G)\le0.267|G|+\frac12(4+3.242Z)$.
\end{lemma}

\begin{proof}
By definition, $J\le1+\Xi/\ell_{\mathrm{gain}}$. We divide the bound of
Lemma~\ref{lem:Xi} by $\ell_{\mathrm{gain}}$, using $\ell_{\mathrm{gain}}\ge\log(1/\rho)$, as $1+s_0\ge1$. Since $\rho<1/16$,
$\ell_{\mathrm{gain}}>\log(16)$ and $0.738/\log(16)\le0.267$; since $\rho<r$, $\ell_{\mathrm{gain}}>\log(1/r)$.
Hence $J\le2+0.267|G|+1.621Z=0.267|G|+\frac12(4+3.242Z)$. Also
$1+Z\le\frac12(4+3.242Z)$, and $\deg(P^{\mathrm{cl}}_G)\le\max(J,1+Z)$.
\end{proof}

\begin{lemma}\label{lem:cl-norm}
$\log(\|P^{\mathrm{cl}}_G\|_{\ell_1}^2)\le(4+3.242Z)\log(1/r)+(2+3.242Z)\log(3/2)+2.17|G|$.
\end{lemma}

\begin{proof}
By $J\le1+\Xi/\ell_{\mathrm{gain}}$ and Lemma~\ref{lem:Xi},
\[
  2J\ell_{\mathrm{cost}}\ \le\ 2\ell_{\mathrm{cost}}+3.242\,Z\ell_{\mathrm{cost}}+\frac{\ell_{\mathrm{cost}}}{\ell_{\mathrm{gain}}}\Big(1.476|G|+2\log\Big(\frac{1}{r}\Big)\Big).
\]
As $\rho<s_0$, $\ell_{\mathrm{cost}}=\log((1+s_0)/s_0)<\log((1+s_0)/\rho)=\ell_{\mathrm{gain}}$, so the last term is at
most $1.476|G|+2\log(1/r)$. As $r\le s_0\le1/2$,
$\ell_{\mathrm{cost}}=\log(1/s_0)+\log(1+s_0)\le\log(1/r)+\log(3/2)$. Finally
$\log(4)\le|G|\log(2)$, as $|G|\ge2$, and $1.476+\log(2)\le2.17$. Adding up gives the
bound.
\end{proof}

\begin{proof}[Proof of Proposition~\ref{prop:cluster-killer}]
Recall that $Z=\frac{2D}\delta\log_2(80\Phi(G))$ and
$\Omega(G)=\frac D\delta\big(9.36\log(\Phi(G))+45\big)$. Since
$\frac{6.484}{\log(2)}\le9.36$, $6.484\log_2(80)\le41$, $\Phi(G)\ge1$ and $D\ge\delta$,
\[
  4+3.242Z=4+\frac{6.484D}\delta\cdot\frac{\log(\Phi(G))+\log(80)}{\log(2)}\ \le\ \Omega(G).
\]
The hypothesis $|G|\ge0.685\,\Omega(G)$ gives $\Omega(G)/2\le|G|/1.37\le0.730|G|$.
By Lemma~\ref{lem:cl-degree}, $\deg(P^{\mathrm{cl}}_G)\le(0.267+0.730)|G|\le|G|$;
as $P^{\mathrm{cl}}_G(0)=1$ and $P^{\mathrm{cl}}_G=0$ on $G$, it kills $G$. In
Lemma~\ref{lem:cl-norm}, $(4+3.242Z)\log(1/r)\le\Omega(G)\log(1/r)$, as
$r\le1/2$, and $(2+3.242Z)\log(3/2)\le\Omega(G)\log(3/2)\le1.46\log(3/2)\,|G|\le0.592|G|$;
since $2.17+0.592\le2.77$, this gives~\eqref{eq:cluster-bound}.
\end{proof}

\subsection{The dense ball: proof of Proposition~\ref{prop:dense-ball}}
\label{app:small-ball}
\label{app:dense-ball}

This section is purely geometric: it involves point sets, not polynomials. It proves Proposition~\ref{prop:dense-ball}, in the form~\eqref{eq:dense}, with $\psi(G)$ as in~\eqref{eq:nu-G}. The proof has three steps (Figure~\ref{fig:dense-ball}). Step~1 chooses a
scale $s$ at which the annulus $s\le\|x\|<2s$ holds many points of $X'$. Since
no group of $X'$ has its affine hull far from the origin, the points of norm at
least $s$ lie in a thin cone around a subspace of low dimension
(Section~\ref{app:thin-cone}), whose part in the annulus is covered by few
balls of radius $s/16$ (Section~\ref{app:covering}); Step~2 takes one of these
balls that holds many points. Step~3 takes, inside it, the ball that realises
the line excess, whose points form the cluster.
Section~\ref{app:proof-dense-ball} carries out the three steps, and lemmas that
are only tools are collected in Section~\ref{app:dense-aux}.

\subsubsection{Far points with hulls close to the origin lie in a thin cone}
\label{app:thin-cone}

\begin{lemma}[Thin cone]\label{lem:thin-cone}
Let $0<\tau\le1$, $q\ge1$, $s>0$, and let $U\subset\{y:\|y\|\ge s\}$ be finite
with $\alpha(G)<s(\tau/2)^{q-1}$ for every $G\subset U$ with $|G|=q$. Then
$U$ lies in a thin cone around a subspace of dimension at most $q-1$: there is
a subspace $V$ with $\dim(V)\le q-1$ and $\operatorname{dist}(\hat y,V)<\tau$
for every $y\in U$.
\end{lemma}

\begin{proof}
If $U=\emptyset$, take $V:=\{0\}$. Otherwise we construct $V$ by adding points greedily. Let
$z_1\in U$ have the smallest norm. Given $z_1,\dots,z_k$, let
$V_k:=\operatorname{span}\{z_1,\dots,z_k\}$; if some $z\in U$ has
$\operatorname{dist}(\hat z,V_k)\ge\tau$, let $z_{k+1}$ be such a point,
otherwise stop. Since $z_{k+1}\notin V_k$, $\dim(V_k)=k$ and the process stops,
at some $k$ for which $V:=V_k$ satisfies $\operatorname{dist}(\hat y,V)<\tau$ for
every $y\in U$. It remains to show that $k\le q-1$. Put
$\alpha_k:=\alpha(\{z_1,\dots,z_k\})$; we show below that
$\alpha_k\ge\frac\tau2\alpha_{k-1}$ for $k\ge2$. As $\alpha_1=\|z_1\|\ge s$,
the $q$ distinct points $z_1,\dots,z_q$, if they existed, would satisfy
$\alpha_q\ge s(\tau/2)^{q-1}$, against the hypothesis.

Let $k\ge2$ and $x\in\aff\{z_1,\dots,z_k\}$. Write
$x=w+\lambda z_k$, where $\lambda$ is the coefficient of $z_k$ and $w$ is a
combination of $z_1,\dots,z_{k-1}$ with coefficients summing to $1-\lambda$.
Then $w\in V_{k-1}$. Put $\alpha:=\alpha_{k-1}$. If $\lambda\ne1$, then
$w/(1-\lambda)\in\aff\{z_1,\dots,z_{k-1}\}$, so
$\|w\|\ge|1-\lambda|\,\alpha$; this also holds trivially if $\lambda=1$. Let $\Pi$ be the orthogonal projection
onto $V_{k-1}$, $\rho:=\|z_k\|$ and $\theta\in(0,\pi/2]$ the angle between $z_k$
and $V_{k-1}$, so that $\|z_k-\Pi z_k\|=\rho\sin(\theta)$, $\|\Pi z_k\|=\rho\cos(\theta)$
and $\sin(\theta)=\operatorname{dist}(\hat z_k,V_{k-1})\ge\tau$. With $t:=|\lambda|$,
by the triangle inequality and $|1-\lambda|\ge1-t$,
$\|w+\lambda\Pi z_k\|\ge\|w\|-t\|\Pi z_k\|\ge(1-t)\alpha-t\rho\cos(\theta)$,
and Pythagoras gives
\[
  \|x\|^2=\|w+\lambda\Pi z_k\|^2+\lambda^2\|z_k-\Pi z_k\|^2
  \ge\big(\alpha-t(\alpha+\rho\cos(\theta))\big)_+^2+t^2\rho^2\sin(\theta)^2 .
\]
For $t\ge\alpha/(\alpha+\rho\cos(\theta))$ the right-hand side is at least its
value at $t=\alpha/(\alpha+\rho\cos(\theta))$, so for every $t\ge0$ it is at least
\[
  \min_{u\in\mathbb R}\Big(\big(\alpha-u(\alpha+\rho\cos(\theta))\big)^2+u^2\rho^2\sin(\theta)^2\Big)
  =\frac{\alpha^2\rho^2\sin(\theta)^2}{\rho^2\sin(\theta)^2+(\alpha+\rho\cos(\theta))^2}.
\]
Hence
\[
  \|x\|\ \ge\ \frac{\alpha\rho\sin(\theta)}{\sqrt{\rho^2\sin(\theta)^2+(\alpha+\rho\cos(\theta))^2}}
  \ \ge\ \frac{\alpha\sin(\theta)}{\sqrt{2+2\cos(\theta)}}
  \ \ge\ \frac{\alpha\sin(\theta)}2\ \ge\ \frac\tau2\,\alpha,
\]
where the second inequality uses $\alpha\le\|z_1\|\le\rho$, and the third one
$\cos(\theta)\le1$. Taking the
infimum over $x$ gives $\alpha_k\ge\frac\tau2\alpha_{k-1}$.
\end{proof}

\subsubsection{A thin cone meets an annulus in few small balls}
\label{app:covering}

\begin{lemma}[Covering]\label{lem:covering}
Let $0<\tau\le1/(32\sqrt2)$, $s>0$, and $V$ a subspace of dimension $w\ge1$.
The set $\{y:s\le\|y\|<2s,\ \operatorname{dist}(\hat y,V)<\tau\}$ is covered by
at most $(1+2/\tau)^w$ open balls of radius $s/16$.
\end{lemma}

\begin{proof}
A point $y$ of the set has
$\|y-\Pi_Vy\|=\|y\|\operatorname{dist}(\hat y,V)<2s\tau$ and $\|\Pi_Vy\|<2s$.
It is classical that the ball $\{v\in V:\|v\|\le2s\}$ has a $2s\tau$-net
$\mathcal N$ with $|\mathcal N|\le(1+2/\tau)^w$ \cite[Corollary~4.2.11]{Ver26}.
Some $v\in\mathcal N$ has $\|\Pi_Vy-v\|\le2s\tau$, and $y-v$ is the sum of the
orthogonal vectors $\Pi_Vy-v$ and $y-\Pi_Vy$, so
$\|y-v\|<2\sqrt2\,\tau s\le s/16$.
\end{proof}

\begin{corollary}[A small ball with many points]\label{cor:small-ball}
Under the hypotheses of Lemma~\ref{lem:thin-cone}, with
$\tau\le1/(32\sqrt2)$ and $U\subset\{y:s\le\|y\|<2s\}$, some open ball $B(v,s/16)$ contains at least
$(1+2/\tau)^{-(q-1)}|U|$ points of $U$.
\end{corollary}

\begin{proof}
Lemma~\ref{lem:thin-cone} gives a subspace $V$ with $w:=\dim(V)\le q-1$ and
$\operatorname{dist}(\hat y,V)<\tau$ for every $y\in U$. If $U=\emptyset$ there
is nothing to prove; otherwise $w\ge1$, because
$\operatorname{dist}(\hat y,\{0\})=1>\tau$. Therefore Lemma~\ref{lem:covering}
covers $U$ by at most $(1+2/\tau)^{q-1}$ balls of radius $s/16$, and one of them
contains at least the stated fraction of $U$.
\end{proof}

\subsubsection{Proof of Proposition~\ref{prop:dense-ball}}
\label{app:proof-dense-ball}

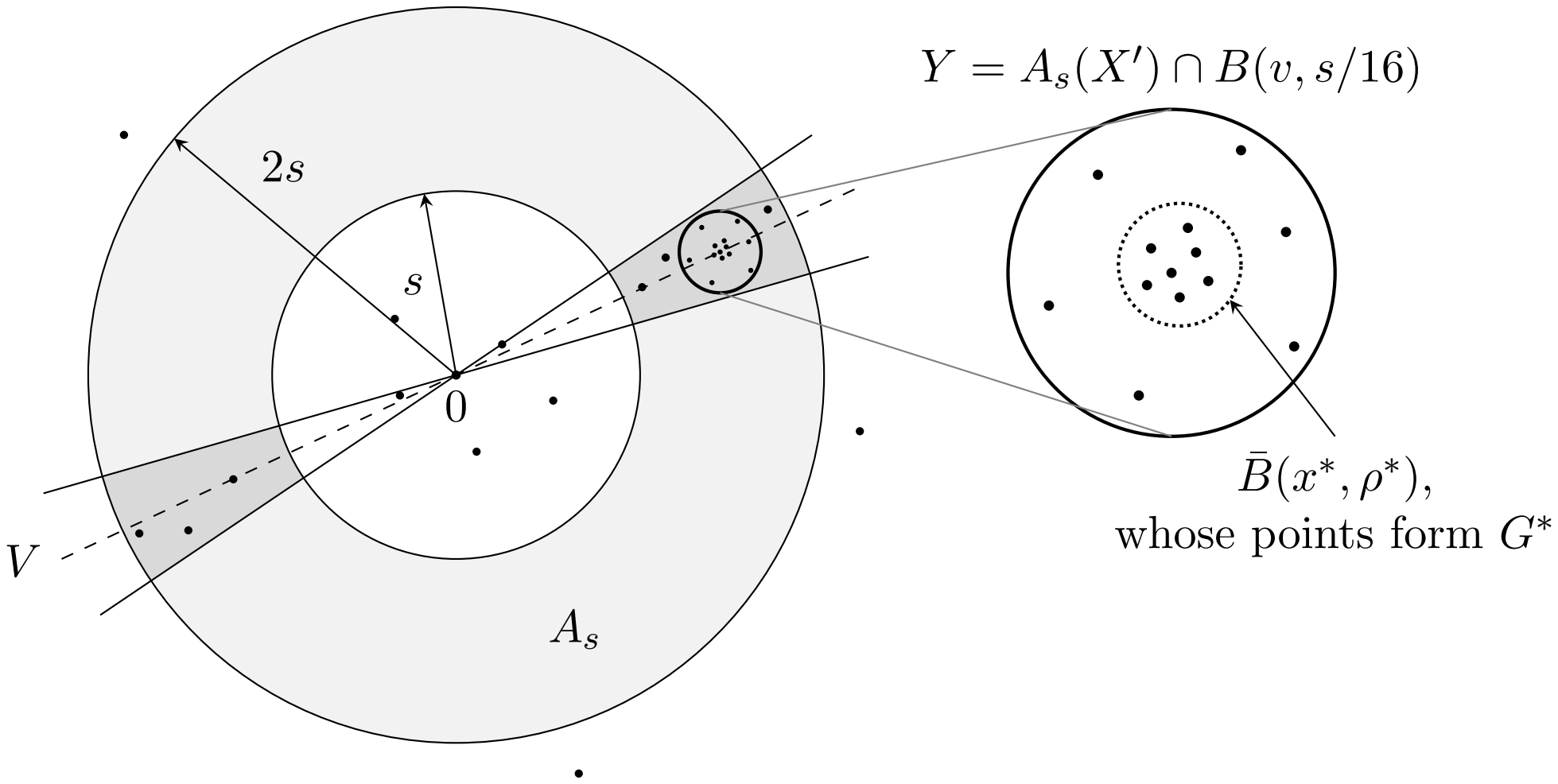
\begin{figure}[t]
\centering
\begin{tikzpicture}[>=stealth,scale=0.85]
  \fill[gray!10,even odd rule] (0,0) circle (3.6) (0,0) circle (1.8);
  \fill[gray!30] (16:1.8) arc (16:34:1.8) -- (34:3.6) arc (34:16:3.6) -- cycle;
  \fill[gray!30] (196:1.8) arc (196:214:1.8) -- (214:3.6) arc (214:196:3.6) -- cycle;
  \draw (0,0) circle (1.8);
  \draw (0,0) circle (3.6);
  \draw[thin] (196:4.2) -- (16:4.2);
  \draw[thin] (214:4.2) -- (34:4.2);
  \draw[dashed] (25:4.3) -- (205:4.3) node[left] {$V$};
  \fill (0,0) circle (0.045) node[below] {$0$};
  \draw[->] (0,0) -- (100:1.8) node[midway,left] {$s$};
  \draw[->] (0,0) -- (140:3.6) node[pos=0.75,above right] {$2s$};
  \node at (295:2.75) {$A_s$};
  \foreach \p in {(0.45,0.3),(-0.6,0.55),(0.2,-0.75),(0.95,-0.25),(-0.55,-0.2),
                  (3.95,-0.55),(-3.25,2.35),(1.2,-3.9)}
    \fill \p circle (0.04);
  \foreach \p in {(1.82,0.86),(3.05,1.62),(2.05,1.15),(-2.18,-1.02),(-2.62,-1.52),(-3.1,-1.55)}
    \fill \p circle (0.04);
  \coordinate (c) at (25:2.85);
  \coordinate (I) at (7.0,1.0);
  \draw[thick] (c) circle (0.4);
  \draw[thick] (I) circle (1.6);
  \draw[gray] ($(c)+(0,0.4)$) -- ($(I)+(0,1.6)$);
  \draw[gray] ($(c)+(0,-0.4)$) -- ($(I)+(0,-1.6)$);
  \foreach \x/\y in {-0.30/-0.08,-0.18/0.24,0.17/0.30,0.30/-0.18,-0.08/-0.30,0.28/0.10,
                     0/0,0.06/0.05,0.02/-0.06,0.09/-0.02,-0.05/0.06,0.04/0.11,-0.06/-0.03}
    {\fill ($(c)+(\x,\y)$) circle (0.025);
     \fill ($(I)+4*(\x,\y)$) circle (0.05);}
  \draw[densely dotted,thick] ($(I)+4*(0.02,0.02)$) circle (0.6);
  \node[above] at ($(I)+(0,1.6)$) {$Y=A_s(X')\cap B(v,s/16)$};
  \draw[<-] ($(I)+4*(0.02,0.02)+(-35:0.6)$) -- ($(I)+(1.6,-1.6)$)
    node[below,align=center] {$\bar B(x^*,\rho^*)$,\\ whose points form $G^*$};
\end{tikzpicture}
\caption{The three steps of the proof of Proposition~\ref{prop:dense-ball}, in
the plane; the small ball is drawn larger than to scale. Step~1 chooses an annulus $s\le\|x\|<2s$ holding
many points of $X'$. As no group of $X'$ has its affine hull far from the
origin, these points lie in a thin cone around a subspace $V$
(Lemma~\ref{lem:thin-cone}), which is covered by few balls of radius $s/16$
(Lemma~\ref{lem:covering}); Step~2 takes the points $Y$ of one of them that
holds many, shown magnified on the right. Step~3 takes the ball
$\bar B(x^*,\rho^*)$ that realises the line excess of $Y$; its points form the
cluster $G^*$.}
\label{fig:dense-ball}
\end{figure}

We look for $G$ in an annulus $A_s(X'):=\{x\in X':s\le\|x\|<2s\}$, where
$r(G)\ge s$: Step~1 chooses the scale $s$, Step~2 finds a small ball holding
many points of $A_s(X')$, and Step~3 takes the densest ball inside it (Figure~\ref{fig:dense-ball}).

Throughout, $\tau:=1/(32\sqrt2)$, the largest value allowed in
Corollary~\ref{cor:small-ball}. Since no group of $X'$ has its affine hull far from the origin, the singletons $\{y\}$, for which $\alpha(\{y\})=\|y\|$, show
that every $y\in X'$ has $\|y\|<\frac32e^{-10}|X'|\delta$, so we only consider scales
$0<s<\frac32e^{-10}|X'|\delta$. For such $s$, let $q(s)$ be the least integer
$q\ge1$ with
\[
  \tfrac32\,e^{-10q}\,|X'|\delta\ \le\ s\,(\tau/2)^{q-1}:
\]
since no group of $X'$ has its affine hull far from the origin, $q(s)$ is the
least $q$ for which the points of $X'$ of norm at least $s$ satisfy the
hypothesis of Lemma~\ref{lem:thin-cone}. Put
\[
  \psi(s):=\max\Big(1.37,\ \frac2{17.23}\log\Big(\frac{|X'|\delta}{s}\Big)\Big),\qquad
  \bar\Phi(s):=\psi(s)\big(57+9.36\log(\psi(s))\big),
\]
so that $\psi(s)$ is the value of $\psi(G)$ in~\eqref{eq:nu-G} when $r(G)=s$,
and $\bar\Phi(s)$ is the line excess beyond which the densest ball
gives~\eqref{eq:dense} (Step~3 and Lemma~\ref{lem:threshold}). Finally,
\[
  T(s):=\Big(1+\frac2\tau\Big)^{q(s)-1}\,\frac38\,\bar\Phi(s)\,\frac s\delta
\]
is the number of balls of radius $s/16$ that cover the thin cone
(Lemma~\ref{lem:covering}) times the number of points that one of them must
hold for its line excess to be at least $\bar\Phi(s)$ (Step~2 and
Lemma~\ref{lem:line-excess}).

\begin{proof}[Proof of Proposition~\ref{prop:dense-ball}]
\emph{Step 1 (a scale).} A point $y\in X'$ lies in $A_s(X')$ exactly when
$\|y\|/2<s\le\|y\|$, a set of $s$ of measure $\log(2)$ for $ds/s$, contained in
$(0,\frac32e^{-10}|X'|\delta)$. By Lemma~\ref{lem:integral},
\[
  \int_0^{\frac32e^{-10}|X'|\delta}|A_s(X')|\,\frac{ds}s=|X'|\log(2)
  >0.57\,|X'|\ge\int_0^{\frac32e^{-10}|X'|\delta}T(s)\,\frac{ds}s ,
\]
so some $s$ has $|A_s(X')|\ge T(s)$; fix it, and write $q$, $\psi$, $\bar\Phi$
for $q(s)$, $\psi(s)$, $\bar\Phi(s)$.

\emph{Step 2 (a small ball).} For $G\subset A_s(X')$ with $|G|=q$, since $G$
does not have its affine hull far from the origin, the definition of $q$ gives
$\alpha(G)<\frac32e^{-10q}|X'|\delta\le s(\tau/2)^{q-1}$. So
Corollary~\ref{cor:small-ball} applies with $U=A_s(X')$: some ball $B(v,s/16)$
contains a fraction at least $(1+2/\tau)^{-(q-1)}$ of the points of $A_s(X')$.
Let $Y$ be the set of these points. As $|A_s(X')|\ge T(s)$ (Step~1), and the
factor $(1+2/\tau)^{q-1}$ in $T(s)$ cancels this fraction,
\[
  |Y|\ \ge\ \Big(1+\frac2\tau\Big)^{-(q-1)}T(s)\ =\ \frac38\,\bar\Phi\,\frac s\delta .
\]
Every point of $Y$ lies in $A_s(X')$, so $r(Y)\ge s$. These points also have
norm at least $\delta$, as $\{0\}\cup X$ is $\delta$-separated, and less than
$2s$, so $s>\delta/2$ and the display gives $|Y|>3\bar\Phi/16>2$, as
$\bar\Phi\ge57\cdot1.37$. Moreover $Y$ lies in an open ball of radius $s/16$, so
$D(Y)<s/8\le r(Y)/8$. Hence $Y$ is a cluster, and by
Lemma~\ref{lem:line-excess}-\eqref{item:excess:diam},
$\Phi(Y)\ge\delta|Y|/(3D(Y))>8\delta|Y|/(3s)\ge\bar\Phi$.

\emph{Step 3 (the densest ball).} Let $(x^*,\rho^*)$ attain the maximum defining $\Phi(Y)$ (Lemma~\ref{lem:line-excess}-\eqref{item:excess:attained}), and
$G^*:=Y\cap\bar B(x^*,\rho^*)$. Then $|G^*|=\Phi(Y)(1+2\rho^*/\delta)\ge\bar\Phi>2$.
$G^*$ is a cluster, since $r(G^*)\ge r(Y)>8D(Y)\ge8D(G^*)$, and $r(G^*)\ge r(Y)\ge s$ gives
$\psi(G^*)\le\psi$. By Lemma~\ref{lem:line-excess}-\eqref{item:excess:monotone}, $\Phi(G^*)\le\Phi(Y)$, and $D(G^*)\le2\rho^*$.
Hence
\[
  \frac{\psi(G^*)}2\,\Omega(G^*)
  \le\psi\,\frac{\rho^*}\delta\big(9.36\log(\Phi(Y))+45\big)
  \le2\Phi(Y)\,\frac{\rho^*}\delta
  <\Phi(Y)\Big(1+\frac{2\rho^*}\delta\Big)=|G^*|,
\]
the second inequality by Lemma~\ref{lem:threshold}, since
$\Phi(Y)\ge\bar\Phi$. So $G^*$ is a cluster
with
\eqref{eq:dense}.
\end{proof}

\subsubsection{Auxiliary lemmas}
\label{app:dense-aux}

\begin{lemma}[Line excess]\label{lem:line-excess}
Let $G\subset\R^d$ be finite, nonempty and $\delta$-separated, and recall that $\Phi(G)=\max_{x\in G,\ \rho\ge0}\ \frac{|G\cap\bar B(x,\rho)|}{1+2\rho/\delta}$.
\begin{enumerate}
\item\label{item:excess:attained} The maximum in the definition of $\Phi$ is attained.
\item\label{item:excess:monotone} $\Phi(G')\le\Phi(G)$ for every nonempty $G'\subset G$.
\item\label{item:excess:diam} If $|G|\ge2$, then $\Phi(G)\ge|G|/(1+2D(G)/\delta)\ge\delta|G|/(3D(G))$.
\end{enumerate}
\end{lemma}

\begin{proof}
\eqref{item:excess:attained} For fixed $x$, $\rho\mapsto|G\cap\bar B(x,\rho)|$ is a right-continuous step function, so the ratio in the definition of $\Phi$ decreases between jumps and is largest at some $\rho\in\{0\}\cup\{\|y-x\|:y\in G\}$; there are finitely many such pairs $(x,\rho)$.
\eqref{item:excess:monotone} For $x\in G'$ and $\rho\ge0$, $|G'\cap\bar B(x,\rho)|\le|G\cap\bar B(x,\rho)|$, and $x\in G$.
\eqref{item:excess:diam} For $x\in G$, $\bar B(x,D(G))\supset G$, which gives the first inequality; the second holds because $D(G)\ge\delta$, so that $1+2D(G)/\delta\le3D(G)/\delta$.
\end{proof}

\begin{lemma}[Threshold]\label{lem:threshold}
Let $\psi>0$. Every $\Phi\ge\psi(57+9.36\log(\psi))$ satisfies
$\Phi\ge\frac\psi2(9.36\log(\Phi)+45)$.
\end{lemma}

\begin{proof}
Since $\log(y)\le y-1$ for $y>0$, taking $y=\Phi/(9.36\psi)$ gives
$\frac{9.36\psi}2\log(\Phi)\le\frac{9.36\psi}2\log(9.36\psi/e)+\frac\Phi2$.
Adding $\frac{45\psi}2$, and using $9.36(\log(9.36)-1)+45\le56.58$,
\[
  \frac\psi2(9.36\log(\Phi)+45)\ \le\ \frac\Phi2+\frac\psi2\Big(9.36\log\Big(\frac{9.36\psi}{e}\Big)+45\Big)
  \ \le\ \frac\Phi2+\frac\psi2\,(57+9.36\log(\psi))\ \le\ \Phi .
\]
\end{proof}

\begin{lemma}[The integral]\label{lem:integral}
With $q(s)$ and $T(s)$ as in Section~\ref{app:proof-dense-ball},
\[
  \int_0^{\frac32e^{-10}|X'|\delta}T(s)\,\frac{ds}s\ \le\ 0.57\,|X'| .
\]
\end{lemma}

\begin{proof}
Put $t:=\log(|X'|\delta/s)$, so that $s/\delta=|X'|e^{-t}$ and the range
becomes $t>t_0:=10-\log(3/2)$. Put $b:=1+2/\tau$ and
$c:=10-\log(2/\tau)$. Taking logarithms, the inequality defining $q(s)$ reads
$t\le t_0+(q-1)c$, so $q(s)=j+1$ on the interval
$I_j:=(t_0+(j-1)c,\,t_0+jc]$, $j\ge1$. On $I_j$, $\psi(s)\le\psi_j:=2(t_0+jc)/17.23$,
since $\psi_1\ge1.37$, and $\int_{I_j}e^{-t}\,dt\le e^{-t_0-(j-1)c}$. As
$\bar\Phi(s)=g(\psi(s))$ with $g(\psi):=\psi(57+9.36\log(\psi))$ nondecreasing,
\[
  \int_0^{\frac32e^{-10}|X'|\delta}T(s)\,\frac{ds}s
  =\frac38|X'|\int_{t_0}^\infty e^{-t}b^{q(s)-1}\,\bar\Phi(s)\,dt
  \le\frac38\,b e^{-t_0}\,|X'|\sum_{j\ge1}\lambda^{j-1}g(\psi_j),
\]
where $\lambda:=be^{-c}$. The $\psi_j$ form an arithmetic progression and the logarithmic derivative of
$g$, $\frac1\psi+\frac{9.36}{\psi(57+9.36\log(\psi))}$, decreases, so
$g(\psi_{j+1})\le\rho\,g(\psi_j)$ with $\rho:=g(\psi_2)/g(\psi_1)$. Hence the
sum is at most $g(\psi_1)/(1-\lambda\rho)$, and
\[
  \int_0^{\frac32e^{-10}|X'|\delta}T(s)\,\frac{ds}s\ \le\
  \frac38\,\frac{b e^{-t_0}\,g(\psi_1)}{1-\lambda\rho}\,|X'| .
\]
Finally $b=1+64\sqrt2\le91.51$, $e^{-t_0}=\frac32e^{-10}\le6.811\cdot10^{-5}$,
$\lambda=(1+64\sqrt2)\,64\sqrt2\,e^{-10}\le0.3761$, $g(\psi_1)\le109.1$ and
$\rho\le1.428$, so the right-hand side is at most $0.57\,|X'|$.
\end{proof}

\subsection{Sharpness}
\label{app:sharpness}

This section is not part of the proof of Theorem~\ref{thm:A}. It treats points on a line, where the theorem is elementary, and shows that its bound cannot be improved beyond a factor $e^{O(|X|)}$. We use the notation of Section~\ref{app:setting}.

One affine factor per point,
\[
  P_0:=\prod_{x\in X}\Big(1-\frac{\langle\cdot,x\rangle}{\|x\|^2}\Big),
\]
kills $X$, and $\|P_0\|_{\ell_1}\le\prod_{x\in X}(1+1/\|x\|)$ by
Lemma~\ref{lem:norms1}-\eqref{item:norms1:prod} and~\eqref{item:norms1:affine}. Suppose that $X$ lies on a line through the
origin. On each of the two half-lines from $0$, the $j$-th closest point of
$X$ is at distance at least $j\delta$, since $\{0\}\cup X$ is
$\delta$-separated; so the $i$-th closest point of $X$ to the origin is at
distance at least $\lceil i/2\rceil\delta$. As $\|x\|\le\frac12$, $1+1/\|x\|\le2/\|x\|$, so
\[
  \|P_0\|_{\ell_1}\ \le\ \prod_{i=1}^{k-1}\frac2{\lceil i/2\rceil\,\delta}
  \ \le\ \frac{4^{k-1}}{(k-1)!\,\delta^{k-1}},
\]
because $\prod_{i=1}^{k-1}\lceil i/2\rceil=\lfloor\frac{k-1}2\rfloor!\,\lceil\frac{k-1}2\rceil!\ge(k-1)!/2^{k-1}$.
This is \eqref{eq:main-bound} with $2\log(4)$ in place of $20$.

Conversely, the bound of Theorem~\ref{thm:A} cannot be improved beyond
a factor $e^{O(k)}$. Let $X=\{\delta e,2\delta e,\dots,(k-1)\delta e\}$ with
$\|e\|=1$ and $(k-1)\delta\le\frac12$, so that $X$ satisfies the assumptions of Theorem~\ref{thm:A}, and let $Q$ kill $X$. Then $t\mapsto Q(te)$ has degree at most
$k-1$, equals $1$ at $0$ and vanishes at $\delta,\dots,(k-1)\delta$, so it is
$\prod_{i<k}(1-t/(i\delta))$. Its leading coefficient,
$\pm1/((k-1)!\,\delta^{k-1})$, equals $\langle A_{k-1},e^{\otimes(k-1)}\rangle_{\mathrm F}$,
where $A_{k-1}$ is the tensor of the degree-$(k-1)$ part of $Q$, so
$\|Q\|\ge1/((k-1)!\,\delta^{k-1})$.


%% file: appendix-subspace.tex

\section{Estimating the subspace}
\label{sec:proof-subspace}

We use the notation of Section~\ref{sec:high-dimension-dk}, and put $\bar\theta=\sum_{j=1}^kp_j\theta_j$, so that $C_\mu=\sum_{j=1}^kp_j(\theta_j-\bar\theta)(\theta_j-\bar\theta)^\top$, of rank at most $k-1\le K-1$. In these lemmas $\pmin$ and $\Delta$ are any lower bounds on the weights and on the separation of $\mu$. Lemma~\ref{lem:projsep} shows that losing directions of small variance preserves the separation; Lemma~\ref{lem:subspace} shows that $W$ loses only such directions.

The two-step scheme and the control of the projection without a spectral gap are those of~\cite[Lemmas~3.5 and~3.6]{DWY+23}, where the atoms lie in a ball of given radius. Two changes remove the dependence on the location and on the radius of the atoms, which the class $\mathcal M(K,\pmin,\Delta)$ does not bound. First, $\hat C$ is built from differences of pairs of observations, so it estimates the centred covariance $C_\mu$ and is invariant under translations, whereas~\cite{DWY+23} uses the uncentred second-moment matrix. Second, the part of $\hat C$ due to the atoms is only compared with $C_\mu$ up to a factor $2$: this is a multiplicative bound, which holds whatever the size of the atoms, whereas an additive concentration bound would involve their radius.

\begin{lemma}[Separation after projection]\label{lem:projsep}
Let $W$ be a subspace with $\inner{C_\mu u}u\le\pmin\Delta^2/32$ for every unit $u\perp W$, and $\Pi_W$ the orthogonal projection onto $W$. Then $\|\Pi_W(\theta_i-\theta_j)\|\ge\sqrt{7/8}\,\|\theta_i-\theta_j\|$ for all $i\ne j$. In particular the points $\Pi_W\theta_j$ are distinct and $\sqrt{7/8}\,\Delta$-separated.
\end{lemma}

\begin{proof}
Let $v=\theta_i-\theta_j$ and $w=v-\Pi_Wv$; assume $w\ne0$ and put $u=w/\|w\|\perp W$. Then $\inner{\theta_i-\bar\theta}u-\inner{\theta_j-\bar\theta}u=\inner vu=\|w\|$, so one of the two terms has absolute value at least $\|w\|/2$, and $\inner{C_\mu u}u\ge\pmin\|w\|^2/4$. Hence $\|w\|^2\le\Delta^2/8\le\|v\|^2/8$, and $\|\Pi_Wv\|^2=\|v\|^2-\|w\|^2\ge\frac78\|v\|^2$.
\end{proof}

\begin{lemma}[Estimating the subspace]\label{lem:subspace}
Let $\mu$ have $k$ atoms and weights at least $\pmin$. Let $\alpha\in(0,1)$, $n'=m/2$ and $\rho_\alpha=\big(\sqrt d+\sqrt{2\log(12/\alpha)}\big)/\sqrt{n'}$. If $n'\ge8\log(6k^2/\alpha)/\pmin^2$ and $\rho_\alpha\le1$, then, with probability at least $1-\alpha/2$:
\begin{enumerate}
\item\label{item:subspace:rank} at most $k-1$ eigenvalues of $\hat C$ are larger than $3\rho_\alpha$;
\item\label{item:subspace:quad} $\inner{C_\mu u}u\le56\rho_\alpha$ for every unit vector $u$ such that $\inner{\hat Cu}u\le3\rho_\alpha$.
\end{enumerate}
\end{lemma}

\begin{proof}
Write $U_s=A_s+Z'_s$ with $A_s=(\vartheta_{2s-1}-\vartheta_{2s})/\sqrt2$ and $Z'_s=(Z_{2s-1}-Z_{2s})/\sqrt2\sim N(0,I_d)$, and let $R$ be the range of $C_\mu$, of dimension $r\le k-1$; the $A_s$ lie in $R$. With
\[
S_A=\frac1{n'}\sum_{s\le n'}A_sA_s^\top,\qquad S_Z=\frac1{n'}\sum_{s\le n'}Z'_sZ_s'^\top,\qquad T=\frac1{n'}\sum_{s\le n'}Z'_sA_s^\top,
\]
we have $\hat C=S_A+T+T^\top+S_Z-I$.

\emph{Atoms.} Let $n_{ij}$ be the number of $s\le n'$ with $(\vartheta_{2s-1},\vartheta_{2s})=(\theta_i,\theta_j)$. Since $C_\mu=\frac12\sum_{i\ne j}p_ip_j(\theta_i-\theta_j)(\theta_i-\theta_j)^\top$ and $S_A=\frac1{2n'}\sum_{i\ne j}n_{ij}(\theta_i-\theta_j)(\theta_i-\theta_j)^\top$, the event $E_1=\{n_{ij}\ge n'p_ip_j/2\text{ for all }i\ne j\}$ implies $S_A\succeq\frac12C_\mu$. As $n_{ij}$ is binomial with mean $n'p_ip_j\ge n'\pmin^2$, the multiplicative Chernoff bound $\mathbb P(X\le\E X/2)\le e^{-\E X/8}$ and a union bound over at most $k^2$ pairs give $\mathbb P(E_1^c)\le k^2e^{-n'\pmin^2/8}\le\alpha/6$.

\emph{Noise.} Let $t=\sqrt{2\log(12/\alpha)}$. The $n'\times d$ matrix with rows $Z_s'^\top$ has i.i.d.\ $N(0,1)$ entries, so its singular values lie in $[\sqrt{n'}-\sqrt d-t,\sqrt{n'}+\sqrt d+t]$ with probability at least $1-\alpha/6$ \cite[Corollary~5.35]{Ver12}. On this event $E_2$, as $(\sqrt d+t)/\sqrt{n'}=\rho_\alpha$, the eigenvalues of $S_Z$ lie in $[(1-\rho_\alpha)^2,(1+\rho_\alpha)^2]$, so $\eta:=\|S_Z-I\|\le2\rho_\alpha+\rho_\alpha^2\le3\rho_\alpha$, using the assumption $\rho_\alpha\le1$.

\emph{Cross term.} On $E_1$, $S_A$ is invertible on $R$. Condition on the $\vartheta$'s, put $b_s=S_A^{-1/2}A_s/\sqrt{n'}\in R$, so that $\sum_sb_sb_s^\top=I_R$, and $H\coloneqq\sum_sZ'_sb_s^\top$. In an orthonormal basis $(f_l)_{l\le r}$ of $R$, the columns of $H$ are $\sum_sZ'_s\inner{b_s}{f_l}$, and the vectors $(\inner{b_s}{f_l})_{s\le n'}$, $l\le r$, are orthonormal in $\R^{n'}$ because $\sum_sb_sb_s^\top=I_R$. So, conditionally on the $\vartheta$'s, $H$ is a $d\times r$ matrix with i.i.d.\ $N(0,1)$ entries, and $\|H\|\le\sqrt d+\sqrt r+t$ with probability at least $1-\alpha/6$ \cite[Corollary~5.35]{Ver12}. On this event $E_3$, since $r\le d$, $\gamma:=\|H\|/\sqrt{n'}\le(2\sqrt d+t)/\sqrt{n'}\le2\rho_\alpha$. As $A_s=\sqrt{n'}S_A^{1/2}b_s$, we have $T=HS_A^{1/2}/\sqrt{n'}$, so for every unit $u$, $|\inner{Tu}u|\le\gamma\|S_A^{1/2}u\|=\gamma\inner{S_Au}u^{1/2}$.

\emph{Conclusion.} The event $E_1\cap E_2\cap E_3$ has probability at least $1-\alpha/2$, and on it, for every unit $u$, using $2\gamma x^{1/2}\le x/2+2\gamma^2$,
\[
\inner{\hat Cu}u\ \ge\ \inner{S_Au}u-2\gamma\inner{S_Au}u^{1/2}-\eta\ \ge\ \tfrac12\inner{S_Au}u-2\gamma^2-\eta\ \ge\ \tfrac14\inner{C_\mu u}u-2\gamma^2-\eta .
\]
For a unit $u\perp R$, $\inner{\hat Cu}u=\inner{(S_Z-I)u}u\le\eta\le3\rho_\alpha$. Recall that $\lambda_k(\hat C)=\sup_{\dim(V)=k}\inf_{u\in V,\|u\|=1}\inner{\hat Cu}u$ (Section~\ref{sec:toeplitz-spectrum}). If $d\ge k$, every subspace $V$ of dimension $k$ contains a unit $u\perp R$, as $\dim(R)\le k-1$, and $\inner{\hat Cu}u\le3\rho_\alpha$ for it; so $\lambda_k(\hat C)\le3\rho_\alpha$, which is~\eqref{item:subspace:rank}. There is nothing to prove if $d<k$. For~\eqref{item:subspace:quad}, if $\inner{\hat Cu}u\le3\rho_\alpha$, the display gives $\inner{C_\mu u}u\le4(3\rho_\alpha+2\gamma^2+\eta)\le4(6\rho_\alpha+8\rho_\alpha^2)\le56\rho_\alpha$.
\end{proof}


%% file: appendix-estimator.tex

\section{Proofs for the estimator}
\label{sec:proof-estimator}

\subsection{The empirical operator and the estimator}
\label{sec:proof-empirical}

This section proves Propositions~\ref{prop:empirical-toeplitz} and~\ref{prop:order}.

\begin{proof}[Proof of Proposition~\ref{prop:empirical-toeplitz}]
$\widehat\TOEPLITZ_\mu=\frac1n\sum_s\Xi_s$, where $(\Xi_sf)(x)=\int e^{\|x-y\|^2/2}e^{i\inner{Y_s}{x-y}}f(y)\dd\nu(y)$, so $\|\Xi_s\|_{\mathrm{HS}}^2=A_\nu$ deterministically. Since $\E e^{i\inner tY}=\varphi_\mu(t)e^{-\|t\|^2/2}$, $\E \Xi_s=\TOEPLITZ_\mu$, and $\|\Xi_s-\TOEPLITZ_\mu\|_{\mathrm{HS}}\le2\sqrt{A_\nu}$, because $\|\TOEPLITZ_\mu\|_{\mathrm{HS}}\le\nu(\R^d)\le\sqrt{A_\nu}$. Pinelis' inequality for bounded independent centred sums in a Hilbert space~\cite[Theorem~3.5]{Pinelis94} (see also~\cite[Example~6.3]{BLM13}, with a worse constant) gives $\mathbb P(\|\widehat\TOEPLITZ_\mu-\TOEPLITZ_\mu\|_{\mathrm{HS}}\ge\varepsilon)\le2e^{-n\varepsilon^2/(8A_\nu)}$. For the Gaussian design, $x-y\sim N(0,2\sigma^2I_d)$ under $\nu\otimes\nu$, so $A_\nu=(1-4\sigma^2)^{-d/2}$ if $4\sigma^2<1$, and $A_\nu=\infty$ otherwise.
\end{proof}

\begin{proof}[Proof of Proposition~\ref{prop:order}]
Let $E=\widehat\TOEPLITZ_\mu-\TOEPLITZ_\mu$; by Weyl's inequality $|\lambda_l(\widehat\TOEPLITZ_\mu)-\lambda_l(\TOEPLITZ_\mu)|\le\|E\|_{\mathrm{HS}}$ for all $l$. If $\hat k_\tau>k$, then $\lambda_{k+1}(\widehat\TOEPLITZ_\mu)>\tau$ and $\lambda_{k+1}(\TOEPLITZ_\mu)=0$, so $\|E\|_{\mathrm{HS}}>\tau$. If $\hat k_\tau<k$, then $\lambda_k(\widehat\TOEPLITZ_\mu)\le\tau$, so $\|E\|_{\mathrm{HS}}\ge\lambda_k(\TOEPLITZ_\mu)-\tau$. Proposition~\ref{prop:empirical-toeplitz} gives the two inequalities, the second one being trivial when $\lambda_k(\TOEPLITZ_\mu)\le\tau$. If $\mu\in\mathcal M(K,\pmin,\Delta)$, then $\lambda_k(\TOEPLITZ_\mu)\ge\lambda_*$ by Theorem~\ref{thm:spectrum-toeplitz} with $\sigma^2=\frac18$, whose bound is nonincreasing in $k\le K$: the derivative of its logarithm in $k$ is $-2/k-26+2\log(\Delta\sqrt{k/8})+(k-1)/k<0$ (for $k=1$, $\lambda_1(\TOEPLITZ_\mu)=1\ge\lambda_*$). The last claim follows with $\tau=\lambda_*/2$.

This uses the Gaussian design only through Proposition~\ref{prop:empirical-toeplitz}. So the two inequalities hold for every design with $A_\nu<\infty$, and the first one as soon as $\TOEPLITZ_\mu$ has rank at most $k$.
\end{proof}

\subsection{Optimal rates in every dimension}
\label{sec:proof-highdim}

We use the notation of Section~\ref{sec:high-dimension-dk} and of Appendix~\ref{sec:proof-subspace}, and put
\[
\lambda_{*,k}'=\frac{\pmin}{k^2}e^{-26k}\big(\sqrt{7k/64}\,\Delta\big)^{2(k-1)},
\]
the bound of Theorem~\ref{thm:spectrum-toeplitz} for $\sigma^2=\frac18$ and the separation $\sqrt{7/8}\,\Delta$; it is nonincreasing in $k\le K$, so $\lambda_{*,k}'\ge\lambda_*'$. Theorem~\ref{thm:rates} follows from bounds for every threshold.

Write $Y_{1:m}=(Y_1,\dots,Y_m)$ for the first half of the sample. Both estimators of Sections~\ref{sec:high-dimension-dk} and~\ref{sec:sample} project the second half on a subspace computed from the first half; the following lemma describes the projected sample.

\begin{lemma}[Projected sample]\label{lem:projected-sample}
Let $B$ be a $\sigma(Y_{1:m})$-measurable random matrix with $d$ rows and orthonormal columns, and $W$ the span of its columns. Conditionally on $\sigma(Y_{1:m})$, the $B^\top Y_{m+s}$, $s\le m$, are i.i.d.\ from the model of Section~\ref{sec:empirical}, with mixing measure $\mu_W=\sum_{j=1}^kp_j\delta_{B^\top\theta_j}$.
\end{lemma}

\begin{proof}
The $Y_{m+s}$ are independent of $Y_{1:m}$, and $B^\top Y_{m+s}=B^\top\vartheta_{m+s}+B^\top Z_{m+s}$, where, conditionally on $\sigma(Y_{1:m})$, $B^\top Z_{m+s}\sim N(0,I_D)$ is independent of $\vartheta_{m+s}$, because $B^\top B=I_D$.
\end{proof}

Recall that $\hat k_\tau$ is the estimator of Section~\ref{sec:empirical}, with threshold $\tau$ and design $N(0,\frac18I_D)$, applied to the projected sample $V_1,\dots,V_m$.

\begin{proposition}\label{prop:highdim-tau}
Let $K\ge2$ and $C_1=1792$, so that $C_0=16C_1^2$. For every $\mu\in\mathcal M(K,\pmin,\Delta)$ with $k$ atoms and every $\tau>0$,
\begin{align*}
\mathbb P_\mu(\hat k_\tau>k)&\le2e^{-m\tau^2/2^{(K+5)/2}}&&\text{for every }m,\\
\mathbb P_\mu(\hat k_\tau<k)&\le2e^{-m(\lambda_{*,k}'-\tau)_+^2/2^{(K+5)/2}}+12e^{-m\pmin^2\Delta^4/(16C_1^2)}&&\text{as soon as}\quad m\ge\frac{8C_1^2\,d}{\pmin^2\Delta^4}.
\end{align*}
If $d\le K-1$, the last term vanishes and the second bound holds for every $m$.
\end{proposition}

\begin{proof}
Let $\mu\in\mathcal M(K,\pmin,\Delta)$. The matrix $B$ of Section~\ref{sec:high-dimension-dk} can be chosen $\sigma(Y_{1:m})$-measurable, so by Lemma~\ref{lem:projected-sample}, conditionally on $\sigma(Y_{1:m})$, the $V_s$ are i.i.d.\ from the model of Section~\ref{sec:empirical} in dimension $D$, with mixing measure $\mu_W$. With the design $N(0,\frac18I_D)$, the estimator uses $A_\nu=2^{D/2}$.

\emph{Overestimation.} As $K(\mu_W)\le k$, Proposition~\ref{prop:order} applied to $\mu_W$ gives $\mathbb P(\hat k_\tau>k\mid\sigma(Y_{1:m}))\le\mathbb P(\hat k_\tau>K(\mu_W)\mid\sigma(Y_{1:m}))\le2e^{-m\tau^2/(8A_\nu)}$, and taking expectations gives the same bound for $\mathbb P_\mu(\hat k_\tau>k)$. As $8A_\nu\le2^{(K+5)/2}$, this is the first bound; the same remark applies below.

\emph{Underestimation.} Let $E$ be the event that $\inner{C_\mu u}u\le\pmin\Delta^2/32$ for every unit $u\perp W$; then $E\in\sigma(Y_{1:m})$, and $E$ always holds if $d\le K-1$, where $W=\R^d$. On $E$, by Lemma~\ref{lem:projsep}, the atoms of $\mu_W$ are distinct and $\sqrt{7/8}\,\Delta$-separated, as $\|B^\top v\|=\|\Pi_Wv\|$, so $\mu_W$ has the same $k$ and weights as $\mu$ and lies in $\mathcal M(K,\pmin,\sqrt{7/8}\,\Delta)$. By Theorem~\ref{thm:spectrum-toeplitz}, $\lambda_k(\TOEPLITZ_{\mu_W})\ge\lambda_{*,k}'$, and Proposition~\ref{prop:order} applied to $\mu_W$ gives $\mathbb P(\hat k_\tau<k\mid\sigma(Y_{1:m}))\le2e^{-m(\lambda_{*,k}'-\tau)_+^2/(8A_\nu)}$ on $E$. Hence
\[
\mathbb P_\mu(\hat k_\tau<k)\le2e^{-m(\lambda_{*,k}'-\tau)_+^2/(8A_\nu)}+\mathbb P(E^c) .
\]

\emph{The event $E$.} Let $d\ge K$; otherwise $\mathbb P(E^c)=0$. Assume that $m\ge8C_1^2d/(\pmin^2\Delta^4)$. We claim that $\mathbb P(E^c)\le12e^{-m\beta}$, where $\beta\coloneqq\pmin^2\Delta^4/(16C_1^2)$. There is nothing to prove if $12e^{-m\beta}\ge1$. Otherwise we apply Lemma~\ref{lem:subspace} with $\alpha=12e^{-m\beta}$ and $n'=m/2$. First, $2\log(12/\alpha)=2m\beta=n'\pmin^2\Delta^4/(4C_1^2)$, and $d\le n'\pmin^2\Delta^4/(4C_1^2)$ by the assumption on $m$, so $\rho_\alpha\le\pmin\Delta^2/C_1$. Second, $\log(6K^2/\alpha)\le2\log(K)+m\beta$ and $8m\beta/\pmin^2=m\Delta^4/(2C_1^2)\le m/4$, so the first condition of the lemma holds as soon as $m\ge64\log(K)/\pmin^2$; this follows from the assumption on $m$, because $d\ge K$ and $\Delta\le1$. On the event of the lemma, at most $k-1\le K-1$ eigenvalues of $\hat C$ are larger than $3\rho_\alpha$, so every unit $u\perp W$ satisfies $\inner{\hat Cu}u\le\lambda_K(\hat C)\le3\rho_\alpha$, hence $\inner{C_\mu u}u\le56\rho_\alpha\le\pmin\Delta^2/32$. So $\mathbb P(E^c)\le\alpha/2$.
\end{proof}

\begin{proof}[Proof of Theorem~\ref{thm:rates}]
Let $\Delta'=\sqrt{7/8}\,\Delta$ and $c_1=e^{-30}$. As $D\le K-1$, $A_\nu=2^{D/2}\le2^{K/2}$, and $\lambda_*'^{-2}=\pmin^{-2}K^4e^{52K}8^{2(K-1)}(\Delta'\sqrt K)^{-4(K-1)}$. Hence
\[
\frac{32A_\nu}{\lambda_*'^2}\ \le\ \frac{32\cdot2^{K/2}K^4e^{52K}2^{6K}}{\pmin^2}\big(\Delta'\sqrt K\big)^{-4(K-1)}\ \le\ \frac{e^{60K}}{\pmin^2}\big(\Delta'\sqrt K\big)^{-4(K-1)},
\]
using $32\le2^{5K/2}$ for $K\ge2$, $K^4\le e^{4K/e}$ and $52+9\log(2)+4/e\le60$. Since $e^{60K}\le e^{120(K-1)}=c_1^{-(4K-4)}$ and $\sqrt{7/8}\ge\frac78$,
\[
\frac{\lambda_*'^2}{32A_\nu}\ \ge\ \pmin^2\big(c_1\sqrt K\Delta'\big)^{4K-4}\ \ge\ \pmin^2\big(\tfrac78c_1\sqrt K\Delta\big)^{4K-4}=:r .
\]
Apply Proposition~\ref{prop:highdim-tau}, with halves of size $m=n/2$, and $\tau=\lambda_*'/2$. The overestimation probability is at most $2e^{-mr}$, and so is the first term of the underestimation bound, since $\lambda_{*,k}'\ge\lambda_*'$ gives $(\lambda_{*,k}'-\tau)^2\ge\lambda_*'^2/4$. If $d\le K-1$, the last term of Proposition~\ref{prop:highdim-tau} vanishes, which gives $2$ in place of $14$. Otherwise, with $\beta\coloneqq\pmin^2\Delta^4/(16C_1^2)$, we have $\beta\ge4r$, so that $12e^{-m\beta}\le12e^{-mr}$. Indeed, as $\sqrt K\Delta\le1$ and $K\ge2$, $r\le\pmin^2c_1^{4K-4}(\sqrt K\Delta)^4=\pmin^2\Delta^4K^2c_1^{4K-4}$, and $K^2c_1^{4K-4}=K^2e^{-120(K-1)}\le4e^{-120}\le1/(64C_1^2)$. The condition $m\ge8C_1^2d/(\pmin^2\Delta^4)$ of Proposition~\ref{prop:highdim-tau} is $n\ge C_0d/(\pmin^2\Delta^4)$. Finally, $mr\ge n\,\pmin^2(c\sqrt K\Delta)^{4K-4}$ with $c=e^{-31}$, since $(\frac78c_1/c)^{4K-4}=(7e/8)^{4K-4}\ge(7e/8)^4\ge2$.
\end{proof}

\begin{proof}[Proof of Theorem~\ref{thm:level}]
The matrix $B$ of Section~\ref{sec:sample} can be chosen $\sigma(Y_{1:m})$-measurable, so by Lemma~\ref{lem:projected-sample}, conditionally on $\sigma(Y_{1:m})$, the $V_s$ are i.i.d.\ from the model of Section~\ref{sec:empirical} in dimension $D$, with mixing measure $\mu_W$. With the design $N(0,\frac18I_D)$, the estimator uses $A_\nu=2^{D/2}$, so that $2e^{-m\varepsilon_m(\alpha)^2/(8A_\nu)}=\alpha$.

\eqref{item:level:over} As $K(\mu_W)\le k$, Proposition~\ref{prop:order} applied to $\mu_W$ gives $\mathbb P(\hat k>k\mid\sigma(Y_{1:m}))\le\mathbb P(\hat k>K(\mu_W)\mid\sigma(Y_{1:m}))\le\alpha$.

\eqref{item:level:under} Let $k\ge2$ and put
\[
\lambda=\frac{\pmin}{k^2}\,e^{-26k}\Big(\frac{7k\Delta^2}{64}\Big)^{k-1},
\]
so that, with $m=n/2$, the condition reads $m\ge2^{k/2+5}\log(2/\alpha)/\lambda^2+4C_1^2d/(\pmin^2\Delta^4)$. As $k\Delta^2\le1$, we have $(64/(7k\Delta^2))^{2k-2}\ge(64/(7k\Delta^2))^2\ge83/(k^2\Delta^4)$, so $2^{k/2+5}\log(2/\alpha)/\lambda^2\ge2^6\cdot83\,k^2e^{104}\log(2/\alpha)/(\pmin^2\Delta^4)$. As $e^{104}\ge C_1^2$, the condition therefore implies
\begin{equation}\label{eq:level-m}
m\ \ge\ \max\Big(\frac{4C_1^2}{\pmin^2\Delta^4}\big(d+2\log(12/\alpha)\big),\ \frac{16\log(6k^2/\alpha)}{\pmin^2},\ \frac{2^{k/2+5}\log(2/\alpha)}{\lambda^2}\Big).
\end{equation}
The first term of~\eqref{eq:level-m} gives $\rho_\alpha^2\le4(d+2\log(12/\alpha))/m\le\pmin^2\Delta^4/C_1^2$, so $\rho_\alpha\le\pmin\Delta^2/C_1\le1$, and with the second, the conditions of Lemma~\ref{lem:subspace} hold. We work on its event, of probability at least $1-\alpha/2$. By Lemma~\ref{lem:subspace}-\eqref{item:subspace:rank}, $D\le k-1$. Every unit $u\perp W$ satisfies $\inner{\hat Cu}u\le3\rho_\alpha$, so by Lemma~\ref{lem:subspace}-\eqref{item:subspace:quad}, $\inner{C_\mu u}u\le56\rho_\alpha\le\pmin\Delta^2/32$. By Lemma~\ref{lem:projsep}, $\mu_W$ has $k$ atoms, the weights of $\mu$ and separation at least $\sqrt{7/8}\,\Delta$, and Theorem~\ref{thm:spectrum-toeplitz} with $\sigma^2=\frac18$ gives $\lambda_k(\TOEPLITZ_{\mu_W})\ge\lambda$. Since $A_\nu\le2^{k/2}$, the third term of~\eqref{eq:level-m} gives $\lambda\ge2\varepsilon_m(\alpha)$, and Proposition~\ref{prop:order} applied to $\mu_W$, with $\tau=\varepsilon_m(\alpha)$, gives $\mathbb P(\hat k<k\mid\sigma(Y_{1:m}))\le\alpha$. Hence $\mathbb P_\mu(\hat k<k)\le\alpha+\alpha/2\le2\alpha$.

For $k=1$ the same argument applies without the step on the separation: only $\rho_\alpha\le1$ is needed, then $D=1$ and $\lambda_1(\TOEPLITZ_{\mu_W})=1$.
\end{proof}

\subsection{The computation of the estimator}
\label{sec:proof-computation}

We use the notation of Section~\ref{sec:computation}.

\begin{proof}[Proof of Proposition~\ref{prop:computation}]
Let $\xi\sim N(0,I_d)$ be independent of the observations, and write $\E_\xi$ for the expectation with respect to $\xi$ only, the $Y_s$ being fixed; we use the same convention for the auxiliary Gaussian vectors $\xi'$ and $Z$ below. For $u,v\in\mathbb C^d$ put $u\cdot v:=\sum_iu_iv_i$, a bilinear form without complex conjugation, and let $\omega_s:=Y_s-i\xi\in\mathbb C^d$. Since $e^{\|u\|^2/2}=\E_\xi e^{\inner u\xi}$ for $u\in\R^d$,
\[
\hat\varphi_n(x-y)=\frac1n\sum_se^{\|x-y\|^2/2}e^{i\inner{x-y}{Y_s}}=\frac1n\sum_s\E_\xi e^{i(x-y)\cdot\omega_s}.
\]
As the $h_a$ are real, Fubini's theorem, justified by $\E_\xi|e^{i(x-y)\cdot\omega_s}|=e^{\|x-y\|^2/2}$ and $A_\nu<\infty$, gives
\begin{align*}
\innerL{\widehat\TOEPLITZ_\mu h_b}{h_a}&=\iint\hat\varphi_n(x-y)h_b(y)h_a(x)\dd\nu(y)\dd\nu(x)\\
&=\frac1n\sum_s\E_\xi\Big[\int e^{ix\cdot\omega_s}h_a(x)\dd\nu(x)\int e^{-iy\cdot\omega_s}h_b(y)\dd\nu(y)\Big].
\end{align*}
By the definition of $\mathrm{He}_r$ (Rodrigues' formula, \cite[(18.5.5) and Table~18.5.1]{DLMF}) and $r$ integrations by parts, $\frac1{\sqrt{2\pi}}\int e^{ity}\mathrm{He}_r(y)e^{-y^2/2}\dd y=(it)^re^{-t^2/2}$ for $t\in\mathbb C$, both sides being entire in $t$. Taking products over the coordinates, with $x=\sigma y$, gives $\int e^{\pm ix\cdot\omega}h_a(x)\dd\nu(x)=(\pm i\sigma\omega)^ae^{-\sigma^2\omega\cdot\omega/2}/\sqrt{a!}$ for $\omega\in\mathbb C^d$, and so, with $c=a+b$,
\[
\innerL{\widehat\TOEPLITZ_\mu h_b}{h_a}=i^{|a|-|b|}\frac{\sigma^{|c|}}{\sqrt{a!b!}}\frac1n\sum_s\E_\xi\big[\omega_s^c e^{-\sigma^2\omega_s\cdot\omega_s}\big] .
\]
Fix $s$ and write $Y=Y_s$. As $\omega_s\cdot\omega_s=\|Y\|^2-2i\inner Y\xi-\|\xi\|^2$,
\[
\omega_s^ce^{-\sigma^2\omega_s\cdot\omega_s}=e^{-\sigma^2\|Y\|^2}\,(Y-i\xi)^c\,e^{2i\sigma^2\inner Y\xi}\,e^{\sigma^2\|\xi\|^2}.
\]
Since $1-2\sigma^2=\gamma^{-2}$, $e^{\sigma^2\|\xi\|^2}$ times the density of $N(0,I_d)$ is $\gamma^d$ times the density of $N(0,\gamma^2I_d)$, so that, with $\xi'\sim N(0,\gamma^2I_d)$,
\[
\E_\xi\big[\omega_s^c e^{-\sigma^2\omega_s\cdot\omega_s}\big]=\gamma^de^{-\sigma^2\|Y\|^2}\,\E_{\xi'}\big[(Y-i\xi')^c e^{2i\sigma^2\inner Y{\xi'}}\big].
\]
For $v\in\mathbb C^d$ and a polynomial $f$, the change of mean gives $\E_{\xi'}[f(\xi')e^{v\cdot\xi'}]=e^{\gamma^2v\cdot v/2}\,\E_{\xi'}[f(\xi'+\gamma^2v)]$. With $v=2i\sigma^2Y$, $v\cdot v=-4\sigma^4\|Y\|^2$ and $Y-i(\xi'+2i\sigma^2\gamma^2Y)=\gamma^2Y-i\xi'$, since $1+2\sigma^2\gamma^2=\gamma^2$. Writing $\xi'=\gamma Z$ with $Z\sim N(0,I_d)$ and using $\mathrm{He}_r(x)=\E_Z(x-iZ)^r$ coordinatewise,
\[
\E_{\xi'}\big[(Y-i\xi')^c e^{2i\sigma^2\inner Y{\xi'}}\big]=e^{-2\sigma^4\gamma^2\|Y\|^2}\,\E_{\xi'}\big[(\gamma^2Y-i\xi')^c\big]=e^{-2\sigma^4\gamma^2\|Y\|^2}\,\gamma^{|c|}\mathrm{He}_c(\gamma Y).
\]
As $\sigma^2+2\sigma^4\gamma^2=\sigma^2\gamma^2=\rho^2$, we get $\E_\xi[\omega_s^ce^{-\sigma^2\omega_s\cdot\omega_s}]=\gamma^{d+|c|}\mathrm{He}_c(\gamma Y_s)e^{-\rho^2\|Y_s\|^2}=\gamma^{d+|c|}\sqrt{c!}\,h_c(\rho Y_s)e^{-\rho^2\|Y_s\|^2}$, as $\sigma\gamma=\rho$, and this gives the formula.

For every $r$ and $x\in\R$, $|\mathrm{He}_r(x)|\le\sqrt{r!}\,e^{x^2/4}$~\cite[Eq.~18.14.9]{DLMF}, since $\mathrm{He}_r(x)=2^{-r/2}H_r(x/\sqrt2)$ for the physicists' Hermite polynomial $H_r$. Hence $|\mathrm{He}_c(\gamma Y)|e^{-\rho^2\|Y\|^2}\le\sqrt{c!}\,e^{(\gamma^2/4-\rho^2)\|Y\|^2}=\sqrt{c!}\,e^{c_\sigma\|Y\|^2}$, so
\[
|\innerL{\widehat\TOEPLITZ_\mu h_b}{h_a}|\le\gamma^dS_n\,\rho^{|c|}\sqrt{\frac{c!}{a!b!}} .
\]
The Hilbert--Schmidt norm of $\widehat\TOEPLITZ_\mu-P_m\widehat\TOEPLITZ_\mu P_m$ is the $\ell^2$ norm of the entries with $|a|>m$ or $|b|>m$, hence with $|c|>m$. Since $\sum_{a+b=c}c!/(a!b!)=2^{|c|}$ and there are $\binom{r+d-1}{d-1}$ multi-indices with $|c|=r$,
\begin{align*}
\|\widehat\TOEPLITZ_\mu-P_m\widehat\TOEPLITZ_\mu P_m\|_{\mathrm{HS}}^2&\le\gamma^{2d}S_n^2\sum_{r>m}\binom{r+d-1}{d-1}(2\rho^2)^r\\
&\le\gamma^{2d}S_n^2\,(2\rho^2)^{(m+1)/2}\sum_{r\ge0}\binom{r+d-1}{d-1}(\sqrt2\rho)^r=\eta_m^2,
\end{align*}
since $\sum_{r\ge0}\binom{r+d-1}{d-1}x^r=(1-x)^{-d}$. Conclude by Weyl's inequality.
\end{proof}


%% file: appendix-lb.tex

\section{Proofs of the lower bounds}
\label{sec:proof-lower-bound}

Theorem~\ref{thm:lb}-\eqref{item:lb:over} and~\eqref{item:lb:under} are proved in Section~\ref{sec:lb-two-point}, and Theorem~\ref{thm:lb}-\eqref{item:lb:dim} in Section~\ref{sec:lb-highdim}, under weaker assumptions (Proposition~\ref{prop:lb:dim}).

\subsection{Proof of Theorem~\ref{thm:lb}-\eqref{item:lb:over} and~\eqref{item:lb:under}}
\label{sec:lb-two-point}

We first reduce to $d=1$. Let $u\in\R^d$ be a unit vector. The maximum risks over $\mathcal M(K,\pmin,\Delta)$ are at least the maximum risks over its subset of measures supported on the line $\R u$. For these measures, it is straightforward that no estimator does better using $Y$ than using $\inner Yu$, so it is enough to consider $d=1$. From now on, all mixing measures are on $\R$, and for such a measure $P$ we write $P*\mathcal N_1$ for the law of one observation $Y=\vartheta+Z$ with $\vartheta\sim P$ and $Z\sim\mathcal N_1=N(0,1)$.

Theorem~\ref{thm:lb}-\eqref{item:lb:over} and~\eqref{item:lb:under} follow from a change of measure (Section~\ref{sec:lb-two-errors}), applied to a pair of measures with $K$ and $K-1$ atoms whose moments of order up to $2K-3$ agree. The $\chi^2$-divergence of such a pair is at most the square of its smallest weight times $(C\sqrt K\Delta)^{4K-4}$ when its atoms lie in an interval of length $(K-1)\Delta$ (Section~\ref{sec:lb-pmin:pairs}). It remains to find such a pair in $\mathcal M(K,\pmin,\Delta)$ whose smallest weight is exactly $\pmin$: we start from a pair whose weights are all of order $1/K$ (Section~\ref{sec:lb-nodes}), and move one atom until the smallest weight equals $\pmin$ (Section~\ref{sec:lb-pmin:proof}).

\subsubsection{Interlacing pairs}
\label{sec:lb-pmin:pairs}

Let $k\geq 1$, $N=2k+1$, and let $z_1<z_2<\dots<z_N$ be real numbers. Put
\begin{equation*}
  \rho_i = \prod_{l\ne i}|z_i - z_l|,\qquad%
  h = \Big(\sum_{i\ \mathrm{odd}}\frac{1}{\rho_i}\Big)^{-1},\qquad%
  \omega_i = \frac{h}{\rho_i},\qquad%
  \omega_{\min} = \min_{1\leq i\leq N}\omega_i,
\end{equation*}
and
\begin{equation*}
  P = \sum_{i\ \mathrm{odd}}\omega_i\delta_{z_i},\qquad%
  Q = \sum_{i\ \mathrm{even}}\omega_i\delta_{z_i}.
\end{equation*}
We call $(P,Q)$ the \emph{interlacing pair} of $z_1,\dots,z_N$, and $h$ its \emph{moment gap}: the moments of $P$ and $Q$ agree up to order $2k-1$, and $\int x^{2k}\intd P(x)-\int x^{2k}\intd Q(x)=h$ (Lemma~\ref{lem:lb:pair}-\eqref{item:pair:moments}). The atoms of $P$ and $Q$ alternate, $P$ has $k+1$ atoms and $Q$ has $k$ atoms.

\begin{lemma}
  \label{lem:lb:pair}
  Let $(P,Q)$ be the interlacing pair of $z_1<\dots<z_N$, with moment gap $h$.
  \begin{enumerate}
    \item\label{item:pair:dd} For every $f:\Reals\to\Reals$,
    \begin{equation*}
      \int f\intd P - \int f \intd Q = h\sum_{i=1}^N\frac{f(z_i)}{\prod_{l\ne i}(z_i - z_l)}.
    \end{equation*}
    \item\label{item:pair:prob} $P$ and $Q$ are probability measures.
    \item\label{item:pair:moments} The moments of the signed measure $P-Q$ satisfy $\int x^j\intd(P-Q)(x) = 0$ for $0\leq j\leq 2k-1$, $\int x^{2k}\intd(P-Q)(x) = h$, and
    \begin{equation*}
      \forall j\geq 2k,\qquad%
      \Big|\int x^j\intd(P-Q)(x)\Big| \leq h\binom{j}{2k}\Big(\max_{1\leq i\leq N}|z_i|\Big)^{j-2k}.
    \end{equation*}
    \item\label{item:pair:gap} $h \leq \omega_{\min}(z_N - z_1)^{2k}$.
  \end{enumerate}
\end{lemma}
\begin{proof}
  \eqref{item:pair:dd} The product $\prod_{l\ne i}(z_i - z_l)$ has $N-i$ negative factors, and $N$ is odd, so it equals $\rho_i$ if $i$ is odd and $-\rho_i$ if $i$ is even. Hence $h/\prod_{l\ne i}(z_i-z_l)$ is $\omega_i$ if $i$ is odd and $-\omega_i$ if $i$ is even, which is the claim.

  \eqref{item:pair:moments} The Lagrange polynomials $L_i(x) = \prod_{l\ne i}\frac{x-z_l}{z_i-z_l}$ of $z_1,\dots,z_N$ satisfy $L_i(z_l)=\mathbf 1[l=i]$, and each is a product of $N-1=2k$ factors of degree one, with coefficient of $x^{2k}$ equal to $1/\prod_{l\ne i}(z_i-z_l)$. Fix $j\geq 0$. The polynomial $\Pi = \sum_{i=1}^N z_i^jL_i$ has degree at most $2k$, interpolates $x\mapsto x^j$ at $z_1,\dots,z_N$, and its coefficient of $x^{2k}$ is $c = \sum_{i=1}^N z_i^j/\prod_{l\ne i}(z_i-z_l)$, so $\int x^j\intd(P-Q)(x) = hc$ by~\eqref{item:pair:dd} applied to $x\mapsto x^j$. If $j\leq 2k$, then $x^j - \Pi(x)$ has degree at most $2k$ and $2k+1$ zeros, so $\Pi(x) = x^j$; hence $c=0$ if $j\leq 2k-1$ and $c=1$ if $j=2k$. If $j > 2k$, then $x^j-\Pi(x)$ vanishes at $z_1<\dots<z_N$, so by Rolle's theorem applied $2k$ times its derivative of order $2k$, which is $\frac{j!}{(j-2k)!}x^{j-2k} - (2k)!\,c$, vanishes at some $\xi\in(z_1,z_N)$. Hence $c = \binom{j}{2k}\xi^{j-2k}$, and $|\xi|\leq\max_i|z_i|$.

  \eqref{item:pair:prob} The weights are positive, $P$ has total mass $h\sum_{i\ \mathrm{odd}}\rho_i^{-1} = 1$, and $Q$ has the same total mass as $P$ by~\eqref{item:pair:moments} with $j=0\leq 2k-1$.

  \eqref{item:pair:gap} For every $i$ we have $h = \omega_i\rho_i$, and $\rho_i$ is a product of $2k$ factors, each at most $z_N - z_1$. Take $i$ such that $\omega_i = \omega_{\min}$.
\end{proof}

By Lemma~\ref{lem:lb:pair}, the two measures of an interlacing pair have matching moments up to order $2k-1$. The converse also holds, as the following lemma shows.

\begin{lemma}[Converse]\label{lem:lb:converse}
  Let $z_1<\dots<z_N$ and let $\varrho=\sum_{i=1}^Nc_i\delta_{z_i}$ be a signed measure with $\int x^j\intd\varrho(x)=0$ for $0\leq j\leq 2k-1$. Then $c_i=c/\prod_{l\ne i}(z_i-z_l)$ for all $i$, with $c=\int x^{2k}\intd\varrho(x)$. Consequently, if $P$ and $Q$ are probability measures with disjoint supports, $k+1$ and $k$ atoms respectively, and moments of order $0,\dots,2k-1$ that agree, then $(P,Q)$ is the interlacing pair of the union of their atoms.
\end{lemma}
\begin{proof}
  Every polynomial $f$ of degree at most $N-1=2k$ is its Lagrange interpolant, $f=\sum_if(z_i)L_i$ with the $L_i$ of the proof of Lemma~\ref{lem:lb:pair}, so $\int f\intd\varrho=\sum_ic_if(z_i)$ only depends on the values $f(z_i)$. Let $\mathrm{lc}(f)$ be the coefficient of $x^{2k}$ in $f$. As $f-\mathrm{lc}(f)x^{2k}$ has degree at most $2k-1$, $\int f\intd\varrho=c\,\mathrm{lc}(f)$. With $f=L_i$, whose coefficient of $x^{2k}$ is $1/\prod_{l\ne i}(z_i-z_l)$, this gives $c_i=c/\prod_{l\ne i}(z_i-z_l)$.

  For the second claim, apply this to $\varrho=P-Q$ and the $N=2k+1$ atoms of $P$ and $Q$, so that $c\neq0$ since $P\ne Q$. As $\prod_{l\ne i}(z_i-z_l)$ is $\rho_i$ for $i$ odd and $-\rho_i$ for $i$ even (proof of Lemma~\ref{lem:lb:pair}-\eqref{item:pair:dd}), the signs of the $c_i$ alternate. Since $P-Q$ is positive at the $k+1$ atoms of $P$ and negative at the $k$ atoms of $Q$, and there are $k+1$ odd indices, $c>0$ and the atoms of $P$ are the $z_i$ with $i$ odd. Hence $P=c\sum_{i\ \mathrm{odd}}\delta_{z_i}/\rho_i$ and $Q=c\sum_{i\ \mathrm{even}}\delta_{z_i}/\rho_i$, and $P(\Reals)=1$ gives $c=h$.
\end{proof}

\begin{proposition}
  \label{prop:lb:pair-chisq}
  There is an absolute constant $C>0$ such that the following holds. Let $(P,Q)$ be the interlacing pair of $z_1<\dots<z_N$, with moment gap $h$ and smallest weight $\omega_{\min}$, and let $R = z_N - z_1$. Then
  \begin{equation*}
    \max\big(\chi^2(Q*\mathcal N_1,P*\mathcal N_1),\chi^2(P*\mathcal N_1,Q*\mathcal N_1)\big)\leq e^{17R^2/8}\,\frac{2^{2k}h^2}{(2k)!}.
  \end{equation*}
  If moreover $R\leq k\Delta$ and $\sqrt{k}\Delta \leq 1$, this maximum is at most $\omega_{\min}^2(C\sqrt{k}\Delta)^{4k}$.
  One can take $C = e^{33/32}$.
\end{proposition}
\begin{proof}
  We prove the bounds for $\chi^2(Q*\mathcal N_1,P*\mathcal N_1)$. The proof for $\chi^2(P*\mathcal N_1,Q*\mathcal N_1)$ is the same with the roles of $P$ and $Q$ exchanged: it only uses the mean of the second measure and the fact that its atoms lie in $[z_1,z_N]$, and $Q$ has the same mean as $P$ by Lemma~\ref{lem:lb:pair}-\eqref{item:pair:moments}, as $2k-1\geq1$.

  Let $a = \int x\intd P(x)$, and let $P'$ and $Q'$ be the images of $P$ and $Q$ by $x\mapsto x-a$. Since $\rho_i$ only depends on the differences $z_i - z_l$, $(P',Q')$ is the interlacing pair of $z_1-a,\dots,z_N-a$, with the same moment gap $h$, smallest weight $\omega_{\min}$ and length $R$. Moreover $P'*\mathcal N_1$ and $Q'*\mathcal N_1$ are the images of $P*\mathcal N_1$ and $Q*\mathcal N_1$ by $x\mapsto x-a$, and the $\chi^2$-divergence does not change when the same bijection is applied to both measures. Hence we may assume that $\int x\intd P(x) = 0$. Then $0\in[z_1,z_N]$, so $|z_i|\leq R$ for all $i$. Let $U\sim P$ and $V\sim Q$. The variable $U$ is centred, and $\EE(U^2) \leq \EE\big((U - \tfrac{z_1+z_N}{2})^2\big) \leq R^2/4$. By \cite[Lemma~9]{WY20supp},
  \begin{align*}
    \chi^2(Q*\mathcal N_1,P*\mathcal N_1)%
    &\leq \exp\Big(\frac{R^2}{8}\Big)\sum_{j\geq 1}\frac{\big(\EE(V^j) - \EE(U^j)\big)^2}{j!}\\
    &= \exp\Big(\frac{R^2}{8}\Big)\sum_{j\geq 1}\frac{1}{j!}\Big(\int x^j\intd(P-Q)(x)\Big)^2.
  \end{align*}
  By Lemma~\ref{lem:lb:pair}-\eqref{item:pair:moments}, the terms with $j\leq 2k-1$ vanish, and
  \begin{align*}
    \sum_{j\geq 2k}\frac{1}{j!}\Big(\int x^j\intd(P-Q)(x)\Big)^2%
    &\leq h^2\sum_{i\geq 0}\binom{2k+i}{2k}^2\frac{R^{2i}}{(2k+i)!}%
    = \frac{h^2}{(2k)!}\sum_{i\geq 0}\binom{2k+i}{i}\frac{R^{2i}}{i!}\\
    &\leq \frac{2^{2k}h^2}{(2k)!}\sum_{i\geq 0}\frac{(2R^2)^{i}}{i!}%
    = \frac{2^{2k}h^2}{(2k)!}e^{2R^2},
  \end{align*}
  where we used $\binom{2k+i}{2k}^2/(2k+i)! = \binom{2k+i}{i}/((2k)!\,i!)$ and $\binom{2k+i}{i}\leq 2^{2k+i}$. This proves the first bound.

  Suppose now that $R\leq k\Delta$ and $k\Delta^2\leq 1$. Then $R^2\leq k^2\Delta^2 \leq k$, and $h\leq \omega_{\min}(k\Delta)^{2k}$ by Lemma~\ref{lem:lb:pair}-\eqref{item:pair:gap}. With $(2k)!\geq (2k/e)^{2k}$, the first bound gives
  \begin{align*}
    \chi^2(Q*\mathcal N_1,P*\mathcal N_1)%
    &\leq \omega_{\min}^2\,e^{17k/8}\,2^{2k}\,(k\Delta)^{4k}\Big(\frac{e}{2k}\Big)^{2k}\\
    &= \omega_{\min}^2\big(e^{33/8}k^2\Delta^4\big)^{k}%
    = \omega_{\min}^2\big(e^{33/32}\sqrt{k}\Delta\big)^{4k}.
  \end{align*}
\end{proof}

\subsubsection{Discrete Chebyshev nodes}
\label{sec:lb-nodes}

We let $k=K-1$ and $N=2k+1$. Let $\zeta=\sum_{j=0}^k\delta_j$, and let $\zeta'=\sum_{j=0}^{k-1}\eta_j\delta_{x_j}$ be the measure with $k$ atoms whose moments of order $0,\dots,2k-1$ agree with those of $\zeta$; it exists and is unique, being the $k$-point Gauss quadrature rule of $\zeta$. As in Section~\ref{sec:lb-sketch}, let $P=\frac1K\sum_{j=0}^k\delta_{\Delta(j-k/2)}$ and $Q=\frac1K\sum_{j=0}^{k-1}\eta_j\delta_{\Delta(x_j-k/2)}$. This section shows that $(P,Q)$ is an interlacing pair (Lemma~\ref{lem:lb:PQ}) that belongs to $\mathcal M(K,\pmin,\Delta)$ for every $\pmin\le1/K$ (Proposition~\ref{prop:lb:constraints}), because its atoms are separated (Proposition~\ref{prop:lb:separation}) and its weights are at least $1/K$ (Proposition~\ref{prop:lb:weights}).

\begin{lemma}
  \label{lem:lb:interlacing}
  The nodes satisfy $0 < x_0 < 1 < x_1 < \dots < k-1 < x_{k-1} < k$.
\end{lemma}
\begin{proof}
  The nodes $x_0,\dots,x_{k-1}$ are the zeros of the orthogonal polynomial of degree $k$ of $\zeta$. Since $\zeta$ has $k+1$ atoms, the polynomial of degree $k+1$ given by the three-term recurrence has norm zero \cite[Remark to Theorem~1.27]{Gautschi04}, so it is $\prod_{j=0}^{k}(t-j)$. The zeros of these two polynomials alternate \cite[Theorem~1.20]{Gautschi04}.
\end{proof}

\begin{lemma}\label{lem:lb:PQ}
  Let $z_{2j+1}=\Delta(j-k/2)$ for $0\leq j\leq k$, and $z_{2j+2}=\Delta(x_j-k/2)$ for $0\leq j\leq k-1$. Then $z_1<\dots<z_N$, and $(P,Q)$ is the interlacing pair of $z_1,\dots,z_N$.
\end{lemma}
\begin{proof}
  The order follows from Lemma~\ref{lem:lb:interlacing}, which also shows that $P$ and $Q$ have disjoint supports. The moments of $\zeta$ and $\zeta'$ of order at most $2k-1$ agree, and an affine change of variable preserves this, so those of $P$ and $Q$ agree too; in particular $Q$ has mass $\zeta'(\Reals)/K=\zeta(\Reals)/K=1$. Lemma~\ref{lem:lb:converse} concludes.
\end{proof}

\begin{proof}[Proof of Proposition~\ref{prop:lb:separation}]
  The orthogonal polynomial of degree $k$ of $\zeta$, whose zeros are the nodes, is the discrete Chebyshev polynomial of degree $k$ on the $k+1$ points $0,\dots,k$ (see \cite{Chebyshev1864,Gram1883} and \cite[Section~1.5.2]{Gautschi04}). It is the Hahn polynomial of degree $m=k$ with parameters $\alpha=\beta=0$ and $\gamma=k+1$ of \cite{Levit67}. Since $\gamma>m$, any two consecutive zeros are more than one unit apart \cite[Theorem~3]{Levit67}.
\end{proof}

\begin{proof}[Proof of Proposition~\ref{prop:lb:weights}]
  Let $p(x)=\prod_{\ell=0}^{k-1}(x-x_\ell)$. Since $p$ vanishes at the atoms of $\zeta'$, $\int pq\intd\zeta=\int pq\intd\zeta'=0$ for every polynomial $q$ of degree at most $k-1$. In particular $\sum_{i=0}^{k}p(i)\,i^l=0$ for $0\leq l\leq k-1$, so the vector $(p(i))_{0\leq i\leq k}$ is in the kernel of the Vandermonde matrix $(i^l)_{0\leq l\leq k-1,\,0\leq i\leq k}$, which has rank $k$. This kernel contains $(e_i)_{0\leq i\leq k}$, since the $k$-th finite difference of a polynomial of degree less than $k$ vanishes. Hence $p(i)=c\,e_i$ for some $c\neq0$.

  Fix $j$ and let $\pi_j=\prod_{\ell\neq j}(x_j-x_\ell)\neq0$. The polynomials $p/(\cdot-x_j)$, $p^2/(\cdot-x_j)^2$ and $p^2/(\cdot-x_j)$ have degree at most $2k-1$, and their integrals with respect to $\zeta'$ are $\eta_j\pi_j$, $\eta_j\pi_j^2$ and $0$. Integrating with respect to $\zeta$ instead,
  \begin{equation*}
    \eta_j\pi_j=c\sum_{i=0}^{k}\frac{e_i}{i-x_j},\qquad%
    \eta_j\pi_j^2=c^2\sum_{i=0}^{k}\frac{e_i^2}{(i-x_j)^2},\qquad%
    0=c^2\sum_{i=0}^{k}\frac{e_i^2}{i-x_j}.
  \end{equation*}
  Dividing the square of the first identity by the second gives the expression of $\eta_j$. The third identity reads
  \begin{equation}
    \label{eq:lb:weights:node}
    \sum_{i=0}^{k}\frac{e_i^2}{x_j-i}=0,
  \end{equation}
  and it is used below.

  It remains to prove that $\eta_j>1$. Write $x=x_j$, and let $A=\sum_{i}e_i/(x-i)$ and $B=\sum_{i}e_i^2/(x-i)^2$, so that $\eta_j=A^2/B$: we have to show that $A^2>B$.

  Expanding the square, $A^2-B=\sum_{i\neq m}e_ie_m/((x-i)(x-m))$. Since $\frac{1}{(x-i)(x-m)}=\frac{1}{i-m}\big(\frac{1}{x-i}-\frac{1}{x-m}\big)$, and the two resulting sums are equal after exchanging $i$ and $m$,
  \begin{equation}
    \label{eq:lb:weights:cross}
    A^2-B=2\sum_{i=0}^{k}\frac{e_i}{x-i}\,s_i,\qquad\text{where}\quad s_i=\sum_{m\neq i}\frac{e_m}{i-m}.
  \end{equation}
  We now compute $s_i$. Since $(1-t)^k=\sum_{m=0}^{k}e_mt^m$, for $y>k$,
  \begin{equation*}
    \sum_{m=0}^{k}\frac{e_m}{y-m}=\int_0^1t^{y-k-1}(t-1)^k\intd t=\frac{(-1)^kk!}{\prod_{m=0}^{k}(y-m)},
  \end{equation*}
  and this identity between rational functions holds for every $y$. Multiplying by $y-i$,
  \begin{equation*}
    e_i+(y-i)\sum_{m\neq i}\frac{e_m}{y-m}=\frac{(-1)^kk!}{\prod_{m\neq i}(y-m)}.
  \end{equation*}
  The derivative of the left-hand side at $y=i$ is $s_i$. The right-hand side takes the value $e_i$ at $y=i$, and its logarithmic derivative there is $-\sum_{m\neq i}\frac{1}{i-m}$. Hence
  \begin{equation}
    \label{eq:lb:weights:sigma}
    s_i=e_iH_i,\qquad\text{where}\quad H_i=\sum_{m\neq i}\frac{1}{m-i}.
  \end{equation}
  By~\eqref{eq:lb:weights:cross}, \eqref{eq:lb:weights:sigma} and~\eqref{eq:lb:weights:node},
  \begin{equation*}
    A^2-B=2\sum_{i=0}^{k}\frac{e_i^2H_i}{x-i}=2\sum_{i=0}^{k}\frac{e_i^2(H_i-H_j)}{x-i}.
  \end{equation*}
  Finally $H_i-H_{i+1}=\frac{1}{i+1}+\frac{1}{k-i}>0$, so $(H_i)$ is decreasing, and $j<x<j+1$ by Lemma~\ref{lem:lb:interlacing}. Hence $H_i-H_j$ and $x-i$ have the same sign for every $i\neq j$, and $A^2>B$.
\end{proof}

\begin{proposition}
  \label{prop:lb:constraints}
  If $\pmin \leq 1/K$, then $P,Q\in \mathcal M(K,\pmin,\Delta)$.
\end{proposition}
\begin{proof}
  The fact that $P\in \mathcal M(K,\pmin,\Delta)$ is straightforward. For $Q$, this is a consequence of Propositions~\ref{prop:lb:separation} and~\ref{prop:lb:weights}.
\end{proof}

\subsubsection{A pair with smallest weight $\pmin$}
\label{sec:lb-pmin:proof}

As in Section~\ref{sec:lb-nodes}, $k=K-1$. The pair $(P,Q)$ of Section~\ref{sec:lb-nodes} has smallest weight $1/K$, the weight of each atom of $P$, so with it Proposition~\ref{prop:lb:pair-chisq} only gives the factor $1/K^2$ in place of $\pmin^2$: by itself, it is only suitable when $\pmin$ is of order $1/K$. Fortunately, it can be deformed to reach every $\pmin\le1/K$: moving one atom of $Q$ towards an atom of $P$ keeps the pair interlacing and separated, and brings its smallest weight continuously down to $0$.

Let $z_1<\dots<z_N$ be the points of Lemma~\ref{lem:lb:PQ}. For $t\in(0,1]$ let $z_i(t)=z_i$ for $i\ne2$ and $z_2(t)=\Delta(tx_0-k/2)$; as $0<tx_0\leq x_0<1$, we still have $z_1(t)<\dots<z_N(t)$. Only $z_2(t)$ depends on $t$: the atom of $Q$ corresponding to $x_0$ is moved towards the first atom of $P$. Let $(P_t,Q_t)$ be the interlacing pair of $z_1(t),\dots,z_N(t)$, with $\rho_i(t)$, $h(t)$, $\omega_i(t)$ and $\omega_{\min}(t)$ as in Section~\ref{sec:lb-pmin:pairs}.

\begin{proposition}[A pair with smallest weight $\pmin$]\label{prop:lb:pmin-pair}
Let $0<\pmin\le1/K$. There is $t^*\in(0,1]$ such that the interlacing pair $(P_{t^*},Q_{t^*})$ has smallest weight $\omega_{\min}(t^*)=\pmin$, and $P_{t^*},Q_{t^*}\in\mathcal M(K,\pmin,\Delta)$.
\end{proposition}

\begin{proof}
\emph{Step 1: $(P_1,Q_1) = (P,Q)$.} As $z_i(1)=z_i$ for all $i$, this is Lemma~\ref{lem:lb:PQ}. Consequently, by Proposition~\ref{prop:lb:constraints} applied with $\pmin = 1/K$,
\begin{equation*}
  \omega_{\min}(1) \geq \frac{1}{K}.
\end{equation*}

\emph{Step 2: choice of $t$.} Each $\rho_i(t)$ is a continuous and positive function of $t\in(0,1]$, hence so are $h(t)$, the $\omega_i(t)$ and $\omega_{\min}(t)$. When $t\to 0$, $z_2(t)\to z_1$, so $\rho_1(t)\to 0$, and $h(t)\leq \rho_1(t)$ by definition of $h$. On the other hand $\rho_3(t)\geq \rho_3(1) > 0$, because $z_3 - z_2(t)\geq z_3 - z_2(1)$ and the other factors of $\rho_3(t)$ do not depend on $t$. Therefore $\omega_{\min}(t)\leq \omega_3(t) = h(t)/\rho_3(t) \to 0$ as $t\to0$. Since $0<\pmin \leq 1/K\leq \omega_{\min}(1)$, the intermediate value theorem gives $t^*\in(0,1]$ such that
\begin{equation*}
  \omega_{\min}(t^*) = \pmin.
\end{equation*}

\emph{Step 3: $P_{t^*},Q_{t^*}\in\mathcal M(K,\pmin,\Delta)$.} By Lemma~\ref{lem:lb:pair}-\eqref{item:pair:prob} they are probability measures, and all their weights are at least $\omega_{\min}(t^*) = \pmin$. The $K$ atoms of $P_{t^*}$ are those of $P$, with consecutive distances $\Delta$. The $K-1$ atoms of $Q_{t^*}$ are those of $Q$, except the first one, which is moved to the left; so their consecutive distances are at least those of $Q$, which are at least $\Delta$ by Proposition~\ref{prop:lb:separation}.

\end{proof}

This pair has a small $\chi^2$-divergence: we have $z_N(t^*) - z_1(t^*) = k\Delta$ and $\sqrt{k}\Delta\leq \sqrt{K}\Delta \leq 1$, so Proposition~\ref{prop:lb:pair-chisq} gives that $\chi^2(Q_{t^*}*\mathcal N_1,P_{t^*}*\mathcal N_1)$ and $\chi^2(P_{t^*}*\mathcal N_1,Q_{t^*}*\mathcal N_1)$ are both at most
\begin{equation*}
  \pmin^2\big(C\sqrt{k}\Delta\big)^{4k}%
  \leq \pmin^2\big(C\sqrt{K}\Delta\big)^{4K-4}.
\end{equation*}

\subsubsection{Change of measure}
\label{sec:lb-two-errors}

Let $P=P_{t^*}$ and $Q=Q_{t^*}$ be the measures of Proposition~\ref{prop:lb:pmin-pair}: they belong to $\mathcal M(K,\pmin,\Delta)$, $P$ has $K$ atoms, $Q$ has $K-1$ atoms, and both $\chi^2(Q*\mathcal N_1,P*\mathcal N_1)$ and $\chi^2(P*\mathcal N_1,Q*\mathcal N_1)$ are at most $\varepsilon=\pmin^2(C\sqrt K\Delta)^{4K-4}$ (Proposition~\ref{prop:lb:pair-chisq}).

Write $P^n$ and $Q^n$ for the laws of the sample under $P$ and $Q$. For every event $B$, the Cauchy--Schwarz inequality gives
\begin{align*}
  P^n(B)=\int_B\frac{\mathrm dP^n}{\mathrm dQ^n}\intd Q^n%
  &\leq\Big(\int\Big(\frac{\mathrm dP^n}{\mathrm dQ^n}\Big)^2\intd Q^n\Big)^{1/2}Q^n(B)^{1/2}\\
  &=\big(1+\chi^2(P*\mathcal N_1,Q*\mathcal N_1)\big)^{n/2}Q^n(B)^{1/2},
\end{align*}
so that $Q^n(B)\geq P^n(B)^2e^{-n\varepsilon}$, and in the same way $P^n(B)\geq Q^n(B)^2e^{-n\varepsilon}$.

\eqref{item:lb:over} Let $B=\{\hat k\geq K\}$. Then $P^n(B)=1-\mathbb P_P(\hat k<K)\geq1-u_n(\hat k)$, so $Q^n(B)\geq\big(1-u_n(\hat k)\big)^2e^{-n\varepsilon}$; and $Q^n(B)=\mathbb P_Q(\hat k>K-1)\leq o_n(\hat k)$, because $Q$ has $K-1$ atoms.

\eqref{item:lb:under} Let $B=\{\hat k\leq K-1\}$. Then $Q^n(B)=1-\mathbb P_Q(\hat k>K-1)\geq1-o_n(\hat k)$, so $P^n(B)\geq\big(1-o_n(\hat k)\big)^2e^{-n\varepsilon}$; and $P^n(B)=\mathbb P_P(\hat k<K)\leq u_n(\hat k)$, because $P$ has $K$ atoms. \qed

\subsection{Proof of Theorem~\ref{thm:lb}-\eqref{item:lb:dim}}
\label{sec:lb-highdim}

Theorem~\ref{thm:lb}-\eqref{item:lb:dim} follows from the next proposition, which only requires $\pmin\le\frac12$ and $\Delta\le1$, in place of $\pmin\le1/K$ and $\sqrt K\Delta\le1$. Its proof tests one atom against two atoms placed in an unknown direction, in the spirit of the lower bound of~\cite[Theorem~10]{WZ22} used in~\cite{DWY+23}.

\begin{proposition}
  \label{prop:lb:dim}
  Let $c_0=1/(2e)$. If $K\geq2$, $\pmin\leq\frac12$, $\Delta\leq1$ and $n\leq c_0\,d/(\pmin^2\Delta^4)$, then $o_n(\hat k)+u_n(\hat k)\geq\frac23$ for every estimator $\hat k$.
\end{proposition}

\begin{proof}
Let $p=\pmin$ and let $\xi$ be a random variable with $\mathbb P(\xi=1-p)=p$ and $\mathbb P(\xi=-p)=1-p$, so that $\EE\xi=0$, $v:=\EE\xi^2=p(1-p)\leq p$ and $|\xi|\leq1$. For $u$ in the unit sphere $S^{d-1}$, let $\mu_u$ be the law of $\Delta\xi u$: its two atoms $-p\Delta u$ and $(1-p)\Delta u$ are at distance $\Delta$ and have weights $1-p\geq p$ and $p$, so $\mu_u\in\mathcal M(K,\pmin,\Delta)$ and $K(\mu_u)=2$. Also $\mu_0=\delta_0\in\mathcal M(K,\pmin,\Delta)$ and $K(\mu_0)=1$. Let $P_u=\mu_u*\mathcal N_d$ and $P_0=\mathcal N_d$, where $\mathcal N_d=N(0,I_d)$, and let $\bar P=\EE_u P_u^{\otimes n}$, where $u$ is uniform on $S^{d-1}$.

\emph{Le Cam.} Let $\hat k$ be an estimator. Since $\mu_0$ has one atom and $\hat k\geq1$, $o_n(\hat k)\geq P_0^{\otimes n}(\hat k\ne1)$; since $\mu_u$ has two atoms, $u_n(\hat k)\geq\sup_uP_u^{\otimes n}(\hat k=1)\geq\bar P(\hat k=1)$. Hence
\begin{equation*}
  o_n(\hat k)+u_n(\hat k)%
  \geq P_0^{\otimes n}\big(\hat k\ne1\big)+\bar P\big(\hat k=1\big)%
  \geq 1-\mathsf{TV}\big(P_0^{\otimes n},\bar P\big),
\end{equation*}
and $\mathsf{TV}(P_0^{\otimes n},\bar P)\leq\frac12\chi^2(\bar P,P_0^{\otimes n})^{1/2}$.

\emph{Second moment.} Let $u'$ be an independent copy of $u$ and $\xi'$ an independent copy of $\xi$, and let $\phi$ be the density of $\mathcal N_d$. The likelihood ratio of $\bar P$ with respect to $P_0^{\otimes n}$ is $\EE_u\prod_{s=1}^n\frac{\intd P_u}{\intd P_0}(y_s)$. Squaring it, writing the square of the expectation over $u$ as an expectation over the independent pair $(u,u')$, and integrating with respect to $P_0^{\otimes n}$ by Fubini's theorem,
\begin{equation*}
  1+\chi^2(\bar P,P_0^{\otimes n})%
  =\int\Big(\frac{\intd\bar P}{\intd P_0^{\otimes n}}\Big)^2\intd P_0^{\otimes n}%
  =\EE_{u,u'}\Big(\int\frac{\intd P_u}{\intd P_0}\,\frac{\intd P_{u'}}{\intd P_0}\intd P_0\Big)^n .
\end{equation*}
For $a,b\in\Reals^d$, expanding the squares gives $\phi(x-a)\phi(x-b)/\phi(x)=\phi(x-a-b)\,e^{\inner ab}$, so $\int\phi(x-a)\phi(x-b)/\phi(x)\intd x=e^{\inner ab}$. As $P_u$ has density $x\mapsto\EE_\xi\phi(x-\Delta\xi u)$, Fubini's theorem gives
\begin{equation*}
  \int\frac{\intd P_u}{\intd P_0}\,\frac{\intd P_{u'}}{\intd P_0}\intd P_0%
  =\EE_{\xi,\xi'}\int\frac{\phi(x-\Delta\xi u)\,\phi(x-\Delta\xi'u')}{\phi(x)}\intd x%
  =\EE_{\xi,\xi'}e^{\Delta^2\xi\xi'\inner u{u'}} .
\end{equation*}
Expanding the exponential, using the independence of $\xi$ and $\xi'$, $\EE\xi=0$, and $|\EE\xi^j|\leq\EE|\xi|^j\leq\EE\xi^2=v$ for $j\geq2$ since $|\xi|\leq1$,
\begin{equation*}
  \EE_{\xi,\xi'}e^{\Delta^2\xi\xi'\inner u{u'}}%
  =\sum_{j\geq0}\frac{(\Delta^2\inner u{u'})^j(\EE\xi^j)^2}{j!}%
  \leq1+v^2\sum_{j\geq2}\frac{|\Delta^2\inner u{u'}|^j}{j!}.
\end{equation*}
As $\sum_{j\geq2}x^j/j!\leq\frac{x^2}2e^x$ for $x\geq0$, and $\Delta^2|\inner u{u'}|\leq1$, the right-hand side is at most $1+\frac e2v^2\Delta^4\inner u{u'}^2\leq\exp\big(\frac e2v^2\Delta^4\inner u{u'}^2\big)$. With $\lambda=e\,nv^2\Delta^4/2$, we get
\begin{equation*}
  1+\chi^2(\bar P,P_0^{\otimes n})\leq\EE_{u,u'}e^{\lambda\inner u{u'}^2}=\EE e^{\lambda u_1^2},
\end{equation*}
where $u_1$ is the first coordinate of $u$: conditionally on $u'$, a rotation mapping $u'$ to the first basis vector shows that $\inner u{u'}$ has the law of $u_1$.

\emph{The moment generating function.} Let $g\sim N(0,I_d)$. Then $g/\|g\|$ is uniform on $S^{d-1}$ and independent of $\|g\|$, so we may take $u=g/\|g\|$, and $g_1^2/d=u_1^2\,\|g\|^2/d$. As $\EE\|g\|^2/d=1$ and $x\mapsto e^{\lambda u_1^2x}$ is convex, Jensen's inequality conditionally on $u$ gives $\EE\big(e^{\lambda g_1^2/d}\,\big|\,u\big)\geq e^{\lambda u_1^2}$. As $g_1^2$ has the $\chi^2$ distribution with one degree of freedom, whose moment generating function is $s\mapsto(1-2s)^{-1/2}$ for $s<\frac12$, we get, for $2\lambda<d$,
\begin{equation*}
  \EE e^{\lambda u_1^2}\leq\EE e^{\lambda g_1^2/d}=\big(1-2\lambda/d\big)^{-1/2}.
\end{equation*}

\emph{Conclusion.} If $n\leq c_0\,d/(\pmin^2\Delta^4)$, then, as $v\leq\pmin$, $2\lambda/d\leq e\,n\pmin^2\Delta^4/d\leq ec_0=\frac12$, so $1+\chi^2(\bar P,P_0^{\otimes n})\leq\sqrt2$, $\mathsf{TV}(P_0^{\otimes n},\bar P)\leq\frac12(\sqrt2-1)^{1/2}\leq\frac13$, and $o_n(\hat k)+u_n(\hat k)\geq\frac23$.
\end{proof}
